\RequirePackage{fix-cm}
\documentclass[smallextended]{svjour3}       
\makeatletter
\renewcommand{\normalsize}{%
	\@setfontsize\normalsize{13pt}{22pt}%
	\abovedisplayskip 11\p@ \@plus3\p@ \@minus6\p@
	\abovedisplayshortskip \z@ \@plus3\p@
	\belowdisplayshortskip 6.5\p@ \@plus3.5\p@ \@minus3\p@
	\belowdisplayskip \abovedisplayskip
}
\makeatother

\smartqed  
\usepackage{graphicx,adjustbox}
\usepackage{amsmath}
\usepackage{subcaption}
\usepackage{amsfonts}
\usepackage{amssymb}
\usepackage{mathtools}
\usepackage{enumerate}
\usepackage{color}
\usepackage{cite}
\usepackage{url}
\usepackage{nicematrix}
\usepackage{tikz-cd}
\usepackage{tikz}
\usepackage{xcolor}
\usetikzlibrary{shapes,arrows}
\usetikzlibrary{decorations.pathmorphing, decorations.text}
\usepackage[colorlinks=true,linkcolor=red,citecolor=red]{hyperref}
\usepackage[normalem]{ulem}
\usepackage{mathrsfs}
\usepackage{stmaryrd}
\usepackage{graphicx}
\usepackage{mleftright}
\usepackage{caption}
\usepackage{stmaryrd}
\usepackage{algorithm}
\usepackage{algpseudocode}
\usepackage{tabu}
\usepackage{enumerate}
\usepackage{lineno}



\providecommand{\U}[1]{\protect\rule{.1in}{.1in}}
\newcommand{\Rmnum}[1]{\expandafter\@slowromancap\Romannumeral #1@} 
\newcommand{\tp}{{\scriptscriptstyle\mathsf{T}}}

\NiceMatrixOptions{xdots/horizontal-labels}
\let\O\undefined
\let\o\undefined

\let\U\undefined

\newcommand{\norm}[1]{\left\lVert#1\right\rVert}
\newcommand{\inner}[1]{\left\langle#1\right\rangle}
\DeclareMathOperator{\O}{O}

\DeclareMathOperator{\U}{U}

\DeclareMathOperator{\cl}{cl}

\DeclareMathOperator{\dom}{dom}
\DeclareMathOperator{\rge}{rge}

\DeclareMathOperator{\spn}{Span}

\DeclareMathOperator{\gph}{gph}

\DeclareMathOperator{\GL}{GL}

\DeclareMathOperator{\Sym}{Sym}

\DeclareMathOperator{\tr}{tr}

\DeclareMathOperator{\im}{im}
\DeclareMathOperator{\rank}{rank}
\DeclareMathOperator{\diag}{diag}

\DeclareMathOperator{\argmin}{argmin}

\DeclareMathOperator{\Dis}{Dis}
\DeclareMathOperator{\o}{o}
\usepackage{geometry}
\tikzset{
	symbol/.style={
		draw=none,
		every to/.append style={
			edge node={node [sloped, allow upside down, auto=false]{$#1$}}}
	}
}

\begin{document}
	
	\title{Properties on the KKT system of parametric quadratic minimization with a ball constraint} 
	
	
	
	\author{Yu Wang         \and
		Shenglong Hu
	}
	
	
	\institute{Yu Wang \at
		College of Science, National University of Defense Technology, Changsha 410072, Hunan, China. \\
		\email{wangyu25@nudt.edu.cn}           
		\and
		Shenglong Hu \at
		College of Science, National University of Defense Technology, Changsha 410072, Hunan, China. \\
		\email{hushenglong@nudt.edu.cn}   
	}
	
	\date{Received: date / Accepted: date}

	\maketitle
	\begin{abstract}
		This paper studies the variational properties of the KKT system for parametric quadratic minimization with a ball constraint (QM-ball) as the parameter varies, through an analysis of the associated KKT mapping. We establish a connection between continuous selections and the inner semicontinuity of set-valued mappings, and on this basis obtain three results for the KKT mapping of QM-ball: (1) counterexamples showing the failure of continuous selections, (2) a generic existence theorem for smooth selections, and (3) precise characterizations of the graphical derivative and the coderivative.
	\end{abstract}

	\section{Introduction}\label{sec:introduction}
	\numberwithin{equation}{section}
	\setcounter{equation}{0}
	This paper studies the variational properties of a basic instance of parametric quadratically constrained quadratic programming (QCQP), namely, parametric quadratic minimization with a ball constraint (QM-ball):
	\begin{equation}\label{eq:ball-qp}
		\begin{array}{rl}
			\min_{\mathbf{x}}&\frac{1}{2}\mathbf{x}^\tp\mathbf{Ax}+\mathbf{b}^\tp\mathbf{x}+c\\
			\text{s.t. }& \norm{\mathbf{x}}^2\leq R^2,
		\end{array}
	\end{equation}
	where $\mathbf{A}\in \Sym(n,\mathbb{R})$, $\mathbf{b}\in \mathbb{R}^n$, $c\in \mathbb{R}$, $R> 0$, and $\norm{\cdot}$ denotes the Euclidean norm.
	
	Problem \eqref{eq:ball-qp} is precisely the trust-region (TR) subproblem of unconstrained smooth optimization \cite[Chapter~6]{conn2000trustregion}. For a smooth objective $f$ and current iterate $\mathbf{u}_k$, the parameters are
	\[
	\mathbf{A}:=\nabla_{\mathbf{u}\mathbf{u}}^2 f(\mathbf{u}_k),\qquad
	\mathbf{b}:=\nabla_{\mathbf{u}} f(\mathbf{u}_k),\qquad
	c:=f(\mathbf{u}_k),
	\]
	with $R:=\delta_k$ the trust-region radius at iteration $k$.
	
	An important special case of \eqref{eq:ball-qp} is the ball-constrained least-squares (LS) problem:
	\begin{equation}\label{eq:ball-nls}
		\begin{array}{rl}
			\min_{\mathbf{x}}&\frac{1}{2}\norm{\mathbf{Bx}-\mathbf{r}}^2\\
			\text{s.t. }& \norm{\mathbf{x}}^2\leq R^2,
		\end{array}
	\end{equation}
	where $\mathbf{B}\in\mathbb{R}^{m\times n}$ and $\mathbf{r}\in\mathbb{R}^m$; the parameters in \eqref{eq:ball-qp} are then $\mathbf{A}:=\mathbf{B}^\tp\mathbf{B}$, $\mathbf{b}:=-\mathbf{B}^\tp\mathbf{r}$, and $c:=\frac{1}{2}\mathbf{r}^\tp\mathbf{r}$.
	
	Beyond the TR subproblem, \eqref{eq:ball-qp} and \eqref{eq:ball-nls} are canonical models in a range of applications, including Tikhonov regularization for inverse problems \cite{tikhonov1977,engl1996}, ridge regression \cite{hoerl1970}, robust Capon beamforming \cite{li2003}, and stochastic variational inference in machine learning \cite{pmlr-v37-theis15}.
	
	Owing to this broad applicability, both problems have received extensive attention. On the theoretical side, error bounds and the Kurdyka--\L{}ojasiewicz (KL) inequality were studied in \cite{luo2000error,JiangL22Holder}, while stability and variational properties were analyzed in \cite{Leetam2012stabilityQP,qui2014stability,tran2018coderivatives,tam2018solution}.
	On the algorithmic side, the literature offers a wealth of exact and approximate methods together with their convergence analyses, including subspace methods \cite{powell1970algorithm,byrd1988approximate}, the Levenberg--Marquardt algorithm \cite{more1978,fan2005quadratic}, the Mor\'e--Sorensen algorithm \cite{more1983computing}, the preconditioned Lanczos method \cite{goould1999lanczo}, various gradient methods \cite{beck2018simplefirstmethod}, approaches based on semidefinite programming \cite{rendl1997semidefinite}, numerical algebraic methods \cite{Adachi2017generalizedeigen}, and Riemannian optimization techniques \cite{mor2023solving}. Comprehensive accounts can be found in \cite{conn2000trustregion,lawson1995solving,bjorck1996numerical,more1983recent,yuan2011recent,yuan2015trust}, as well as in the relevant chapters of \cite{nocedal2006numerical,boyd2004,sun2006optimization} and the references therein.
	
	Despite this extensive body of work, several challenging problems remain unsolved, primarily those concerning the theoretical analysis of the variational landscape and geometry of \eqref{eq:ball-qp} and \eqref{eq:ball-nls}. This line of research studies how optimal values, solution sets, KKT systems, and other stationary points respond to parameter perturbations, thereby providing a foundation for sensitivity and stability analysis; see the pioneering works \cite{robinson1974,Robinson1979_GenEqI,robinson1980strongly,Robinson1982_GenEqII,kojima1980,fiacco1976,fiacco1990,rockafellar1985}, and the comprehensive monographs \cite{aubin1990setvalued,dontchev2021lectures,berge1963topological,clarke1990optimization,Shapiro2000perturbationanalysis,rockafellar2009variational,Rockafellar2014implicitfunctionsandsolutionmapping,mordukhovich1996variationalI}.
	
	Specifically, a primary task is to study the analytic, topological, and geometric properties of the set-valued KKT mapping and solution mapping associated with \eqref{eq:ball-qp}. The KKT mapping of \eqref{eq:ball-qp} is defined by
	\begin{equation}\label{eq:kkt-mapping}
		\begin{aligned}
			\mathcal{S}_{KKT}:\mathbb{U}&\rightrightarrows \mathbb{R}^n\times \mathbb{R}_+,\\
			(\mathbf{A},\mathbf{b},c,R)&\mapsto \{(\mathbf{x},\lambda): (\mathbf{x},\lambda) \text{ satisfies the KKT conditions for \eqref{eq:ball-qp}} \},
		\end{aligned}
	\end{equation}
	where $\mathbb{U}:=\Sym(n,\mathbb{R})\times\mathbb{R}^n\times\mathbb{R}\times\mathbb{R}_{++}$. The solution mapping (see \cite[Section~4.1]{Shapiro2000perturbationanalysis}) is defined by
	\begin{equation}\label{eq:solution-mapping}
		\begin{aligned}
			\mathcal{S}:\mathbb{U}&\rightrightarrows \mathbb{R}^n,\\
			(\mathbf{A},\mathbf{b},c,R)&\longmapsto\argmin_{\mathbf{x}\in\mathcal{B}(R)} \frac{1}{2}\mathbf{x}^\tp\mathbf{Ax}+\mathbf{b}^\tp\mathbf{x}+c.
		\end{aligned}
	\end{equation}
	Note that linear independent constraint qualification (LICQ) holds for our problems whenever $\mathbf x\neq\mathbf 0$.
	In general, the two mappings encode different information. However,
	when $\mathbf{A}$ is positive semidefinite, the problem becomes convex, so the projection of $\mathcal{S}_{KKT}$ onto the $\mathbf{x}$-variable coincides with $\mathcal{S}$ \cite{boyd2004}. For \eqref{eq:ball-nls}, both convexity holds and that the multiplier is unique when $\mathbf{x}\neq\mathbf{0}$, so the KKT and solution mappings are equivalent when $\mathbf{x}\neq \mathbf{0}$; we denote the corresponding solution mapping by
	\begin{equation}\label{eq:sol_for_nls_ball}
		\begin{aligned}
			\mathcal{S}_{ls}:\mathbb{V}:=\mathbb{R}^{m\times n}\times \mathbb{R}^m \times \mathbb{R}_{++}&\rightrightarrows \mathbb{R}^n,\\
			(\mathbf{B},\mathbf{r},R)&\longmapsto\argmin_{\mathbf{x}\in\mathcal{B}(R)} \frac{1}{2}\norm{\mathbf{Bx}-\mathbf{r}}^2.
		\end{aligned}
	\end{equation}
	
	In this paper, we focus on two specific aspects of the variational geometry of $\mathcal{S}_{KKT}$, $\mathcal{S}$, and $\mathcal{S}_{ls}$: the properties of their (local) selections\footnote{Here, we say that a single-valued mapping $s$ is a selection of $\mathcal{T}$ if $s(\xi)\in\mathcal{T}(\xi)$ on the relevant domain, where either $\mathcal{T}\in\{\mathcal{S},\mathcal{S}_{KKT}\}$ with $\xi\in\mathbb{U}$, or $\mathcal{T}=\mathcal{S}_{ls}$ with $\xi\in\mathbb{V}$; local selections are defined analogously on a neighborhood of a given parameter. See also Definition~\ref{def: selection of a set-valued mapping} in Appendix~\ref{app:variational_analy}.} and explicit formulas for their graphical derivatives and coderivatives\footnote{Graphical derivatives and coderivatives of a set-valued mapping $\mathcal{F}$ are defined through the tangent cone and the normal cone of the graph of $\mathcal{F}$, respectively. A rigorous definition can be found in Definition~\ref{def:gph_der_and_coder} of Appendix~\ref{app:variational_analy}.}. The former is a central topic in the study of the geometry and topology of set-valued mappings from the \emph{single-valued} perspective (cf.\ \cite{michael1956continuousI,michael1956continuousII,michael1957continuousIII,deutsch1983continuous}), while the latter capture local properties from the \emph{set-valued} perspective and are important for problem stability and algorithmic robustness; they also provide essential tools for designing nonsmooth optimization algorithms, see, for example, \cite{aubin1990setvalued,dontchev2021lectures,rockafellar2009variational,Rockafellar2014implicitfunctionsandsolutionmapping,mordukhovich1996variationalI} and the references therein.
	
	It is worth mentioning that some pioneering works, such as Robinson's \cite{Robinson1979_GenEqI,Robinson1982_GenEqII,robinson1980strongly}, either study \emph{outer semicontinuity}\footnote{Outer semicontinuity is sometimes called upper semicontinuity. Although there is a slight difference between the two concepts (cf.\ \cite[Commentary of Chapter~4]{rockafellar2009variational}), they coincide for KKT systems of optimization problems with a closed feasible set.} and its quantitative versions, such as upper Lipschitz continuity (cf.\ \cite{Robinson1979_GenEqI,Robinson1982_GenEqII}), rather than inner semicontinuity which is strongly related to properties of local selections, or address the case in which the associated set-valued mapping is locally single-valued (cf.\ \cite{robinson1980strongly}). The latter case cannot occur for \eqref{eq:ball-qp} (resp.\ \eqref{eq:ball-nls}) when $\mathbf{A}$ (resp.\ $\mathbf{B}$) is rank-deficient and $\norm{\mathbf{A}^{\dag}\mathbf{b}}<R$ (resp.\ $\norm{\mathbf{B}^{\dag}\mathbf{r}}<R$). Therefore, the results of these pioneering works cannot be applied directly to the present setting. Instead, our recent work on upper H\"olderian continuity \cite{wang-hu26} generalizes \cite{Robinson1979_GenEqI,Robinson1982_GenEqII} and applies to \eqref{eq:ball-nls}.
	%
	\subsection{One motivation example}\label{sec:example} 
	One of the concrete examples motivating the study of the two aspects listed above is an investigation on \emph{(real) tensor approximation problem (TAP)} from the perspective of variable projection \cite{he-26-tensor}. We refer to \cite{desilva2008,zhang2001,KB-09} and references therein for more on TAP. For simplicity, we present the third-order case of TAP, which can be formulated as
	\begin{equation}\label{eq:tensor_app}
		\begin{array}{rl}
			\min_{\mathbf{U},\mathbf{V},\mathbf{W}}&\frac{1}{2}\norm{\mathcal{T}-\sum_{j=1}^r  \mathbf{u}^j\otimes \mathbf{v}^j\otimes \mathbf{w}^j}_F^2\\
			\text{s.t. }&\mathbf{U}=[\mathbf{u}^1,\dots,\mathbf{u}^r]\in  \mathbb{R}^{d_1\times r},\\ &\mathbf{V}=[\mathbf{v}^1,\dots,\mathbf{v}^r]\in  \mathbb{R}^{d_2\times r},\\ &\mathbf{W}=[\mathbf{w}^1,\dots,\mathbf{w}^r]\in  \mathbb{R}^{d_3\times r},
		\end{array}
	\end{equation}
	where $\mathcal{T}\in \mathbb{R}^{d_1\times d_2\times d_3}$ is a given third-order tensor. Problem \eqref{eq:tensor_app} has the equivalent formulation
	\begin{equation}\label{eq:tensor-matrix}
		\min_{\mathbf{U},\mathbf{V},\mathbf{W}}\frac{1}{2}\norm{\operatorname{M}(\mathcal{T})-(\mathbf{U}\odot \mathbf{V}) \mathbf{W}^\tp}_F^2,
	\end{equation}
	where $\mathbf{U}\odot \mathbf{V}$ is the Khatri--Rao product (i.e., the column-wise Kronecker product) of $\mathbf{U}$ and $\mathbf{V}$ \cite{KB-09}, and $\operatorname{M}(\mathcal{T})\in\mathbb{R}^{d_1d_2\times d_3}$ is the corresponding matrix flattening of $\mathcal{T}$. For fixed $\mathbf{U}$ and $\mathbf{V}$, the $\mathbf{W}$-part amounts a least-squares problem. Therefore, a variable projection method can be designed for \eqref{eq:tensor-matrix} by eliminating $\mathbf{W}$ via $\mathbf{W}^\tp=(\mathbf{U}\odot \mathbf{V})^\dag \operatorname{M}(\mathcal{T})$. As a result, the following nonlinear least-squares problem is obtained:
	\begin{equation}\label{eq:tensor-matrix-vp}
		\min_{\mathbf{U},\mathbf{V}}\frac{1}{2}\norm{\operatorname{M}(\mathcal{T})-(\mathbf{U}\odot \mathbf{V}) (\mathbf{U}\odot \mathbf{V})^\dag \operatorname{M}(\mathcal{T})}_F^2.
	\end{equation}
	This approach works as long as $\mathbf{U}\odot \mathbf{V}$ has locally constant rank, which holds in the generic case \cite{hu2025generic}. Nevertheless, the hard case does occur in TAP \cite{desilva2008}, namely when the rank of $\mathbf{U}\odot \mathbf{V}$ change near an approximation. Thus, designing efficient numerical algorithms for \eqref{eq:tensor_app} in the hard case is a frontier problem. One idea is as follows. Actually, the variable projection method described above amounts to choosing a particular selection from the set-valued mapping associated with the $\mathbf{W}$-part:
	\begin{equation}\label{eq:tensor-selection}
		(\mathbf{U},\mathbf{V},\mathcal{T})\mapsto \argmin_{\mathbf{W}}\frac{1}{2}\norm{\operatorname{M}(\mathcal{T})-(\mathbf{U}\odot \mathbf{V}) \mathbf{W}^\tp}_F^2.
	\end{equation}
	Whenever $\mathbf{U}\odot \mathbf{V}$ has locally constant rank, the selection $(\mathbf{U},\mathbf{V},\mathcal{T})\mapsto (\mathbf{U}\odot \mathbf{V})^\dag \operatorname{M}(\mathcal{T})$ is smooth \cite{golub1973differentiation}. The question is therefore: for general $\mathbf{U}$ and $\mathbf{V}$, can we choose a selection from \eqref{eq:tensor-selection} so that the resulting problem has favorable properties for designing efficient algorithms? The unconstrained version of \eqref{eq:tensor-selection} can be ill-behaved \cite{stewart1990matrix}. However, the TAP \eqref{eq:tensor_app} is equivalent to
	\begin{equation}\label{eq:tensor_app-scale}
		\begin{array}{rl}
			\min_{\mathbf{U},\mathbf{V},\mathbf{W}}&\frac{1}{2}\norm{\mathcal{T}-\sum_{j=1}^r  \mathbf{u}^j\otimes \mathbf{v}^j\otimes \mathbf{w}^j}_F^2\\
			\text{s.t. }&\mathbf{U}=(\mathbf{u}^1,\dots,\mathbf{u}^r)\in  \mathbb{R}^{d_1\times r},\\ &\mathbf{V}=(\mathbf{v}^1,\dots,\mathbf{v}^r)\in  \mathbb{R}^{d_2\times r},\\ &\mathbf{W}=(\mathbf{w}^1,\dots,\mathbf{w}^r)\in  \mathbb{R}^{d_3\times r},\ \|\mathbf{W}\|_F\leq R
		\end{array}
	\end{equation}
	for any prescribed positive $R$; we may also treat $R$ adaptively as a parameter. Thus, we are led to the selection problem for the following set-valued mapping:
	\begin{equation}\label{eq:tensor-selection-scale}
		(\mathbf{U},\mathbf{V},\mathcal{T},R)\mapsto \argmin_{\|\mathbf{W}\|_F\leq R}\frac{1}{2}\norm{\operatorname{M}(\mathcal{T})-(\mathbf{U}\odot \mathbf{V}) \mathbf{W}^\tp}_F^2.
	\end{equation}
	Note that \eqref{eq:tensor-selection-scale} is an instance of \eqref{eq:ball-nls}. Any selection $s$ of \eqref{eq:tensor-selection-scale} allows the $\mathbf{W}$-subproblem to be solved ``explicitly'' and reduces \eqref{eq:tensor_app-scale} to
	\begin{equation}\label{eq:reduced_TAP}
		\min_{\mathbf{U}\in\mathbb{R}^{d_1\times r},\mathbf{V}\in\mathbb{R}^{d_2\times r}}\frac{1}{2}\norm{\operatorname{M}(\mathcal{T})-(\mathbf{U}\odot \mathbf{V})(s(\mathbf{U},\mathbf{V},\mathcal{T},R))^{\tp}}_F^2.
	\end{equation}
	Since $(\mathbf{U},\mathbf{V})\mapsto \mathbf{U}\odot \mathbf{V}$ is smooth, once $s$ can be chosen (locally) continuous or even smooth, \eqref{eq:reduced_TAP} can be solved by standard methods for continuous or smooth optimization. When $s$ cannot be chosen continuously, the analysis of the graphical derivative and coderivative of \eqref{eq:sol_for_nls_ball} provides basic tools for designing nonsmooth methods, such as generalized Newton methods \cite{hoheisel2012generalized,dias2012newton}, for the subgradient system of \eqref{eq:reduced_TAP}. Note that even $s$ is not continuous, the objective in \eqref{eq:reduced_TAP} is always locally Lipschitz continuous and directionally differentiable (cf.\ \cite[Chapter~4]{Shapiro2000perturbationanalysis}). We remark that in this case the graphical derivative and coderivative of the dual-variable component are essential for computing the generalized Hessian (cf.\ \cite{hoheisel2012generalized,dias2012newton}).

	%
	\subsection{State of the art and related works}\label{sec:related} 
	
	Much research has addressed the two variational geometric questions from both abstract and concrete viewpoints, but there are still much left to be explored, especially for $\mathcal{S}_{KKT}$, $\mathcal{S}$, and $\mathcal{S}_{ls}$ of \eqref{eq:ball-qp} and \eqref{eq:ball-nls}.
	
	\subsubsection{Selection}\label{sec:selection}
	The properties of selections have been studied since the series of seminal papers \cite{michael1956continuousI,michael1956continuousII,michael1957continuousIII} by E. Michael in the 1950s. Among his most important results are those in \cite[Proposition~2.2, Theorem~3.2]{michael1956continuousI}, which together establish the link between \emph{inner semicontinuity}\footnote{Some authors, including Michael, refer to inner semicontinuity as lower semicontinuity.} and the existence of continuous selections for set-valued mappings with nonempty closed convex values from a paracompact $T_1$ topological space $\mathcal{X}$ into a Banach space $\mathbb{V}$: $\mathcal{F}$ is inner semicontinuous on $\mathcal{X}$ if and only if for every $\mathbf{x}\in\mathcal{X}$ and every $\mathbf{y}\in\mathcal{F}(\mathbf{x})$, there exist a neighborhood $\mathcal{N}$ of $\mathbf{x}$ and a continuous selection $s$ on $\mathcal{N}$ with $s(\mathbf{x})=\mathbf{y}$. Other abstract works, such as \cite{deutsch1983continuous}, treat the measurable case but still rely on inner-semicontinuity-type conditions.
		
	 Based on these, to the best of the authors' knowledge, nearly all existing papers, such as \cite{Leetam2012stabilityQP,tam2018solution}, for  variational geometry of concrete problems like \eqref{eq:ball-qp}, \eqref{eq:ball-nls}, solely study the inner semicontinuity instead of continuous selections. Some results for concrete problems, like \cite[Theorem~3.8]{cui2024lipschitzstabilityleastsquaresproblems} proved by Cui, Tim, Nghia and Sun, and \cite[Theorem~3.13]{Nghia2025geometrycharacterizationslipschitzstability} obtained by Nghia, are proved  indeed on properties of selections without explicitly using inner-semicontinuity-type conditions. However, these kind of results are established under the assumption that the corresponding set-valued mapping are \emph{locally single-valued} around the reference point, in which case, inner semicontinuity is equivalent to continuity of selections. The only paper we are aware of, mainly devoted to properties of selections, is a research work \cite{han2024continuous} done by  Han and Pang. In their paper \cite{han2024continuous}, they study local selections for the linear complementarity problem (LCP) and obtain some sufficient conditions for continuous selections (see for example \cite[Theorem~6.2 \& Theorem~7.1]{han2024continuous}). However, the essential polyhedral structure of LCP is not available for \eqref{eq:ball-qp} and \eqref{eq:ball-nls}, where quadratic terms are present.

Nevertheless, there are two gaps from applying most existing papers, either study selections via  inner-semicontinuity-type conditions or merely dedicate to inner semicontinuity alone, to  the analysis for properties of selections regarding problems \eqref{eq:ball-qp} and \eqref{eq:ball-nls}:
	\begin{itemize}
		\item \textbf{G1}: Even after replacing $\mathcal{X}$ with a neighborhood of $\mathbf{x}$, the criterion still depends on the behavior of $\mathcal{F}$ on the whole neighborhood, not only at $\mathbf{x}$. 
		\item \textbf{G2}: More importantly, when only one selection through a single pair $(\mathbf{x},\mathbf{y})$ is required, \textit{inner semicontinuity is only a sufficient but not necessary condition}: there may exist a continuous, or even smooth, selection through $(\mathbf{x},\mathbf{y})$ while $\mathcal{F}$ is not inner semicontinuous at $\mathbf{x}$.
	\end{itemize}
Both gaps, especially \textbf{G2}, arise for $\mathcal{S}_{KKT}$, $\mathcal{S}$ and $\mathcal{S}_{ls}$, particularly when $\mathbf{A}$ or $\mathbf{B}$ is rank-deficient (cf.\ the discussion in Sections~\ref{sec:isc} and~\ref{sec:generic}). 
	Therefore, a more detailed and deeper analysis of the geometry and topology of $\mathcal{S}_{KKT}$, $\mathcal{S}$ and $\mathcal{S}_{ls}$ is required to address the existence of particular continuous selections and generic properties of selections; this is carried out in the present paper. 
	
	On the one hand, to bridge the gap mentioned in \textbf{G1}, we prove in Section~\ref{sec:isc} a pointwise counterpart of Michael's results (cf.\ Proposition~\ref{prop:point_sense_equivalence_1}) under the assumption that $\mathbb{Y}$ is a Hilbert space. Applying it to $\mathcal{S}_{KKT}$ 
	and $\mathcal{S}_{ls}$ provides an abstract tool for us to present sufficient conditions for points at which these two mappings are not inner semicontinuous via the study of continuous local selections (cf.\ Proposition~\ref{prop: the solution mapping is not inner continuous}). The latter result can also been obtained by the work \cite{Leetam2012stabilityQP} carried by  Lee, Tam and Yen, in which they proved that a necessary condition for the \emph{primal component} of $\mathcal{S}_{KKT}$\footnote{Although \eqref{eq:kkt-mapping} resembles the local solution mapping $loc(\cdot)$, which concerns only the primary variable $\mathbf{x}$, the KKT mapping of \cite{Leetam2012stabilityQP} adopts a different definition; we follow the original definition of the KKT mapping as in \eqref{eq:kkt-mapping} (cf.\ \cite{kuhn1951nonlinear}).} to be inner semicontinuous around $\xi:=(\mathbf{A},\mathbf{b},c,R)$ is that $\mathcal{S}_{KKT}(\xi)$ has finitely many points (cf. \cite[Theorem~5.1]{Leetam2012stabilityQP}), but our result shadow a new light from the aspect of selection, and stronger when concerning the subtle difference described in \textbf{G2}.

	On the other hand, to fill the more delicate gap \textbf{G2} occurring in \eqref{eq:ball-qp} and \eqref{eq:ball-nls}, we put a lot of efforts to analyze the properties of selections from two opposite sides: counterexamples for points around which \emph{no} continuous selections of $\mathcal{S}_{KKT}$ and $\mathcal{S}_{ls}$ exist in Section~\ref{sec:isc} and \emph{generic existence} result for smooth local selection of $\mathcal{S}_{KKT}$ and $\mathcal{S}_{ls}$ in Section~\ref{sec:generic}. 
	These, in contract with \cite{Leetam2012stabilityQP} and \cite{tam2018solution}, clarify the tricky gap between inner semicontinuity and existence of continuous selections in the following way: Lee, Tam and Yen proved in \cite{Leetam2012stabilityQP} a necessary condition for the primal component of $\mathcal{S}_{KKT}$ mentioned above (cf. \cite[Theorem~5.1]{Leetam2012stabilityQP}) and a sufficient one which requires that $\mathcal{S}_{KKT}(\xi)$ has finitely many points and that for every $(\mathbf{x},\lambda)\in\mathcal{S}_{KKT}(\xi)$, either $\norm{\mathbf{x}}<R$ or $\mathbf{A}+\lambda\mathbf{I}_n$ is positive definite (cf.\ \cite[Theorem~5.3]{Leetam2012stabilityQP}). Likewise, Tam and Nghi \cite{tam2018solution} characterized the inner semicontinuity of the solution mapping for a quadratic minimization problem with multiple quadratic constraints; they proved that it holds at a point if and only if, at that point, the solution set is a singleton, the Slater constraint qualification (SCQ) holds, and the quadratic part of the objective is positive definite on the recession cone of the solution set (cf.\ \cite[Lemma~5, Theorem~3]{tam2018solution}). Our results strengthen and distinguish these results from two aspects, both related to and providing an answer to \textbf{G2}: from the positive aspect, the counterexamples
	for points around which no continuous selection exists (cf. Theorem~\ref{thm:non-existence_psd}, Proposition~\ref{prop:non_exist_for_nonpsd} and the first case of Theorem~\ref{thm:Generic_local_section}) confirm part of the two results and provide the stronger conclusions in terms of selections; from a negative aspect, the second case of Theorem~\ref{thm:Generic_local_section} together with Proposition~\ref{prop:smooth_selection_on_specific_direction} yields conditions for points around which there is a continuous selection, whereas  \cite[Theorem~5.3]{Leetam2012stabilityQP} and   \cite[Lemma~5, Theorem~3]{tam2018solution} demonstrate that the primal part of $\mathcal{S}_{KKT}$ is not inner semicontinuous at these points.

	\subsubsection{Generalized derivative}\label{sec:derivative-intro}
	As for the graphical derivatives and coderivatives of $\mathcal{S}$, $\mathcal{S}_{KKT}$ and $\mathcal{S}_{ls}$, in addition to the abstract framework in monographs such as \cite{dontchev2021lectures,rockafellar2009variational,Rockafellar2014implicitfunctionsandsolutionmapping,mordukhovich1996variationalI}, several existing works are closely related to \eqref{eq:ball-qp} and \eqref{eq:ball-nls}. Qui \cite{qui2014stability} and Qui and Yen \cite{Qui2014linearGE} used the coderivative of the projection of \eqref{eq:kkt-mapping} onto the primal variable $\mathbf{x}$ to study Lipschitz stability and metric regularity of \eqref{eq:ball-qp}. Theorem~3.1 of \cite{qui2014stability} and Theorem~4.1 of \cite{Qui2014linearGE} provide  indirect, similar \emph{inclusion} formulas for coderivatives of the primal part of $\mathcal{S}_{KKT}$, which consist of union of sets parametrized by a continuous variable $v'$; in particular, no simple explicit criterion for equality (which would characterize metric regularity) is given. Tran \cite{tran2018coderivatives} subsequently derived a long list of rather complicated coderivative formulas for the KKT mapping of the extended trust-region problem (cf.\ \cite[Theorems~4.4 and~5.2]{tran2018coderivatives}). However, these results leave two aspects of the coderivative of $\mathcal{S}_{KKT}$ unexplored:
	\begin{itemize}
		\item \textbf{A1} Only the primal variable is studied and analysis involving the dual variable is missing, which is equally important for theoretical analysis and algorithm design \cite{izmailov2015critical,rockafellar1993lagrange};
		\item \textbf{A2} Only coderivative formulas related to stability are studied, whereas graphical derivative formulas are missing. However, they are crucial for algorithm design (cf.\ \cite{hoheisel2012generalized,dias2012newton}). Besides, the existing formulas are rather complicated for practical computation.
	\end{itemize}
	As for \textbf{A1}, some works, e.g., \cite{fiacco1976,fiacco1990,robinson1974}, do address both the primal and the dual variables. Nevertheless, they concern (piecewise) linear-quadratic programming with only linear constraints, or are restricted to abstract discussions of the general case under regularity conditions such as the \emph{strict complementarity condition (SCC)} and the \emph{second-order sufficient condition (SOSC)} (\cite[Theorem~2.1]{robinson1974},\cite[Theorem~5.1,5.2]{fiacco1990},\cite[Theorem~2.1]{fiacco1976}), which may fail for \eqref{eq:ball-qp} and \eqref{eq:ball-nls} when $\mathbf{A}$ or $\mathbf{B}$ is rank-deficient.
	
	Thus, the second major part of this paper (Section~\ref{sec:derivative}) addresses both \textbf{A1} and \textbf{A2} above: after a detailed analysis of $\mathcal{S}_{KKT}$, the discussions split into the simple cases (cf. Section~\ref{sec:simple}) and the hard cases (cf. Section~\ref{sec:hard}). We obtain explicit and relatively simple formulas for the graphical derivative and coderivative of $\mathcal{S}_{KKT}$ (cf.\ Theorem~\ref{thm:gph_der_and_coder_of_kkt_map}) with respect to both the primal and the dual variables, which are all easy for calculation. Moreover, exact equality formula is derived, except for only one inclusion formula for which an example is given showing that this inclusion is strict. An interesting and rather important phenomenon is that, although for \eqref{eq:ball-qp} the dual variable $\lambda$ is uniquely determined by $\mathbf{x}$ whenever $\mathbf{x}\neq\mathbf{0}$, eliminating $\lambda$ makes the formulas for the graphical derivative and coderivative more complicated, not simpler, since the relation between $\lambda$ and $\mathbf{x}$ is intricate.

		\subsection{Main results and organization}
		Our main results can be summarized as follows.
		\begin{enumerate}
			\item Explicit conditions under which neither $\mathcal{S}_{KKT}$ nor $\mathcal{S}$ admits a continuous local selection near a given point are given (cf.\ Theorem~\ref{thm:non-existence_psd} and Proposition~\ref{prop:non_exist_for_nonpsd}).  Corollary~\ref{cor:non_exist_for_nls} provides a counterpart for $\mathcal{S}_{ls}$. Proposition~\ref{prop:point_sense_equivalence_1} presents a generalization on the connection between continuous selections and inner semicontinuity of \cite{michael1956continuousI} from neighborhood to a point-wise sense, which triggers several conditions  under which inner semicontinuity fails (cf.\  Proposition~\ref{prop: the solution mapping is not inner continuous}).
			\item Smooth local selection of $\mathcal{S}_{KKT}$ exists generically (cf.\ Theorem~\ref{thm:Generic_local_section}). Moreover, explicit subsets on which $\mathcal{S}_{KKT}$ admits smooth local selections are given in  Corollary~\ref{cor:generalized_G} and Proposition~\ref{prop:smooth_selection_on_specific_direction}. Corollary~\ref{cor:generic_smooth_select_nls} presents an analogous characterization of $\mathcal{S}_{ls}$.
			\item Explicit formulas for the graphical derivative and coderivative of $\mathcal{S}_{KKT}$ are given in Theorem~\ref{thm:gph_der_and_coder_of_kkt_map}, and an example (cf.\ Example~\ref{eg:of_non_regular}) is constructed to show that the gap between the limiting normal cone and the regular normal cone is strict. 
		\end{enumerate}
		
		The remainder of the paper is organized as follows. After a section collecting basic properties of the QM-ball problem \eqref{eq:ball-qp}, three main sections follow: Section~\ref{sec:isc} addresses the non-existence of continuous selections of both $\mathcal{S}_{KKT}$ and $\mathcal{S}$, Section~\ref{sec:generic} establishes the generic existence of smooth selections of $\mathcal{S}_{KKT}$, and Section~\ref{sec:derivative} is devoted to computing the graphical derivative and coderivative of $\mathcal{S}_{KKT}$. Three appendices complete the paper: Appendix~\ref{app:variational_analy} collects the necessary background in variational analysis and variational geometry, while Appendices~\ref{app:proof_1} and~\ref{app:proof_2} contain the technical proofs.

		\subsection{Notations and terms}
		We assume familiarity with linear algebra, calculus, basic convex analysis, and optimization theory; see \cite{boyd2004,sun2006optimization,rockafellar-1970a} for standard references. In addition to the standard matrix notation $\mathbf{A}^\tp$, $\rank(\mathbf{A})$, $\det(\mathbf{A})$, and $\tr(\mathbf{A})$ for a matrix $\mathbf{A}$, we list below the notation and terminology used throughout the paper unless otherwise stated.
		\begin{itemize}
			
			\item $\mathbb{R}_{+}:=\{x\in\mathbb{R}:x\geq 0\}$, $\mathbb{R}_{-}:=-\mathbb{R}_{+}$, $\mathbb{R}_{++}:=\{x\in\mathbb{R}:x>0\}$, and $\mathbb{R}_{--}:=-\mathbb{R}_{++}$.
			
			\item $\mathbb{R}^n$ and $\mathbb{R}^{m\times n}$ denote the spaces of $n$-dimensional real column vectors and of $m\times n$ real matrices, respectively.
			
			\item $\mathbf{I}_n$ denotes the $n\times n$ identity matrix, and $\mathbf{0}$ denotes a zero matrix or zero vector, with its dimension determined by the context.
			
			\item For $\mathbf{A}\in\mathbb{R}^{m\times n}$, $\im(\mathbf{A})$ and $\ker(\mathbf{A})$ denote the image and kernel of $\mathbf{A}$, respectively.
			
			\item $\inner{\cdot,\cdot}$ denotes the canonical Euclidean inner product on $\mathbb{R}^n$ or $\mathbb{R}^{m\times n}$, and $\norm{\cdot}$ denotes the induced norm, i.e., the Frobenius norm for matrices.
			
			
			\item For $\mathbf{A}\in\mathbb{R}^{m\times n}$, $\mathbf{A}^{\dag}$ denotes the Moore--Penrose pseudoinverse of $\mathbf{A}$.
			
			\item $\Sym(n)$ denotes the vector space of $n\times n$ real symmetric matrices, $\Sym_+(n)\subseteq \Sym(n)$ the cone of positive semidefinite matrices, and $\Sym_{++}(n)$ the interior of $\Sym_+(n)$.
			
			\item $\O(n)$ denotes the orthogonal group of the Euclidean space $(\mathbb{R}^n,\inner{\cdot,\cdot})$.
			
			\item For $R\geq 0$, let $\mathcal{B}(R):=\{\mathbf{x}\in\mathbb{R}^n:\norm{\mathbf{x}}\leq R\}$, where the dimension $n$ is clear from the context. When $R=1$, we write $\mathcal{B}$ for $\mathcal{B}(1)$.
			
			\item The metric and topological structures on $\mathbb{R}^n$ and $\mathbb{R}^{m\times n}$ are induced by $\norm{\cdot}$. Hence standard notions, such as limits, open and closed sets, neighborhoods, continuity, and convexity, are understood in their usual sense.
			
			\item A property is said to be \emph{generic}, or to hold \emph{generically}, if it holds on a dense subset.
			
			\item Let $g:\mathbb{R}^N\times \mathbb{R}^M\to \mathbb{R}^P$ be differentiable. Then $d_{\mathbf{x}}g$ denotes its partial differential with respect to $\mathbf{x}$, and $J_{\mathbf{x}}g$ denotes the corresponding partial Jacobian matrix with respect to the canonical bases.
			
		\end{itemize}
		\section{Basics on $\mathcal{S}_{KKT}$}\label{sec:basiclsp}
		\numberwithin{equation}{section}
		\setcounter{equation}{0} 
		
		In this section, we present fundamental properties of the KKT system associated with \eqref{eq:ball-qp}, which is restated below:
		\begin{equation*}
			\begin{array}{rl}
				\min_{\mathbf{x}}\quad &\frac{1}{2}\mathbf{x}^\tp\mathbf{Ax}+\mathbf{b}^\tp\mathbf{x}+c\\
				\text{s.t. }& \norm{\mathbf{x}}^2\leq R^2.
			\end{array}
		\end{equation*}
		We first introduce notation for the eigenvalue decomposition of a real symmetric matrix, which will be used throughout the paper.
		
		\textbf{ballQP}: Given $\mathbf{A}\in\Sym(n)$, by the real spectral theorem for symmetric matrices (cf.\ \cite[Theorem~7.29]{axler2024linear}), there exist $\mathbf{U}\in \O(n)$, integers $r,s\geq 0$, scalars $\lambda_1\geq \lambda_2\geq \cdots \geq \lambda_r>\mu_0:=0>\mu_1>\mu_2>\cdots >\mu_s$, and integers $d_1,\dots,d_s\geq 1$ with $r+\sum_{i=1}^s d_i\leq n$ such that
		\begin{equation}\label{eq:eigen_decom}
			\mathbf{A}=\mathbf{U}\diag(\Lambda_0,\mu_1\mathbf{I}_{d_1},\dots,\mu_{s}\mathbf{I}_{d_s},\mathbf{0})\mathbf{U}^{\tp},
		\end{equation}
		where $\Lambda_0:=\diag(\lambda_1,\dots,\lambda_r)$. We define $d_0=0$, $n_0:=r$, $n_j:=n_{j-1}+d_{j}=r+\sum_{i=1}^j d_i$ for $1\leq j\leq s$, and $n_{s+1}:=n$; here we adopt the convention that $\sum_{i\in\emptyset} d_i=0$. In particular, when $s=0$, the conditions on $\mu_i$ and $d_i$ are vacuous and $\mu_s$ is understood as $\mu_0=0$.
		Furthermore, for $(\mathbf{A},\mathbf{b},c,R)\in\mathbb{U}$, let $\mathbf{c}:=\mathbf{U}^\tp \mathbf{b}=(c_1,\dots,c_n)^\tp$, $d_{s+1}:=n-n_s$, and
		\[
		q_i:=\sum_{j=1}^{d_i}c^2_{j+n_{i-1}}\qquad (i=1,\dots,s+1).
		\]
		We also denote $\mathbf{c}_1:=(c_1,\dots,c_r)^\tp$, $\mathbf{c}_2:=(c_{r+1},\dots,c_{n_s})^\tp$, and $\mathbf{c}_3:=(c_{n_s+1},\dots,c_{n})^\tp$. By convention, if $r=0$, then $\mathbf{c}_1=\emptyset$; if $s=0$, then $\mathbf{c}_2=\emptyset$; and if $n_s=n$, then $\mathbf{c}_3=\emptyset$.
		
		For $\xi=(\mathbf{A},\mathbf{b},c,R)\in \mathbb{U}$, using the notation in \textbf{ballQP}, we define
		\begin{equation}\label{eq:fnc_ind}
			\mathcal{I}(\lambda;\xi):=\norm{(\mathbf{A}+2\lambda\mathbf{I}_n)^\dag \mathbf{b}}^2-R^2,
		\end{equation}
		and
		\begin{equation}\label{eq:indicator}
			\Delta(\xi):=\inf_{0\leq \lambda\leq  -\frac{\mu_s}{2}}\mathcal{I}(\lambda;\xi),\qquad \mathbb{M}(\xi):=\argmin_{0\leq \lambda\leq  -\frac{\mu_s}{2}}\mathcal{I}(\lambda;\xi),
		\end{equation}
		where, by the convention $\mu_0:=0$, the interval $[0,-\frac{\mu_s}{2}]$ degenerates to $\{0\}$ when $s=0$. In particular, when $s=0$, i.e., when $\mathbf{A}$ is positive semidefinite, $\Delta(\xi)=\mathcal{I}(0;\xi)=\norm{\mathbf{A}^\dag \mathbf{b}}^2-R^2$ and $\mathbb{M}(\xi)=\{0\}$.
		By definition, $\mathcal{I}(\lambda;\xi)\geq -R^2$ for every $\xi\in \mathbb{U}$ and $\lambda\geq 0$, which ensures that $\Delta(\xi)$ is well defined as a real number. The following lemma shows that, for every $\xi\in\mathbb{U}$, the infimum $\Delta(\xi)$ is attained, i.e., $\mathbb{M}(\xi)\neq \emptyset$. Note that this result cannot be derived directly from the extreme value theorem on a compact set, since the function $\mathcal{I}(\cdot;\xi)$ is not continuous on $[0, -\frac{\mu_s}{2}]$ when $\mathbf{A}$ is not positive definite.
		
		\begin{lemma}\label{lem:compact_multplier}
			For every $\xi=(\mathbf{A},\mathbf{b},c,R)\in \mathbb{U}$, the infimum $\Delta(\xi)$ is attained, that is, $\mathbb{M}(\xi)\neq \emptyset$.
			
			Moreover, $\mathcal{I}(\cdot;\xi)$ is  decreasing on $(-\frac{\mu_s}{2},+\infty)$ and has a unique zero there if and only if $\lim_{\lambda\to (-\frac{\mu_s}{2})^+}\mathcal{I}(\lambda;\xi)>0$ or $\lim_{\lambda\to (-\frac{\mu_s}{2})^+}\mathcal{I}(\lambda;\xi)=+\infty$.
		\end{lemma}
		Since the proof of this lemma is somewhat lengthy, we defer it to Appendix~\ref{app:proof_of_compact_multiplier} to streamline the main text.
		
		We next establish basic properties of the KKT mapping $\mathcal{S}_{KKT}$. To this end, for any $\xi=(\mathbf{A},\mathbf{b},c,R)\in\mathbb{U}$ and $\lambda\in \mathbb{R}$, let
		\begin{equation}\label{eq:sol_w.r.t._multiplier}
			\mathbf{x}_0(\lambda):=-(\mathbf{A}+2\lambda \mathbf{I}_n)^\dag\mathbf{b},
		\end{equation}
		and
		\begin{equation}\label{eq:moore-penrose_sol}
			\mathbb{D}(\xi):=(-\mathbf{A}^\dag\mathbf{b}+\ker(\mathbf{A}))\cap \mathcal{B}(R).
		\end{equation}
		
		\begin{proposition}\label{prop:KKT systems}
			For every $\xi=(\mathbf{A},\mathbf{b},c,R)\in\mathbb{U}$, the KKT solution set is nonempty and given by
			\begin{equation}\label{eq:kkt_1}
				\mathcal{S}_{KKT}(\xi)=\{(\mathbf{x},\lambda)\in\mathbb{R}^n\times \mathbb{R}:
				(\mathbf{A}+2\lambda\mathbf{I}_n)\mathbf{x}+\mathbf{b}=\mathbf{0};
				\lambda(\norm{\mathbf{x}}^2-R^2)=0;
				\lambda\geq 0;
				\norm{\mathbf{x}}^2-R^2\leq 0\}.
			\end{equation}
			More precisely, the following statements hold:
			\begin{enumerate}
				\item If $\mathbf{A}=\mathbf{0}$, then
				\begin{equation}\label{eq:sol_for_zero}
					\mathcal{S}_{KKT}(\xi)=\begin{cases}
						\{(-\frac{R}{\norm{\mathbf{b}}}\mathbf{b},\frac{\norm{\mathbf{b}}}{2R})\}, &\mathbf{b}\neq \mathbf{0};\\
						\mathcal{B}(R)\times \{0\},&\mathbf{b}=\mathbf{0}.
					\end{cases}
				\end{equation}
				\item If $s=0$ (i.e., $\mathbf{A}$ is positive semidefinite) and $\mathbf{A}\neq \mathbf{0}$, then
				\begin{equation}\label{eq:sol_for_psd}
					\mathcal{S}_{KKT}(\xi)=\begin{cases}
						\{(\mathbf{x}_0(\lambda_0),\lambda_0)\},&\Delta(\xi)>0 \text{ or } (\Delta(\xi)\leq 0 \text{ and } \mathbf{c}_3\neq\mathbf{0});\\
						\mathbb{D}(\xi)\times\{0\},&\Delta(\xi)\leq 0 \text{ and } (\mathbf{c}_3=\mathbf{0} \text{ or }\mathbf{c}_3=\emptyset),
					\end{cases}
				\end{equation}
				where $\lambda_0$ is the unique positive zero of $\mathcal{I}(\cdot;\xi)$.
				
				\item If $s>0$, then the following holds:
				\begin{equation}\label{eq:special_sol}
					\mathcal{S}_{KKT}(\xi)\cap\{(\mathbf{x},\lambda)\in \mathbb{R}^n\times\mathbb{R}:\lambda>-\frac{\mu_s}{2}\}\neq\emptyset\Longleftrightarrow q_s>0 \text{ or } \mathcal{I}(-\frac{\mu_s}{2};\xi)>0.
				\end{equation}
				Moreover, if $\mathcal{I}(-\frac{\mu_s}{2};\xi)>0$, then the set $\mathcal{S}_{KKT}(\xi)\cap\{(\mathbf{x},\lambda)\in\mathbb{R}^n\times\mathbb{R}:\lambda>-\frac{\mu_s}{2}\}$ is a singleton.
			\end{enumerate}
		\end{proposition}
		We defer the detailed proofs to Appendix~\ref{app:proof_of_kkt} to keep the main discussion focused.

\section{Pathlogical Properties of $\mathcal{S}_{KKT}$}\label{sec:isc}

In this section, we prove that, in general, there is no continuous selection of the KKT mapping $\mathcal{S}_{KKT}$ defined in \eqref{eq:kkt-mapping}. A brief subsection is then devoted to the inner semicontinuity of $\mathcal{S}_{KKT}$, a topic previously explored in \cite{Leetam2012stabilityQP}. Here, we focus on the failure of inner semicontinuity, given the close relationship between this property and the existence of continuous selections.


\subsection{Nonexistence of continuous selections}

While $\mathcal{S}_{KKT}$ is known to be outer semicontinuous on $\mathbb{U}$ \cite[Theorem~2.1]{Leetam2012stabilityQP}, and the same property holds for $\mathcal{S}$ by \cite[Theorem~3A.4]{Rockafellar2014implicitfunctionsandsolutionmapping}, in general neither set-valued mapping admits a continuous selection. Indeed, this nonexistence occurs in any dimension, as the following theorem and proposition show.

\begin{theorem}\label{thm:non-existence_psd}
For $\xi=(\mathbf{A},\mathbf{b},c,R)\in\mathbb{U}$, with the notation in \textbf{ballQP}, assume that $\xi$ satisfies
\begin{enumerate}
	\item[$(a)$] $\mathbf{A}$ is positive semidefinite but $r<n$.
	\item[$(b)$] $\mathbf{c}:=\mathbf{U}^\tp \mathbf{b}$ has the form $(c_1,\dots,c_r,0,\dots,0)^\tp=(\mathbf{c}_1^\tp,\mathbf{0})^{\tp}$ with $\mathbf{c}_1\in\mathbb{R}^r$;
	\item[$(c)$] $\Delta(\xi)<0$, where $\Delta$ is defined in \eqref{eq:indicator}.
\end{enumerate}
Then there is no neighborhood $\mathcal{U}$ of $\xi$ admitting a selection $s$ of $\mathcal{S}_{KKT}$ that is continuous at $\xi$, and no neighborhood $\mathcal{U}$ of $\xi$ admitting a selection $s$ of $\mathcal{S}$ that is continuous at $\xi$. In particular, neither $\mathcal{S}_{KKT}$ nor $\mathcal{S}$ admits a continuous local selection over any neighborhood of $\xi$.
\end{theorem}
\begin{proof}
Throughout the proof, we use the notation defined in \textbf{ballQP}. Define $\alpha=\left|\frac{\Delta(\xi)}{2}\right|>0$ and $\beta=\min\{\alpha,R^2\}>0$. By assumption~(a), there is an $i_0$ satisfying $r<i_0\leq n$. Consider the smooth curve $\boldsymbol{\xi}(t):=(\mathbf{A}(t),\mathbf{b}(t),c(t),R(t))$ on $\mathbb{R}$ defined by
\begin{equation}\label{eq: the goast curve}\begin{aligned}
		&\mathbf{A}(t):=\begin{cases}
			\mathbf{U}(\diag(\boldsymbol{\Lambda}_0,\mathbf{0})+e^{-\frac{2}{t^2}}\mathbf{E}_{i_0,i_0})\mathbf{U}^\tp, &t\neq 0,\\
			\mathbf{A},&t=0,
		\end{cases}\\
		&\mathbf{b}(t):=\begin{cases}
			\mathbf{U}(\mathbf{c}+\sqrt{\alpha}\, e^{-\frac{2}{t^2}}\sin(\frac{1}{t})\mathbf{e}_{i_0}),&t\neq 0,\\
			\mathbf{b},&t=0,
		\end{cases}\\
		&R(t):=(R^2+\frac{1}{4}\beta \cos(t))^{\frac{1}{2}}>0, \quad c(t) \text{ being any smooth curve with }c(0)=c,
	\end{aligned}
\end{equation}
where $\mathbf{E}_{i_0,i_0}$ denotes the $n\times n$ matrix whose $(i_0,i_0)$-entry equals $1$ and all other entries equal $0$, and $\mathbf{e}_i$ denotes the $n$-dimensional column vector whose $i$-th entry equals $1$ and all other entries equal $0$. Clearly, $\xi(0)=\xi$ and $\mathbf{A}(t)$ is positive semidefinite for any $t\in\mathbb{R}$. By direct calculation, we obtain that along $\xi(t)$,
\begin{equation}\label{eq: typical optimal solution of counterexample in higher dimensional space}
	(\mathbf{A}(t))^{\dag}\mathbf{b}(t)=\begin{cases}
		\mathbf{U} ((\lambda_1^{-1}c_1,\dots,\lambda_r^{-1}c_r,0,\dots,0)^\tp+\sqrt{\alpha}\sin(\frac{1}{t})\mathbf{e}_{i_0}),&t\neq 0,\\
		\mathbf{U} (\lambda_1^{-1}c_1,\dots,\lambda_r^{-1}c_r,0,\dots,0)^\tp,&t=0.
	\end{cases}
\end{equation}
Since $\Delta(\xi)<0$ and $\mathbf{A}$ is positive semidefinite, by \eqref{eq:indicator}, \eqref{eq:explicit_formu_for_index} and \eqref{eq:explicit_form_for_index_1}, $-2\alpha=\Delta(\xi)=\mathcal{I}(0;\xi)=\sum_{k=1}^r\frac{c^2_k}{\lambda_{k}^2}-R^2<0$. Moreover, since $\beta\leq \alpha$ by definition and $\mathbf{A}(t)$ is positive semidefinite for any $t\in\mathbb{R}$, by \eqref{eq:explicit_form_for_index_1} and \eqref{eq:indicator} we obtain that
\[\begin{aligned}
	\Delta(\xi(t))=\mathcal{I}(0;\xi(t))&=\sum_{k=1}^r\frac{c^2_k}{\lambda_{k}^2}+\alpha\sin^2(\frac{1}{t})-(R^2+\frac{1}{4}\beta\cos(t))\\ &=-2\alpha-\frac{1}{4}\beta\cos(t)+\alpha \sin^2(\frac{1}{t})\\
	& \leq -\alpha -\frac{1}{4}\beta\cos(t)\leq -\alpha+\frac{1}{4}\beta<0,\quad \forall t\neq 0.\end{aligned}\]
Note that
\[\ker(\mathbf{A}(t))=\begin{cases}
	\spn\{\mathbf{U}\mathbf{e}_{r+1},\dots,\mathbf{U}\mathbf{e}_{i_0-1},\mathbf{U}\mathbf{e}_{i_0+1},\dots,\mathbf{U}\mathbf{e}_n\},&t\neq 0,\\
	\spn\{\mathbf{U}\mathbf{e}_{r+1},\dots,\mathbf{U}\mathbf{e}_n\},&t=0.
\end{cases}\]
Therefore, by \eqref{eq:sol_for_psd} and \eqref{eq: typical optimal solution of counterexample in higher dimensional space}\footnote{Here the condition ``$\mathbf{c}_3=\mathbf{0}$ or $\mathbf{c}_3=\emptyset$'' in \eqref{eq:sol_for_psd} is understood with respect to the eigenvalue decomposition of $\mathbf{A}(t)$ itself and is equivalent to $\mathbf{b}(t)\in\im(\mathbf{A}(t))$, which indeed holds; hence \eqref{eq: solution mapping of the counterexample in higher dimension} follows.}, the KKT solution set along $\xi(t)$ is of the form
\begin{equation}\label{eq: solution mapping of the counterexample in higher dimension}
	\mathcal{S}_{KKT}(\xi(t))=
	\begin{cases}
		\left\{(-\mathbf{U}(\boldsymbol{\eta},\mathbf{y}^\tp)^\tp,0):
		\begin{gathered}
			\mathbf{y}=(\mathbf{y}_{r+1},\dots,\mathbf{y}_{n})^\tp\in\mathbb{R}^{n-r},\\
			\norm{\mathbf{y}}^2\leq R^2(t)-\displaystyle\sum_{k=1}^{r}\frac{c_k^2}{\lambda_k^2},\quad
			\mathbf{y}_{i_0}=\sqrt{\alpha}\sin\Bigl(\frac{1}{t}\Bigr)
		\end{gathered}
		\right\}, & t\neq 0,\\[1.5ex]
		\left\{(-\mathbf{U}(\boldsymbol{\eta},\mathbf{y}^\tp)^\tp,0):
		\mathbf{y}=(\mathbf{y}_{r+1},\dots,\mathbf{y}_{n})^\tp\in\mathbb{R}^{n-r},\
		\norm{\mathbf{y}}^2\leq 2\alpha\right\}, & t=0,
	\end{cases}
\end{equation}
with $\boldsymbol{\eta}:=(\lambda_1^{-1}c_1,\dots,\lambda_r^{-1}c_r)$.

Now we prove the pointwise statement. Suppose that, for some neighborhood $\mathcal{U}$ of $\xi$, there exists a selection $s$ of $\mathcal{S}_{KKT}$ over $\mathcal{U}$ that is continuous at $\xi$. For $|t|$ sufficiently small we have $\xi(t)\in\mathcal{U}$. Writing $s(\xi(t))=(\mathbf{s}_1(\xi(t)),s_2(\xi(t)))$, the representation \eqref{eq: solution mapping of the counterexample in higher dimension} shows that, for every sufficiently small $t\neq0$, the $i_0$-th component of $\mathbf{U}^\tp \mathbf{s}_1(\xi(t))$ equals $-\sqrt{\alpha}\sin(\frac{1}{t})$, which has no limit as $t\to0$. This contradicts the continuity of $s$ at $\xi$; hence no such selection exists.

Since $\mathbf{A}(t)$ is positive semidefinite for any $t\in\mathbb{R}$, problem~\eqref{eq:ball-qp} is convex; thus, by \cite{rockafellar-1970a}, $\mathcal{S}(\xi(t))=\pi(\mathcal{S}_{KKT}(\xi(t)))$ for any $t\in\mathbb{R}$, where $\pi:\mathbb{R}^n\times\mathbb{R}\to\mathbb{R}^n$ denotes the natural projection onto the first component. By \eqref{eq: solution mapping of the counterexample in higher dimension}, every element of $\mathcal{S}(\xi(t))$ with $t\neq0$ has the form $-\mathbf{U}(\boldsymbol{\eta},\mathbf{y}^\tp)^\tp$ with $\mathbf{y}_{i_0}=\sqrt{\alpha}\sin(\frac{1}{t})$. Therefore the same argument shows that no selection of $\mathcal{S}$ over a neighborhood of $\xi$ is continuous at $\xi$.\qed
\end{proof}
As a byproduct, the proof of Theorem~\ref{thm:non-existence_psd} carries over, with little modification, to problem \eqref{eq:ball-nls}---the linear least-squares problem with a ball constraint---which we record as a corollary below.

\begin{corollary}\label{cor:non_exist_for_nls}
Given $\boldsymbol{\xi}_0=(\mathbf{B}_0,\mathbf{r}_0,R_0)$ with $r:=\rank(\mathbf{B}_0)$, let $\mathbf{B}_0=\mathbf{P}\begin{pmatrix}
	\boldsymbol{\Sigma}_0&\mathbf{0}\\
	\mathbf{0}&\mathbf{0}
\end{pmatrix}\mathbf{Q}^\tp$ be the singular value decomposition of $\mathbf{B}_0$, where $\mathbf{P}\in\O(m)$, $\mathbf{Q}\in\O(n)$, $\boldsymbol{\Sigma}_0=\diag(\sigma_1,\dots,\sigma_r)$ with $\sigma_1\geq \cdots\geq \sigma_r>0$. Denote $\mathbf{g}:=\mathbf{P}^{\tp}{\mathbf{r}}_0=(g_1,\dots,g_m)^\tp$.

Suppose $r<\min\{m,n\}$ and $\norm{\mathbf{B}_0^\dag\mathbf{r}_0}-R_0<0$. If there exists $i_0\in\{r+1,\dots,\min\{m,n\}\}$ such that $g_{i_0}=0$, then there is no continuous local selection of $\mathcal{S}_{ls}$ over any neighborhood of $\boldsymbol{\xi}_0$.
\end{corollary}
\begin{proof}
Note that $\frac{1}{2}\norm{\mathbf{Bx}-\mathbf{r}}^2=\frac{1}{2}\mathbf{x}^\tp\mathbf{B}^\tp\mathbf{B}\mathbf{x}-\mathbf{r}^\tp\mathbf{B}\mathbf{x}+\frac{1}{2}\mathbf{r}^\tp\mathbf{r}$. Set $\alpha:=\frac{1}{2}(R_0^2-\norm{\mathbf{B}_0^\dag\mathbf{r}_0}^2)>0$ and $\beta:=\min\{\alpha,R_0^2\}>0$, and define
\begin{equation}\label{eq: the goast curve1}\begin{aligned}
		&\mathbf{B}(t):=\begin{cases}
			\mathbf{P}(\diag(\boldsymbol{\Sigma}_0,\mathbf{0})+e^{-\frac{1}{t^2}}\mathbf{E}_{i_0,i_0})\mathbf{Q}^\tp, &t\neq 0,\\
			\mathbf{B}_0,&t=0,
		\end{cases}\\
		&\mathbf{r}(t):=\begin{cases}
			\mathbf{P}(\mathbf{g}+\sqrt{\alpha}\, e^{-\frac{1}{t^2}}\sin(\frac{1}{t})\mathbf{e}_{i_0}),&t\neq 0,\\
			\mathbf{r}_0,&t=0,
		\end{cases}\\
		&R(t)=(R_0^2+\frac{1}{4}\beta \cos(t))^{\frac{1}{2}}>0,
	\end{aligned}
\end{equation}
where $\mathbf{E}_{i_0,i_0}$ denotes the $m\times n$ matrix whose $(i_0,i_0)$-entry equals $1$ and all other entries equal $0$, and $\mathbf{e}_i$ denotes the $m$-dimensional column vector whose $i$-th entry equals $1$ and all other entries equal $0$. Then $\mathbf{A}(t):=\mathbf{B}^\tp(t)\mathbf{B}(t)$, $\mathbf{b}(t):=-\mathbf{B}^\tp(t)\mathbf{r}(t)$, and $c(t):=\frac{1}{2}\mathbf{r}^\tp(t)\mathbf{r}(t)$ have a form similar to the ``ghost'' curve \eqref{eq: the goast curve} constructed in the proof of Theorem~\ref{thm:non-existence_psd}, possibly differing in notation and sign; here the assumption $g_{i_0}=0$ guarantees that the perturbation term appears at the same order $e^{-\frac{2}{t^2}}$. The proof of the corollary then follows from that of Theorem~\ref{thm:non-existence_psd}.\qed
\end{proof}
\begin{remark}
Note that Corollary~\ref{cor:non_exist_for_nls} implies that the optimal solution mapping of the unconstrained linear least-squares problem also has no continuous local selection at $(\mathbf{B},\mathbf{r})$ satisfying the conditions of Corollary~\ref{cor:non_exist_for_nls}. This is because the unconstrained problem can be viewed as the constrained one with $R=+\infty$ (and hence $\Delta(\mathbf{B},\mathbf{r},R)<0$ holds automatically).
\end{remark}
For $\xi=(\mathbf{A},\mathbf{b},c,R)\in\mathbb{U}$ with $\mathbf{A}\notin\Sym_+(n,\mathbb{R})$, we also provide a sufficient condition for the nonexistence of a (local) continuous selection near $\xi$, as shown in the following proposition. Unlike the proof of Theorem~\ref{thm:non-existence_psd}, the present argument requires multiple curves, depending on the initial point in the graph. To keep the notation simple, this condition is less general than the one in Theorem~\ref{thm:non-existence_psd} for the convex case, but a more involved analysis can generalize it along similar lines. We write $\mathbb{S}^{n-1}(R):=\{\mathbf{x}\in\mathbb{R}^n:\norm{\mathbf{x}}=R\}$ for $R>0$.
\begin{proposition}\label{prop:non_exist_for_nonpsd}
Let $n\geq 3$, and let $\xi=(\mathbf{A},\mathbf{b},c,R)\in\mathbb{U}$. With the notation introduced in \textbf{ballQP}, assume that $\xi$ satisfies the following conditions:
\begin{enumerate}
	\item[$(A1)$] $\mathbf{A}$ has zero eigenvalues and exactly one distinct negative eigenvalue of multiplicity two; that is, $s=1$, $d_1=2$, and $r+d_1<n$;
	
	\item[$(A2)$] $\mathcal{I}(0;\xi)<0$;
	
	\item[$(A3)$] $\mathbf{c}_2=\mathbf{c}_3=\mathbf{0}$.
\end{enumerate}
Then there is no neighborhood $\mathcal{U}$ of $\xi$ admitting a selection $s$ of $\mathcal{S}_{KKT}$ that is continuous at $\xi$. In particular, $\mathcal{S}_{KKT}$ admits no continuous selection on any neighborhood of $\xi$.
\end{proposition}
\begin{proof}
Under assumptions $(A1)$ and $(A3)$, and using the notation introduced in \textbf{ballQP}, we obtain
\[
\mathbf{A}=\mathbf{U}\diag(\mathbf{\Lambda}_0,\mu_1\mathbf{I}_{2},\mathbf{0})\mathbf{U}^\tp,\qquad
\mathbf{c}:=\mathbf{U}^\tp \mathbf{b}=(\mathbf{c}_1^\tp,\mathbf{0},\mathbf{0})^\tp,
\]
where $\mu_1<0$, $d_1=2$, $\mathbf{c}_1\in\mathbb{R}^r$, and $\mathbf{\Lambda}_0=\diag(\lambda_1,\dots,\lambda_r)$ with $\lambda_1\geq\cdots\geq\lambda_r>0$. Let $\mathbf{c}_1=(c_1,\dots,c_r)^\tp$ and $v:=n-d_1-r\geq 1$. Then
\begin{equation*}
	\begin{aligned}
		\mathcal{I}(\lambda;\xi)
		&=\norm{(\diag(\mathbf{\Lambda}_0,\mu_1\mathbf{I}_{2},\mathbf{0})+2\lambda \mathbf{I}_n)^{\dag}\mathbf{c}}^2-R^2\\
		&=\norm{(\mathbf{\Lambda}_0+2\lambda \mathbf{I}_r)^{-1}\mathbf{c}_1}^2-R^2
		=\sum_{i=1}^r\frac{c_i^2}{(\lambda_i+2\lambda)^2}-R^2.
	\end{aligned}
\end{equation*}
The formula above shows that $\mathcal{I}(\cdot;\xi)$ is decreasing on $\mathbb{R}_+$, so assumption $(A2)$ implies that
\begin{equation}\label{eq:some_constant}
	\alpha_1:=\mathcal{I}(0;\xi)=\sum_{i=1}^r\frac{c_i^2}{\lambda_i^2}-R^2<0,
	\quad
	\alpha_2:=\mathcal{I}\Bigl(-\frac{\mu_1}{2};\xi\Bigr)=\sum_{i=1}^r\frac{c_i^2}{(\lambda_i-\mu_1)^2}-R^2<0,
\end{equation}
and $\mathcal{I}(\cdot;\xi)$ does not vanish on $\mathbb{R}_+$. Note that for $\lambda>0$ with $\lambda\neq-\frac{\mu_1}{2}$, the matrix $\mathbf{A}+2\lambda\mathbf{I}_n$ is invertible, so the stationary system $(\mathbf{A}+2\lambda\mathbf{I}_n)\mathbf{x}+\mathbf{b}=\mathbf{0}$ has a unique solution $\mathbf{x}=-(\mathbf{A}+2\lambda\mathbf{I}_n)^{-1} \mathbf{b}=-(\mathbf{A}+2\lambda\mathbf{I}_n)^\dag \mathbf{b}$. This fact, together with the complementarity condition $\lambda(\norm{\mathbf{x}}^2-R^2)=0$ in the KKT system \eqref{eq:kkt_1} and the properties of the Moore--Penrose pseudoinverse, implies that
\begin{equation}\label{eq:kkt_eg}
	\begin{aligned}
		&\mathcal{S}_{KKT}(\xi)=(\mathbb{D}(\xi)\times \{0\})\cup \bigl(\mathbb{B}(\xi)\times\{-\frac{\mu_1}{2}\}\bigr),\\
		&\mathbb{D}(\xi):=(-\mathbf{A}^\dag\mathbf{b}+\ker(\mathbf{A}))\cap \mathcal{B}(R)
		=\{-\mathbf{U}((\mathbf{\Lambda}_0^{-1}\mathbf{c}_1)^\tp,\mathbf{0},\mathbf{y}^\tp)^\tp:
		\mathbf{y}\in \mathbb{R}^{v},\ \norm{\mathbf{y}}^2\leq -\alpha_1\};\\
		&\mathbb{B}(\xi):=\{-\mathbf{U}(((\mathbf{\Lambda}_0-\mu_1\mathbf{I}_r)^{-1}\mathbf{c}_1)^\tp,\mathbf{z}^\tp,\mathbf{0})^\tp:
		\mathbf{z}\in\mathbb{R}^{2},\ \norm{\mathbf{z}}^2= -\alpha_2\}.
	\end{aligned}
\end{equation}

Suppose, to the contrary, that there exist a neighborhood $\mathcal{N}$ of $\xi$ and a selection $s$ of $\mathcal{S}_{KKT}$ over $\mathcal{N}$ that is continuous at $\xi$. We derive a contradiction by considering the possible choices of $s(\xi)\in\mathcal{S}_{KKT}(\xi)$ given by \eqref{eq:kkt_eg}.
\begin{itemize}
	\item[(i)] $s(\xi)=(\mathbf{s}_1(\xi),s_2(\xi))\in\mathbb{D}(\xi)\times\{0\}$: then a construction analogous to that in Theorem~\ref{thm:non-existence_psd} applies. Specifically, define the curve $\xi_1(t)=(\mathbf{A}_1(t),\mathbf{b}_1(t),\tilde{c}_1(t),R_1(t))$ by
	\begin{equation*}
		\begin{aligned}
			\mathbf{A}_1(t)&:=\begin{cases}
				\mathbf{U}\diag(\mathbf{\Lambda}_0,\mu_1\mathbf{I}_{2},e^{-\frac{1}{t^2}},\mathbf{0})\mathbf{U}^\tp,&t\neq 0;\\
				\mathbf{A},&t=0,
			\end{cases}\\
			\mathbf{b}_1(t)&:=\begin{cases}
				\mathbf{U}(\mathbf{c}_1^\tp,\mathbf{0},\sqrt{\frac{-\alpha_1}{2}}\sin(\frac{1}{t})e^{-\frac{1}{t^2}},\mathbf{0})^\tp,&t\neq 0;\\
				\mathbf{b},&t=0,
			\end{cases}\\
			R_1(t)&:=\sqrt{R^2+\arctan^2(t)},\quad \tilde{c}_1(t) \text{ being an arbitrary smooth function with }\tilde{c}_1(0)=c.
		\end{aligned}
	\end{equation*}
	Then $\xi_1(\cdot)$ is smooth and hence $s(\xi_1(\cdot))$ is continuous at $t=0$. A direct calculation gives
	\[
	\mathcal{I}(0;\xi_1(t))=\alpha_1-\frac{\alpha_1}{2}\sin^2(\frac{1}{t})-\arctan^2(t)<0
	\]
	for every $t\neq 0$. The argument leading to \eqref{eq:kkt_eg} therefore applies to $\xi_1(t)$ for $t\neq0$, and hence
	\begin{equation*}
		\begin{aligned}
			&\mathcal{S}_{KKT}(\xi_1(t))=(\mathbb{D}(\xi_1(t))\times \{0\})\cup \bigl(\mathbb{B}(\xi_1(t))\times\{-\frac{\mu_1}{2}\}\bigr),\\
			&\mathbb{D}(\xi_1(t)):=\{-\mathbf{U}
			((\mathbf{\Lambda}_0^{-1}\mathbf{c}_1)^\tp,\mathbf{0},\sqrt{-\frac{\alpha_1}{2}}\sin(\frac{1}{t}),\mathbf{y}^\tp)^\tp:\mathbf{y}\in \mathbb{R}^{n-r-3}\}\cap \mathcal{B}(R_1(t));\\
			&\mathbb{B}(\xi_1(t)):=\{-\mathbf{U}
			(((\mathbf{\Lambda}_0-\mu_1\mathbf{I}_r)^{-1}\mathbf{c}_1)^\tp,\mathbf{z}^\tp,\frac{\sqrt{-\frac{\alpha_1}{2}}\sin(\frac{1}{t})e^{-\frac{1}{t^2}}}{e^{-\frac{1}{t^2}}-\mu_1},\mathbf{0})^\tp:\mathbf{z}\in\mathbb{R}^2\}\cap \mathbb{S}^{n-1}(R_1(t)).
		\end{aligned}
	\end{equation*}
	\begin{enumerate}
		\item If there exists $t_k\neq 0$ and $t_k\to 0$ such that $s(\xi_1(t_k))=(\mathbf{s}_1(\xi_1(t_k)),s_2(\xi_1(t_k)))\in \mathbb{D}(\xi_1(t_k))\times\{0\}$, then the $(r+3)$-rd component of $\mathbf{U}^\tp\mathbf{s}_1(\xi_1(t_k))$ must equal $-\sqrt{-\frac{\alpha_1}{2}}\sin(\frac{1}{t_k})$ for $t_k\neq 0$, which has no limit as $t\to0$; this contradicts the continuity of $s$ at $\xi$.
		\item If there exists $t_k\neq 0$ and $t_k\to 0$ such that $s(\xi_1(t_k))=(\mathbf{s}_1(\xi_1(t_k)),s_2(\xi_1(t_k)))\in \mathbb{B}(\xi_1(t_k))\times\{-\frac{\mu_1}{2}\}$, then, since the last $n-r-3$ components of $\mathbf{U}^\tp\mathbf{s}_1(\xi_1(t_k))$ are zero and its $(r+3)$-rd component tends to $0$ as $t_k\to0$, the continuity of $s$ at $\xi$ together with \eqref{eq:kkt_eg} implies that
		\[
		\mathbf{s}_1(\xi)=-\mathbf{U}((\mathbf{\Lambda}_0^{-1}\mathbf{c}_1)^\tp,\mathbf{0},\mathbf{0})^\tp,
		\]
		whose norm equals $\sqrt{\sum_{i=1}^r \frac{c_i^2}{\lambda_i^2}}<R\leq R_1(t_k)$ by \eqref{eq:some_constant}. But every vector in $\mathbb{B}(\xi_1(t_k))$ has norm $R_1(t_k)$, contradicting the continuity of $s$ at $\xi$.
	\end{enumerate}
	\item[(ii)] When $s(\xi)=(\mathbf{s}_1(\xi),s_2(\xi))\in\mathbb{B}(\xi)\times\{-\frac{\mu_1}{2}\}$, the fact that $\mu_1$ has multiplicity two plays an essential role. By \eqref{eq:kkt_eg}, there exists $\mathbf{z}_0\in\mathbb{R}^2$ with $\norm{\mathbf{z}_0}^2=-\alpha_2>0$ such that
	\begin{equation}\label{eq:reference_point}
		\mathbf{s}_1(\xi)=-\mathbf{U}\big(((\mathbf{\Lambda}_0-\mu_1\mathbf{I}_r)^{-1}\mathbf{c}_1)^\tp,\mathbf{z}_0^\tp,\mathbf{0}\big)^\tp.\end{equation}
	Choose $\tilde{\mathbf{z}}_0\in\mathbb{R}^2$ such that $\{\mathbf{z}_0,\tilde{\mathbf{z}}_0\}$ is a basis of $\mathbb{R}^2$. Define $\xi_2(t)=(\mathbf{A}_2(t),\mathbf{b}_2(t),\tilde{c}_2(t),R_2(t))$ by
	\begin{equation*}
		\begin{aligned}
			&\mathbf{A}_2(t):=\begin{cases}
				\mathbf{U}\diag(\mathbf{\Lambda}_0,\mu_1\mathbf{I}_2,t^2,\mathbf{0})\mathbf{U}^\tp,&t\neq 0;\\
				\mathbf{A},&t=0,
			\end{cases}\\
			&\mathbf{b}_2(t):=\begin{cases}
				\mathbf{U}(\mathbf{c}_1^\tp,t\tilde{\mathbf{z}}_0^\tp,0,\mathbf{0})^\tp,&t\neq 0;\\
				\mathbf{b},&t=0,
			\end{cases}\\
			&R_2(t):=\sqrt{R^2+\frac{\norm{t\tilde{\mathbf{z}}_0}^2}{\mu_1^2}},\quad \tilde{c}_2(t) \text{ being any arbitrary smooth function with }\tilde{c}_2(0)=c.
		\end{aligned}
	\end{equation*}
	Then $\xi_2(\cdot)$ is smooth and hence $s(\xi_2(\cdot))$ is continuous at $t=0$. A direct calculation yields, for $t\neq 0$,
	\begin{equation}\label{eq:indicator_eg1}
		\mathcal{I}(\lambda;\xi_2(t))=\begin{cases}
			\sum_{i=1}^r\frac{c_i^2}{(\lambda_i+2\lambda)^2}+\frac{\norm{t\tilde{\mathbf{z}}_0}^2}{(\mu_1+2\lambda)^2}-R^2-\frac{\norm{t\tilde{\mathbf{z}}_0}^2}{\mu_1^2},&\lambda\neq -\frac{\mu_1}{2};\\
			\sum_{i=1}^r\frac{c_i^2}{(\lambda_i-\mu_1)^2}-R^2-\frac{\norm{t\tilde{\mathbf{z}}_0}^2}{\mu_1^2}=\alpha_2-\frac{\norm{t\tilde{\mathbf{z}}_0}^2}{\mu_1^2}<0,&\lambda= -\frac{\mu_1}{2}.
		\end{cases}
	\end{equation}
	Thus, for fixed $t\neq 0$, $\mathcal{I}(\cdot;\xi_2(t))$ is continuous on $[0,-\frac{\mu_1}{2})$ with
	\[\lim_{\lambda\to (-\frac{\mu_1}{2})^-}\mathcal{I}(\lambda;\xi_2(t))=+\infty, \quad\text{and}\quad \mathcal{I}(0;\xi_2(t))=\sum_{i=1}^r\frac{c_i^2}{\lambda_i^2}-R^2=\alpha_1<0,\]
	due to \eqref{eq:some_constant}. Therefore there exists $\tilde{\lambda}_1(t)\in (0,-\frac{\mu_1}{2})$ such that $\mathcal{I}(\tilde{\lambda}_1(t);\xi_2(t))=0$. Moreover, $\mathcal{I}(\cdot;\xi_2(t))$ is continuous on $(-\frac{\mu_1}{2},+\infty)$ with $\lim_{\lambda\to (-\frac{\mu_1}{2})^+}\mathcal{I}(\lambda;\xi_2(t))=+\infty$ and $\lim_{\lambda\to +\infty}\mathcal{I}(\lambda;\xi_2(t))=-R^2-\frac{\norm{t\tilde{\mathbf{z}}_0}^2}{\mu_1^2}<0$. Thus there exists $\tilde{\lambda}_2(t)\in (-\frac{\mu_1}{2},+\infty)$ such that $\mathcal{I}(\tilde{\lambda}_2(t);\xi_2(t))=0$.
	
	Moreover, for any $t\neq 0$, the linear system $(\mathbf{A}_2(t)-\mu_1\mathbf{I}_n)\mathbf{x}+\mathbf{b}_2(t)=\mathbf{0}$ is equivalent to
	\[
	\begin{pmatrix}
		\mathbf{\Lambda}_0-\mu_1\mathbf{I}_r
		& \mathbf{0}\quad
		& \mathbf{0}
		& \mathbf{0}\\[2pt]
		\mathbf{0}
		& \mathbf{0}\quad
		& \mathbf{0}
		& \mathbf{0}\\[2pt]
		\mathbf{0}
		& \mathbf{0}\quad
		& t^2-\mu_1
		& \mathbf{0}\\[2pt]
		\mathbf{0}
		& \mathbf{0}\quad
		& \mathbf{0}
		& -\mu_1\mathbf{I}_{n-r-3}
	\end{pmatrix}\mathbf{U}^\tp\mathbf{x}=-\begin{pmatrix}
		\mathbf{c}_1\\t\tilde{\mathbf{z}}_0\\0\\\mathbf{0}
	\end{pmatrix},
	\]
	which is inconsistent.
	Therefore, by \eqref{eq:kkt_1}, we know that
	\begin{equation}\label{eq:kkt_eg2}
		\begin{aligned}
			&\mathcal{S}_{KKT}(\xi_2(t))=(\mathbb{D}(\xi_2(t))\times \{0\})\cup \{(\mathbf{p}_1(t),\tilde{\lambda}_1(t)),(\mathbf{p}_2(t),\tilde{\lambda}_2(t))\},\\
			&\mathbb{D}(\xi_2(t)):=\{-\mathbf{U}
			((\mathbf{\Lambda}_0^{-1}\mathbf{c}_1)^\tp,\frac{t\tilde{\mathbf{z}}_0}{\mu_1},0,\mathbf{y}^\tp)^\tp:\mathbf{y}\in \mathbb{R}^{n-r-3}\}\cap \mathcal{B}(R_2(t));\\
			&\mathbf{p}_i(t)=-\mathbf{U}\Big(\big((\mathbf{\Lambda}_0+2\tilde{\lambda}_i(t)\mathbf{I}_r)^{-1}\mathbf{c}_1\big)^\tp,\frac{t\tilde{\mathbf{z}}_0}{\mu_1+2\tilde{\lambda}_i(t)},0,\mathbf{0}^\tp\Big)^\tp, \quad i=1,2.
		\end{aligned}
	\end{equation}
	\begin{enumerate}
		\item If there exists a sequence $(t_k)$ with $t_k\neq0$ and $t_k\to0$ such that $s(\xi_2(t_k))\in\mathbb{D}(\xi_2(t_k))\times\{0\}$, then, together with the assumption $s(\xi_2(0))=s(\xi)\in\mathbb{B}(\xi)\times\{-\frac{\mu_1}{2}\}$, the characterization of $\mathcal{S}_{KKT}(\xi_2(t_k))$ in \eqref{eq:kkt_eg2} contradicts the continuity of $s$ at $\xi$.
		
		\item If there exists a sequence $(t_k)$ with $t_k\neq0$ and $t_k\to0$ such that $s(\xi_2(t_k))=(\mathbf{p}_1(t_k),\tilde{\lambda}_1(t_k))$, then, since $\{\mathbf{z}_0,\tilde{\mathbf{z}}_0\}$ is a basis of $\mathbb{R}^2$ and $s$ is continuous at $\xi$, there are three cases:
		\begin{itemize}
			\item the limit
			\begin{equation}\label{eq:limit}
				\lim_{k\to+\infty}\frac{t_k\tilde{\mathbf{z}}_0}{\mu_1+2\tilde{\lambda}_1(t_k)}
			\end{equation}
			does not exist;
			\item the limit \eqref{eq:limit} exists, with $\mathbf{z}_1$ denoting its value, and $\mathbf{z}_1$ and $\mathbf{z}_0$ are linearly independent;
			\item the limit \eqref{eq:limit} exists and is equal to $\mathbf{0}$.
		\end{itemize}
		Since $\norm{\mathbf{z}_0}^2=-\alpha_2>0$, in none of the three cases can the limit \eqref{eq:limit} equal $\mathbf{z}_0$. On the other hand, by the continuity of $s$ at $\xi$, the $(r+3,r+2)$-block of $\mathbf{U}^\tp\mathbf{s}_1(\xi_2(t_k))$ would have to converge to the corresponding block of $\mathbf{U}^\tp\mathbf{s}_1(\xi)$, so that the ratio in \eqref{eq:limit} would have to converge to $\mathbf{z}_0$. Combining \eqref{eq:reference_point} and \eqref{eq:kkt_eg2} thus yields a contradiction.
		
		\item If there exists a sequence $(t_k)$ with $t_k\neq0$ and $t_k\to0$ such that $s(\xi_2(t_k))=(\mathbf{p}_2(t_k),\tilde{\lambda}_2(t_k))$, then a contradiction follows as in the second case.\qed
	\end{enumerate}
\end{itemize}
\end{proof}

\begin{remark}
The conditions in Proposition~\ref{prop:non_exist_for_nonpsd} are not empty. For example, it is direct to check that $\xi=(\diag(-1,-1,0),(0,0,0),1,1)$ fulfills the conditions.
\end{remark}

\subsection{Inner semicontinuity of $\mathcal{S}_{KKT}$ and $\mathcal{S}$}
Necessary and sufficient conditions for the outer and inner semicontinuity of the primary part of $\mathcal{S}_{KKT}$ were established in \cite{Leetam2012stabilityQP}; these can be extended without difficulty to the full version of $\mathcal{S}_{KKT}$. This brief subsection instead examines the \emph{failure} of inner semicontinuity through its intrinsic connection with continuous selections, which traces back to Michael's seminal work \cite{michael1956continuousI}; the following proposition generalizes Michael's results.

We first observe that the definitions of inner semicontinuity (Definition~\ref{defn: continuity of solution sets}) and of a selection (Definition~\ref{def: selection of a set-valued mapping}) extend readily to set-valued mappings between general Hausdorff topological spaces.

\begin{proposition}\label{prop:point_sense_equivalence_1}
Let $\mathbb{X}$ be a Hausdorff topological space, let $\mathbb{Y}$ be a Hilbert space, and let $\mathcal{F}:\mathbb{X}\rightrightarrows \mathbb{Y}$ be a \emph{weakly closed-valued} set-valued mapping, that is, $\mathcal{F}(\mathbf{x})$ is weakly closed for every $\mathbf{x}\in \dom(\mathcal{F})$. For any $\bar{\mathbf{x}}\in \dom(\mathcal{F})$, the following statements are equivalent:
\begin{enumerate}
	\item[$(a)$] $\mathcal{F}$ is inner semicontinuous at $\bar{\mathbf{x}}$ relative to $\dom(\mathcal{F})$.
	\item[$(b)$] For any $\mathbf{y}\in \mathcal{F}(\bar{\mathbf{x}})$, there exists a selection $s:\dom(\mathcal{F})\to \mathbb{Y}$ with $s(\bar{\mathbf{x}})=\mathbf{y}$ such that $s$ is continuous at $\bar{\mathbf{x}}$.
	\item[$(c)$] For any $\mathbf{y}\in \mathcal{F}(\bar{\mathbf{x}})$, there exist a neighborhood $\mathcal{U}$ of $\bar{\mathbf{x}}$ in $\dom(\mathcal{F})$ and a selection $s:\mathcal{U}\to \mathbb{Y}$ with $s(\bar{\mathbf{x}})=\mathbf{y}$ such that $s$ is continuous at $\bar{\mathbf{x}}$.
\end{enumerate}
In particular, if $\mathbb{Y}$ is finite-dimensional, the condition ``weakly closed-valued'' can be replaced by ``closed-valued''.
\end{proposition}
\begin{proof}
The last assertion follows directly from the fact that the weak topology of a finite-dimensional Hilbert space coincides with the strong topology (cf.\ \cite[Fact~2.26]{bauschke2011convex}). We therefore focus on the general case.

The equivalence between $(b)$ and $(c)$ is immediate, since \emph{continuity at a point is a local property}: any selection on a neighborhood of $\bar{\mathbf{x}}$ can be extended to $\dom(\mathcal{F})$ by an arbitrary choice outside that neighborhood. It remains to prove that $(c)\Longrightarrow(a)$ and $(a)\Longrightarrow(b)$.
\begin{itemize}
	\item $(c)\Longrightarrow(a)$: The argument is analogous to that of \cite[Proposition~2.2]{michael1956continuousI}. Fix $\mathbf{y}\in \mathcal{F}(\bar{\mathbf{x}})$ and let $\mathcal{V}$ be a neighborhood of $\mathbf{y}$. By $(c)$, there exist a neighborhood $\mathcal{U}$ of $\bar{\mathbf{x}}$ in $\dom(\mathcal{F})$ and a selection $s:\mathcal{U}\to \mathbb{Y}$ such that $s(\bar{\mathbf{x}})=\mathbf{y}$ and $s$ is continuous at $\bar{\mathbf{x}}$. By continuity, there is an open neighborhood $\mathcal{U}'\subseteq\mathcal{U}$ of $\bar{\mathbf{x}}$ such that $s(\mathcal{U}')\subseteq\mathcal{V}$. Then $\mathcal{U}'\subseteq \mathcal{F}^{-1}(\mathcal{V})$. Since $\mathbf{y}\in\mathcal{F}(\bar{\mathbf{x}})$ and $\mathcal{V}$ were arbitrary, Definition~\ref{defn: continuity of solution sets} yields that $\mathcal{F}$ is inner semicontinuous at $\bar{\mathbf{x}}$ relative to $\dom(\mathcal{F})$.
	
	\item $(a)\Longrightarrow(b)$:  Fix $\mathbf{y}\in\mathcal{F}(\bar{\mathbf{x}})$ and define $\mathcal{P}: \dom(\mathcal{F})\rightrightarrows \mathbb{Y}$ by $\mathcal{P}(\mathbf{x}):=\argmin_{\mathbf{u}}\{\norm{\mathbf{u}-\mathbf{y}}:\mathbf{u}\in \mathcal{F}(\mathbf{x})\}$. In other words, $\mathcal{P}(\mathbf{x})$ consists of the elements of $\mathcal{F}(\mathbf{x})$ that are \emph{best approximations} of $\mathbf{y}$ in $\mathcal{F}(\mathbf{x})$. Since $\mathcal{F}(\mathbf{x})$ is weakly closed by assumption, \cite[Definition~3.7, Proposition~3.12]{bauschke2011convex} ensures that $\mathcal{P}(\mathbf{x})$ is nonempty for every $\mathbf{x}\in\dom(\mathcal{F})$. Note that $\mathbf{y}\in\mathcal{P}(\bar{\mathbf{x}})$ because $\mathbf{y}\in\mathcal{F}(\bar{\mathbf{x}})$. Hence, by the Axiom of Choice, there exists a selection $s:\dom(\mathcal{F})\to \mathbb{Y}$ of $\mathcal{P}$ with $s(\bar{\mathbf{x}})=\mathbf{y}$. We claim that every selection $s$ of $\mathcal{P}$ on $\dom(\mathcal{F})$ satisfying $s(\bar{\mathbf{x}})=\mathbf{y}$---which is automatically a selection of $\mathcal{F}$, since $\mathcal{P}(\mathbf{x})\subseteq \mathcal{F}(\mathbf{x})$ for all $\mathbf{x}\in \dom(\mathcal{F})$---is \emph{continuous at $\bar{\mathbf{x}}$}.
	
	To see this, let $\{\mathbf{x}_\alpha\}$ be a net in $\dom(\mathcal{F})$ converging to $\bar{\mathbf{x}}$. By $(a)$, $d(\mathbf{y},\mathcal{F}(\mathbf{x}_\alpha)):=\inf_{\mathbf{u}\in\mathcal{F}(\mathbf{x}_\alpha)}\norm{\mathbf{u}-\mathbf{y}}\to 0$: for every $\varepsilon>0$, the set $\{\mathbf{x}\in\dom(\mathcal{F}):\mathcal{F}(\mathbf{x})\cap B(\mathbf{y},\varepsilon)\neq\emptyset\}$ is a neighborhood of $\bar{\mathbf{x}}$ relative to $\dom(\mathcal{F})$, so eventually $\mathcal{F}(\mathbf{x}_\alpha)\cap B(\mathbf{y},\varepsilon)\neq\emptyset$. Since $s(\mathbf{x}_\alpha)\in\mathcal{P}(\mathbf{x}_\alpha)$, we have $\norm{s(\mathbf{x}_\alpha)-\mathbf{y}}=d(\mathbf{y},\mathcal{F}(\mathbf{x}_\alpha))\to 0$. As the net $\{\mathbf{x}_\alpha\}$ was arbitrary, $s$ is continuous at $\bar{\mathbf{x}}$.\qed
\end{itemize}
\end{proof}
\begin{remark}
\begin{enumerate}
	\item Michael's seminal paper \cite{michael1956continuousI} established the equivalence between inner semicontinuity and the existence of continuous selections for set-valued mappings with closed convex values, provided both properties hold \emph{on a whole neighborhood}. Proposition~\ref{prop:point_sense_equivalence_1} extends this equivalence \emph{pointwise}.
	\item Proposition~\ref{prop:point_sense_equivalence_1} further shows that inner semicontinuity is \emph{sufficient}, but \emph{not necessary}, for the existence of a selection continuous at $\bar{\mathbf{x}}$: if $\mathcal{F}(\bar{\mathbf{x}})$ has several points, a \emph{particular} selection may be continuous there even when $\mathcal{F}$ is not inner semicontinuous. Applied to $\mathcal{S}_{KKT}$ defined in \eqref{eq:kkt-mapping}, this clarifies the relation between Proposition~\ref{prop: the solution mapping is not inner continuous} and the results in \cite{Leetam2012stabilityQP}.
\end{enumerate}
\end{remark}
Since the proofs of Theorem~\ref{thm:non-existence_psd} and Proposition~\ref{prop:non_exist_for_nonpsd} actually establish the stronger pointwise statement that no selection of $\mathcal{S}_{KKT}$ over a neighborhood of $\xi$ can be continuous at $\xi$, Proposition~\ref{prop:point_sense_equivalence_1} applies directly and yields the following result for (QM-ball)~\eqref{eq:ball-qp}.
\begin{proposition}\label{prop: the solution mapping is not inner continuous}
The KKT mapping $\mathcal{S}_{KKT}$ defined by~\eqref{eq:kkt-mapping} is not inner semicontinuous relative to $\mathbb{U}$ at any point $\xi$ satisfying the assumptions of either Theorem~\ref{thm:non-existence_psd} or Proposition~\ref{prop:non_exist_for_nonpsd}.

Moreover, the solution mapping $\mathcal{S}$ defined by~\eqref{eq:solution-mapping} is not inner semicontinuous relative to $\mathbb{U}$ at any point $\xi$ satisfying the assumptions of Theorem~\ref{thm:non-existence_psd}.
\end{proposition}
\section{Generic Smooth Selection}\label{sec:generic}
In this section, we show that $\mathcal{S}_{KKT}$ generically admits a local smooth selection, despite the counterexamples in Theorem~\ref{thm:non-existence_psd} and Proposition~\ref{prop:non_exist_for_nonpsd}, which show that continuous selections of $\mathcal{S}_{KKT}$ and of the solution mapping $\mathcal{S}$ (defined in \eqref{eq:solution-mapping}) may fail to exist.
Using the notation in \textbf{ballQP}, define
\begin{equation}\label{eq:sets-g-h-j}
\begin{aligned}
	&\mathcal{G}:=\{\xi=(\mathbf{A},\mathbf{b},c,R)\in\mathbb{U}:\mathbf{A}\in\Sym_{++}(n,\mathbb{R}),\ \Delta(\xi)>0\},\\ &\mathcal{H}:=\{\xi=(\mathbf{A},\mathbf{b},c,R)\in\mathbb{U}:\mathbf{A}\in\Sym_{++}(n,\mathbb{R}),\ \Delta(\xi)<0\},\\
	&\mathcal{J}:=\{\xi=(\mathbf{A},\mathbf{b},c,R)\in\mathbb{U}:\mathbf{A}\not\in\Sym_{+}(n,\mathbb{R}),\ \mathbf{A} \text{ has distinct eigenvalues},\ q_s>0\},\\
	&\mathcal{Q}:=\mathcal{G}\cup\mathcal{H}\cup\mathcal{J}.
\end{aligned}
\end{equation}
Clearly, $\mathcal{G},\mathcal{H},\mathcal{J}$ are pairwise disjoint. Since $\mathbb{U}$ is open in $\tilde{\mathbb{U}}:=\Sym(n,\mathbb{R})\times \mathbb{R}^n\times\mathbb{R}\times\mathbb{R}$, a subset of $\mathbb{U}$ is open relative to $\mathbb{U}$ (with respect to the subspace topology) if and only if it is open relative to $\tilde{\mathbb{U}}$. Let $\GL(r)$ denote the general linear group over $\mathbb{R}^r$, i.e., the set of all $r\times r$ nonsingular matrices.

\begin{lemma}\label{lem:top_of_G_H}
$\mathcal{G}$ and $\mathcal{H}$ are nonempty and open in $\mathbb{U}$.
\end{lemma}
Its proof is deferred to Appendix~\ref{app:proof_of_GH} to maintain the flow of the main discussion.

Before analyzing the topology relative to $\mathcal{J}$, we first describe $\mathcal{J}$ explicitly in a remark.
\begin{remark}\label{rmk:expression_of_J}
For $\xi:=(\mathbf{A},\mathbf{b},c,R)\in\mathcal{J}$, since $\mathbf{A}\not\in\Sym_{+}(n,\mathbb{R})$ and $\mathbf{A}$ has distinct eigenvalues, the eigenvalue decomposition in \textbf{ballQP} can be written as
\[
\mathbf{A}=\mathbf{U}\diag(\lambda_1,\dots,\lambda_r,\mu_1,\dots,\mu_s,0)\mathbf{U}^\tp, \quad \text{or} \quad \mathbf{A}=\mathbf{U}\diag(\lambda_1,\dots,\lambda_r,\mu_1,\dots,\mu_s)\mathbf{U}^\tp,
\]
with the multiplicity of $0$ being $0$ or $1$, i.e., $r+s\geq n-1$.
Partition $\mathbf{U}$ as $\mathbf{U}=(\mathbf{u}_1,\dots,\mathbf{u}_n)$, where the $\mathbf{u}_i$ are the corresponding eigenvectors. In terms of this notation, the quantity $q_s$ in \textbf{ballQP} takes the form
\[
q_s=\begin{cases}
	(\mathbf{u}_{n-1}^\tp\mathbf{b})^2,& r+s=n-1;\\
	(\mathbf{u}_{n}^\tp\mathbf{b})^2,&r+s=n.
\end{cases}
\]
\end{remark}

\begin{lemma}\label{lem:top_of_J}
$\mathcal{J}$ is nonempty and open in $\mathbb{U}$.
\end{lemma}
We relegate the proof to Appendix~\ref{app:proof_of_J} so as not to disrupt the narrative.

\begin{lemma}\label{lem:dense_of_Q}
$\mathcal{Q}$ is open and dense in $\mathbb{U}$.
\end{lemma}
\begin{proof}
Since $\mathcal{G},\mathcal{H},\mathcal{J}$ are all open subsets of $\mathbb{U}$ by Lemma~\ref{lem:top_of_G_H} and Lemma~\ref{lem:top_of_J}, the union $\mathcal{Q}=\mathcal{G}\cup\mathcal{H}\cup\mathcal{J}$ is open in $\mathbb{U}$. It is therefore enough to prove that $\mathcal{Q}$ is dense. By the definition of a dense set, it suffices to show that, given an arbitrary $\bar{\xi}=(\bar{\mathbf{A}},\bar{\mathbf{b}},\bar{c},\bar{R})\in\mathbb{U}$, there exists a sequence $\xi_k\in \mathcal{Q}$ such that $\xi_k\to \bar{\xi}$. We argue by cases.
\begin{itemize}
	\item If $\bar{\mathbf{A}}\in \Sym_{+}(n,\mathbb{R})$, set $\mathbf{B}_k:=\bar{\mathbf{A}}+\frac{1}{k}\mathbf{I}_n\in \Sym_{++}(n,\mathbb{R})$; then $\norm{\bar{\mathbf{A}}-\mathbf{B}_k}=\frac{1}{k}$. Let $I_1:=\{k\in \mathbb{N}_+: \Delta(\mathbf{B}_k,\bar{\mathbf{b}},\bar{c},\bar{R})=0\}$.
	
	For $k\not\in I_1$, define $\xi_{k}:=(\mathbf{B}_k,\bar{\mathbf{b}},\bar{c},\bar{R})$. Then
	\begin{equation}\label{eq:construct_1}
		\xi_k\in \mathcal{G}\cup\mathcal{H}\subseteq \mathcal{Q},\quad \norm{\xi_k-\bar{\xi}}\leq \frac{1}{k}.
	\end{equation}
	For $k\in I_1$, since $\mathbf{B}_k\in \Sym_{++}(n,\mathbb{R})$, by the discussion in the proof of Lemma~\ref{lem:top_of_G_H} there exists a neighborhood $\mathcal{U}\subseteq \mathbb{U}$ of $\eta_{k}:=(\mathbf{B}_k,\bar{\mathbf{b}},\bar{c},\bar{R})$, relative to $\mathbb{U}$, such that $\Delta|_{\mathcal{U}}(\mathbf{A},\mathbf{b},c,R)=\norm{\mathbf{A}^{-1}\mathbf{b}}^2-R^2$. Since $R>0$, perturbing $\bar{R}$ while keeping $\mathbf{B}_k,\bar{\mathbf{b}},\bar{c}$ fixed yields $\xi_k=(\mathbf{B}_k,\bar{\mathbf{b}},\bar{c},R_1)\in \mathbb{U}$ such that $\norm{\xi_k-\eta_k}\leq \frac{1}{k}$ and $\Delta(\xi_k)\neq 0$. Hence, by the triangle inequality and \eqref{eq:sets-g-h-j},
	\begin{equation}\label{eq:construct_2}
		\xi_k\in \mathcal{G}\cup\mathcal{H}\subseteq \mathcal{Q},\quad \norm{\xi_k-\bar{\xi}}\leq \norm{\xi_k-\eta_k}+ \norm{\eta_k-\bar{\xi}}\leq\frac{2}{k}.
	\end{equation}
	Therefore, by \eqref{eq:construct_1} and \eqref{eq:construct_2}, the constructed sequence $\{\xi_k\}$ is as desired.
	
	\item If $\bar{\mathbf{A}}\not\in\Sym_{+}(n,\mathbb{R})$, then, as in the proof of Lemma~\ref{lem:top_of_J}, choose an open neighborhood $\mathcal{U}_1$ of $\bar{\mathbf{A}}$, relative to $\Sym(n,\mathbb{R})$, such that $\mathcal{U}_1\subseteq \Sym(n,\mathbb{R})\setminus\Sym_{+}(n,\mathbb{R})$, which is possible since $\Sym_{+}(n,\mathbb{R})$ is closed in $\Sym(n,\mathbb{R})$ (cf.~\cite[Chapter~7]{horn2012matrix}).
	
	Since the discriminant $\Dis$ is a nonzero polynomial on $\Sym(n,\mathbb{R})$ and a symmetric matrix has distinct eigenvalues if and only if its discriminant is nonzero (cf.~\cite[Chapter~1]{gelfand94dis}), the set of matrices with distinct eigenvalues is dense in $\Sym(n,\mathbb{R})$: its complement is contained in the zero set of the nonzero polynomial $\Dis$, which has empty interior. Hence one can find $\mathbf{B}_k\in \mathcal{U}_1$ such that $\mathbf{B}_k$ has distinct eigenvalues and $\norm{\mathbf{B}_k-\bar{\mathbf{A}}}<\frac{1}{k}$. Let $I_2:=\{k\in\mathbb{N}_+: q_{s}(\mathbf{B}_k,\bar{\mathbf{b}},\bar{c},\bar{R})=0\}$, where $q_s$ is defined in \textbf{ballQP} (cf. also Remark~\ref{rmk:expression_of_J}).
	
	For $k\not\in I_2$, define $\xi_k:=(\mathbf{B}_k,\bar{\mathbf{b}},\bar{c},\bar{R})$. Then
	\begin{equation}\label{eq:construct_3}
		\xi_k\in\mathcal{J}\subseteq\mathcal{Q},\quad \norm{\xi_k-\bar{\xi}}<\frac{1}{k}<\frac{2}{k}.
	\end{equation}
	For $k\in I_2$, by Remark~\ref{rmk:expression_of_J} and the proof of Lemma~\ref{lem:top_of_J}, there exists a neighborhood $\mathcal{N}_k$ of $\eta_k:=(\mathbf{B}_k,\bar{\mathbf{b}},\bar{c},\bar{R})$, relative to $\mathbb{U}$, such that $q_s(\mathbf{A},\mathbf{b},c,R)=((\mathbf{v}_k(\mathbf{A}))^\tp\mathbf{b})^2$ with $\mathbf{v}_k:\mathcal{N}_k\longrightarrow \mathbb{S}^{n-1}$ a smooth mapping, where $\mathbb{S}^{n-1}\subseteq \mathbb{R}^{n}$ is the $(n-1)$-dimensional unit sphere. Since $\eta_k\in\mathcal{N}_k$, we have $\mathbf{v}_k(\mathbf{B}_k)\neq \mathbf{0}$. Thus, perturbing $\mathbf{b}$ while leaving $\mathbf{B}_k,\bar{c},\bar{R}$ unchanged, we can choose $\xi_k=(\mathbf{B}_k,\mathbf{b}_1,\bar{c},\bar{R})\in \mathcal{N}_k$ such that $\norm{\xi_k-\eta_k}\leq \frac{1}{k}$ and $q_s(\xi_k)>0$ (for instance, take $\mathbf{b}_1:=\bar{\mathbf{b}}+\delta\mathbf{v}_k(\mathbf{B}_k)$ with $\delta>0$ sufficiently small). Hence
	\begin{equation}\label{eq:construct_4}
		\xi_k\in \mathcal{J}\subseteq \mathcal{Q},\quad \norm{\xi_k-\bar{\xi}}\leq \norm{\xi_k-\eta_k}+ \norm{\eta_k-\bar{\xi}}<\frac{2}{k}.
	\end{equation}
	Therefore, by \eqref{eq:construct_3} and \eqref{eq:construct_4}, the constructed sequence $\{\xi_k\}$ is as desired.\qed
\end{itemize}
\end{proof}
\begin{remark}
In contract to conditions for inner semicontinuity in \cite{Leetam2012stabilityQP}, the existence result of smooth local selection  in Theorem~\ref{thm:Generic_local_section}, in particular for points in $\mathcal{J}$,  highlights that inner semicontinuity is just sufficient not necessary for existence of continuous local selections. See  the discussion in Section~\ref{sec:related} for details. 
\end{remark}
Using the notation in \textbf{ballQP}, by \eqref{eq:fnc_ind} and \eqref{eq:explicit_formu_for_index} it follows that, for $\lambda>-\frac{\mu_s}{2}$, $\mathcal{I}(\lambda;\xi)=\norm{(\mathbf{A}+2\lambda\mathbf{I}_n)^{-1}\mathbf{b}}^2-R^2$, which is smooth on $\{(\lambda,\xi): \lambda>-\frac{\mu_s}{2}\}$. Although \eqref{eq:part_of_indic} gives the partial derivative of $\mathcal{I}(\lambda;\xi)$ in terms of the eigenvalue decomposition of $\mathbf{A}$, we prefer a compact form free of this decomposition. The computation follows directly from matrix calculus (cf.~\cite{petersen2008matrix}): for any $\xi=(\mathbf{A},\mathbf{b},c,R)\in\mathbb{U}$, $\lambda>-\frac{\mu_s}{2}$, and $\eta=(\mathbf{V},\mathbf{v},v,\nu)\in \Sym(n,\mathbb{R})\times\mathbb{R}^n\times \mathbb{R}\times \mathbb{R}$, it holds
\begin{equation}\label{eq:derivative}
\begin{aligned}
	\frac{\partial\mathcal{I}}{\partial\lambda}(\lambda;\xi)&=-4\mathbf{b}^\tp(\mathbf{A}+2\lambda\mathbf{I}_n)^{-3}\mathbf{b};\\
	d_{\xi}\mathcal{I}(\lambda;\xi)[\eta]&=2\mathbf{b}^\tp(\mathbf{A}+2\lambda\mathbf{I}_n)^{-2}\mathbf{v}-2R\nu-\mathbf{b}^\tp(\mathbf{A}+2\lambda\mathbf{I}_n)^{-2}\mathbf{T}(\mathbf{A})(\mathbf{A}+2\lambda\mathbf{I}_n)^{-2}\mathbf{b};\\
	\mathbf{T}(\mathbf{A}):&=(\mathbf{A}+2\lambda\mathbf{I}_n)\mathbf{V}+\mathbf{V}(\mathbf{A}+2\lambda\mathbf{I}_n).
\end{aligned}
\end{equation}
With these topological properties of $\mathcal{G}$, $\mathcal{H}$, and $\mathcal{J}$, we obtain the main result on generic smooth selections.
\begin{theorem}\label{thm:Generic_local_section}
Generically, $\mathcal{S}_{KKT}$ admits a local smooth selection. More precisely, $\mathcal{S}_{KKT}$ admits a local smooth selection around any point of $\mathcal{Q}$ (cf.~\eqref{eq:sets-g-h-j}) and possesses the following explicit formulas: using the notation in \textbf{ballQP},
\begin{enumerate}
	\item $\mathcal{S}_{KKT}$ is a smooth single-valued map on $\mathcal{G}\cup \mathcal{H}$: for any $\xi=(\mathbf{A},\mathbf{b},c,R)\in\mathcal{G}\cup \mathcal{H}$,
	\begin{equation}\label{eq:sol_on_G}
		\mathcal{S}_{KKT}(\xi)=\{(\mathbf{x}_0(\lambda_0(\xi)),\lambda_0(\xi))\}=\{(-(\mathbf{A}+2\lambda_0(\xi)\mathbf{I}_n)^{-1}\mathbf{b},\lambda_0(\xi))\},
	\end{equation}
	where
	\[
	\lambda_0(\xi):=\begin{cases}
		\text{the unique positive zero of }\mathcal{I}(\cdot;\xi)\text{ on }(0,+\infty),&\xi\in\mathcal{G},\\
		0,&\xi\in\mathcal{H}.
	\end{cases}
	\]
	In particular, $\lambda_0(\xi)>0$ on $\mathcal{G}$, $\lambda_0\equiv0$ on $\mathcal{H}$, and $\mathcal{S}_{KKT}$ is smooth on $\mathcal{G}\cup \mathcal{H}$. In addition, for any $\xi\in\mathcal{G}\cup \mathcal{H}$ and any $\eta=(\mathbf{V},\mathbf{v},v,\nu)\in \Sym(n,\mathbb{R})\times \mathbb{R}^n\times \mathbb{R}\times \mathbb{R}$,
	\begin{equation}\label{eq:derivative_on_Q}
		d_{\xi}\mathcal{S}_{KKT}(\xi)[\eta]=\Big(d_{\xi}\lambda_0(\xi)[\eta]\cdot\frac{\partial \mathbf{x}_0}{\partial \lambda}(\lambda_0(\xi))+d_{\xi}\mathbf{x}_0(\lambda_0(\xi);\xi)[\eta],\ d_{\xi}\lambda_0(\xi)[\eta]\Big),
	\end{equation}
	where
	\begin{equation}\label{eq:derivative_1}
		d_{\xi}\lambda_0(\xi)[\eta]=-\Big(\frac{\partial \mathcal{I}}{\partial \lambda}(\lambda_0(\xi);\xi)\Big)^{-1}d_{\xi}\mathcal{I}(\lambda_{0}(\xi);\xi)[\eta],\qquad \xi\in\mathcal{G},
	\end{equation}
	while $d_{\xi}\lambda_0(\xi)[\eta]=0$ for $\xi\in\mathcal{H}$, and
	\begin{equation}\label{eq:derivative_2}
		\begin{aligned}
			\frac{\partial \mathbf{x}_0}{\partial \lambda}(\lambda;\xi)&=2(\mathbf{A}+2\lambda\mathbf{I}_n)^{-2}\mathbf{b};\\
			d_{\xi}\mathbf{x}_0(\lambda;\xi)[\eta]&=-(\mathbf{A}+2\lambda\mathbf{I}_n)^{-1}\mathbf{v}+(\mathbf{A}+2\lambda\mathbf{I}_n)^{-1}\mathbf{V}(\mathbf{A}+2\lambda\mathbf{I}_n)^{-1}\mathbf{b},
		\end{aligned}
	\end{equation}
	with $\frac{\partial \mathcal{I}}{\partial \lambda}(\lambda_0(\xi);\xi)$ and $d_{\xi}\mathcal{I}(\lambda_{0}(\xi);\xi)[\eta]$ given by \eqref{eq:derivative}.
	\item $\mathcal{S}_{KKT}$ admits a smooth local selection around any $\xi=(\mathbf{A},\mathbf{b},c,R)\in\mathcal{J}$. More precisely, on a small neighborhood $\mathcal{N}$ of $\bar{\xi}$ such a selection can be chosen as
	\begin{equation}\label{eq:smooth_selection_on_J}
		\mathbf{s}(\xi)=(\mathbf{x}_0(\lambda_0(\xi)),\lambda_0(\xi))=(-(\mathbf{A}+2\lambda_0(\xi)\mathbf{I}_n)^{-1}\mathbf{b},\lambda_0(\xi)), \quad \xi\in\mathcal{N},
	\end{equation}
	where $\lambda_0(\xi)>0$ is the unique zero of $\mathcal{I}(\cdot;\xi)$ on $(-\frac{\mu_s}{2},+\infty)$. The directional derivative of $\mathbf{s}$ is then given by the same formulas as in \eqref{eq:derivative_on_Q}, with $\mathcal{S}_{KKT}$ replaced by $\mathbf{s}$.
\end{enumerate}
\end{theorem}
\begin{proof}
Since $\mathcal{Q}$ is dense in $\mathbb{U}$ by Lemma~\ref{lem:dense_of_Q}, it suffices to establish the two assertions. Throughout the proof, we use the notation from \textbf{ballQP}.
\begin{enumerate}
	\item We first treat the case $\bar{\mathbf{A}}\in\Sym_{++}(n,\mathbb{R})$, i.e., $r=\rank(\bar{\mathbf{A}})=n$, which gives $\mathbf{c}_3=\emptyset$. We distinguish $\bar{\xi}\in\mathcal{G}$ and $\bar{\xi}\in\mathcal{H}$.
	
	\textbf{The case $\bar{\xi}\in\mathcal{G}$.} By Lemma~\ref{lem:top_of_G_H}, there exists an open neighborhood $\mathcal{U}$ of $\bar{\xi}$, relative to $\mathbb{U}$, such that $\mathcal{U}\subseteq \mathcal{G}$. Since smoothness is a local property, we restrict our attention to $\mathcal{U}$. For any $\xi\in\mathcal{U}$, by Proposition~\ref{prop:KKT systems}, $\mathcal{S}_{KKT}(\xi)$ has the form \eqref{eq:sol_on_G}, where $\lambda_0(\xi)>0$ is the unique zero of $\mathcal{I}(\cdot;\xi)$ on $(0,+\infty)$. Since $\mathbf{A}\in\Sym_{++}(n,\mathbb{R})$, we have $\mathbf{A}+2\lambda_0(\xi)\mathbf{I}_n\in \Sym_{++}(n,\mathbb{R})$ and hence $(\mathbf{A}+2\lambda_0(\xi)\mathbf{I}_n)^{-2}\in\Sym_{++}(n,\mathbb{R})$. By \eqref{eq:derivative}, we obtain $\frac{\partial \mathcal{I}}{\partial \lambda}(\lambda_0(\xi);\xi)=-4\mathbf{b}^\tp(\mathbf{A}+2\lambda_0(\xi)\mathbf{I}_n)^{-3}\mathbf{b}<0$ (note that $\mathbf{b}\neq\mathbf{0}$ on $\mathcal{G}$, since $\Delta(\xi)>0$). Since $\mathcal{I}(\lambda;\xi)=\norm{(\mathbf{A}+2\lambda\mathbf{I}_n)^{-1}\mathbf{b}}^2-R^2$ is smooth on $\{(\lambda,\xi):\lambda>-\frac{\mu_s}{2}\}$, Dini's implicit function theorem \cite[Chapter~1]{Rockafellar2014implicitfunctionsandsolutionmapping} shows that $\lambda_0$ is smooth on $\mathcal{U}$, and its directional derivative is given by \eqref{eq:derivative_1}. Moreover, $\mathbf{x}_0(\lambda;\xi)=-(\mathbf{A}+2\lambda\mathbf{I}_n)^{-1}\mathbf{b}$ is smooth on $\mathbb{R}_{++}\times\mathcal{U}$, and \eqref{eq:derivative_2} follows by direct differentiation. Hence \eqref{eq:derivative_on_Q} follows from the chain rule.
	
	\textbf{The case $\bar{\xi}\in\mathcal{H}$.} By Lemma~\ref{lem:top_of_G_H}, there exists an open neighborhood $\mathcal{U}$ of $\bar{\xi}$, relative to $\mathbb{U}$, such that $\mathcal{U}\subseteq \mathcal{H}$. For any $\xi\in\mathcal{U}$, Proposition~\ref{prop:KKT systems} yields $\mathcal{S}_{KKT}(\xi)=\{(-\mathbf{A}^{-1}\mathbf{b},0)\}$; thus $\mathcal{S}_{KKT}$ is smooth on $\mathcal{U}$ and
	\[
	d_{\xi}\mathcal{S}_{KKT}(\xi)[\eta]=(-\mathbf{A}^{-1}\mathbf{v}+\mathbf{A}^{-1}\mathbf{V}\mathbf{A}^{-1}\mathbf{b},0),
	\]
	which coincides with \eqref{eq:derivative_on_Q}, since $\lambda_0\equiv0$ and $d_{\xi}\lambda_0\equiv0$ on $\mathcal{H}$. This proves case 1.
	
	\item For any $\bar{\xi}\in\mathcal{J}$, by Lemma~\ref{lem:top_of_J} there exists an open neighborhood $\mathcal{N}$ of $\bar{\xi}$, relative to $\mathbb{U}$, such that $\mathcal{N}\subseteq \mathcal{J}$. Then $\mathbf{s}$ defined by \eqref{eq:smooth_selection_on_J} is indeed a selection of $\mathcal{S}_{KKT}$ on $\mathcal{N}$, by \eqref{eq:sets-g-h-j} and Proposition~\ref{prop:KKT systems}. Restricting the discussion to $\mathcal{N}$, the proof of smoothness of $\mathbf{s}$ and the computation of its directional derivative are the same as in case 1 (with $(0,+\infty)$ replaced by $(-\frac{\mu_s}{2},+\infty)$), so we omit the details.\qed
\end{enumerate}
\end{proof}
Although $\mathcal{S}_{KKT}$ is shown above to generically admit a local smooth selection on $\mathbb{U}$, this is still insufficient for some problems. For instance, consider the linear least-squares problem \eqref{eq:ball-nls}. Define $\mathbb{V}=\mathbb{R}^{m\times n}\times \mathbb{R}^m\times \mathbb{R}_{++}$ and
\begin{equation}\label{eq:transition_map}
\begin{array}{rl}
	\mathscr{T}: \mathbb{V}&\longrightarrow \mathbb{U},\\
	(\mathbf{B},\mathbf{r},R)&\mapsto (\mathbf{B}^\tp\mathbf{B},-\mathbf{B}^\tp\mathbf{r},\frac{1}{2}\mathbf{r}^\tp\mathbf{r},R).
\end{array}
\end{equation}
Then, since \eqref{eq:ball-nls} is a convex program, we deduce from \eqref{eq:kkt-mapping}, \eqref{eq:solution-mapping}, and \eqref{eq:sol_for_nls_ball} that, for every $\alpha:=(\mathbf{B},\mathbf{r},R)\in\mathbb{V}$,
\begin{equation}\label{eq:relation_qp_and_nls}
\mathcal{S}_{ls}(\alpha)=\mathcal{S}(\mathscr{T}(\alpha))=\pi_1(\mathcal{S}_{KKT}(\mathscr{T}(\alpha))),
\end{equation}
where $\pi_1:\mathbb{R}^n\times \mathbb{R}\longrightarrow \mathbb{R}^n$ is the projection $(\mathbf{x},\lambda)\mapsto \mathbf{x}$. Using the notation in \textbf{ballQP}, for every $\alpha\in \mathbb{V}$, $\xi:=\mathscr{T}(\alpha)$ satisfies $\mathbf{c}_3(\xi)=\mathbf{0}$; hence the case $\Delta(\xi)\leq 0$ of \eqref{eq:sol_for_psd} cannot be avoided and is not covered by Theorem~\ref{thm:Generic_local_section}. Fortunately, \cite{golub1973differentiation} and \cite{golub1976differentiation} provide a way to address this through selections of $\mathcal{S}_{KKT}$ along specific directions.
First, the result for $\mathcal{G}$ in Theorem~\ref{thm:Generic_local_section} can be extended, with little effort, to $\tilde{\mathcal{G}}$ defined by
\begin{equation}\label{eq:generalized_G}
\tilde{\mathcal{G}}:=\{\xi=(\mathbf{A},\mathbf{b},c,R)\in\mathbb{U}:\mathbf{A}\in\Sym_{+}(n,\mathbb{R}),\ \Delta(\xi)>0\}\supseteq \mathcal{G}.
\end{equation}
\begin{corollary}\label{cor:generalized_G}
Let $\mathcal{M}$ be a smooth manifold and $\phi:\mathcal{M}\longrightarrow\mathbb{U}$ satisfy $\phi(\mathcal{M})\subseteq \tilde{\mathcal{G}}$. Then $\mathcal{S}_{KKT}\circ \phi: \mathcal{M}\rightrightarrows \mathbb{R}^{n}\times \mathbb{R}$ admits a smooth local selection around any point $\bar{\mathbf{p}}\in \mathcal{M}$.

More precisely, for a neighborhood $\mathcal{N}$ of $\bar{\mathbf{p}}$ we can choose the smooth local selection
\begin{equation}\label{eq:selection_on_tilde_G}
	\mathbf{k}_\phi(\mathbf{p}):=(\mathbf{x}_0(\lambda_0(\phi(\mathbf{p}))),\lambda_0(\phi(\mathbf{p}))),\quad \forall \mathbf{p}\in \mathcal{N},
\end{equation}
of $\mathcal{S}_{KKT}\circ \phi$ over $\mathcal{N}$, where, writing $\phi(\mathbf{p})=\xi=(\mathbf{A},\mathbf{b},c,R)$, $\lambda_0(\xi)>0$ is the unique zero of $\mathcal{I}(\cdot;\xi)$ on $(0,+\infty)$ (cf.~\eqref{eq:fnc_ind} and Lemma~\ref{lem:compact_multplier}), and $\mathbf{x}_0(\lambda)=-(\mathbf{A}+2\lambda\mathbf{I}_n)^{-1}\mathbf{b}$. Moreover,
\begin{equation}\label{eq:derivative_on_tilde_G}
	d\mathbf{k}_\phi(\mathbf{p})[\mathbf{t}]=d_{\xi}\mathcal{S}_{KKT}(\phi(\mathbf{p}))[d\phi(\mathbf{p})[\mathbf{t}]],\quad \forall \mathbf{t}\in T_{\mathcal{M}}(\mathbf{p}),
\end{equation}
where $d_{\xi}\mathcal{S}_{KKT}$ is computed formally as in \eqref{eq:derivative_on_Q}.
\end{corollary}
\begin{proof}
The proof is essentially the same as that of item 1 of Theorem~\ref{thm:Generic_local_section}. Only two points need to be explained:
\begin{itemize}
	\item By \eqref{eq:generalized_G}, the assumption $\phi(\mathcal{M})\subseteq \tilde{\mathcal{G}}$, and Proposition~\ref{prop:KKT systems}, $\mathbf{k}_{\phi}$ is indeed a selection of $\mathcal{S}_{KKT}\circ \phi$.
	\item The chain rule on manifolds (cf.~\cite{Lie2012smooth}) is needed to obtain \eqref{eq:derivative_on_tilde_G}.
\end{itemize}
\end{proof}
Next, using the notation in \textbf{ballQP}, we define, for $1\leq r\leq n$,
\begin{equation}\label{eq:special_subset}
\mathcal{R}_r:=\{\xi=(\mathbf{A},\mathbf{b},c,R)\in\mathbb{U}: \mathbf{A}\in\Sym(n,\mathbb{R}),\ r=\rank(\mathbf{A}),\ \mathcal{I}(0;\xi)<0,\ \mathbf{c}_3=\mathbf{0}\},
\end{equation}
and let $T^d_{\mathcal{R}_r}(\xi)$ denote the \emph{derivative cone} of $\mathcal{R}_r$ at $\xi$ (cf.~\cite[Section~A, Chapter~6]{rockafellar2009variational}).
\begin{proposition}\label{prop:smooth_selection_on_specific_direction}
Let $\mathcal{M}$ be a smooth manifold and $\phi:\mathcal{M}\longrightarrow\mathbb{U}$ satisfy $\phi(\mathcal{M})\subseteq \mathcal{R}_r$. Then $\mathcal{S}_{KKT}\circ \phi: \mathcal{M}\rightrightarrows \mathbb{R}^{n}\times \mathbb{R}$ admits a smooth local selection around any point $\bar{\mathbf{p}}\in \mathcal{M}$.

In fact, $\mathcal{S}_{KKT}\circ \phi$ admits a \emph{global} smooth selection on $\mathcal{M}$, defined by
\begin{equation}\label{eq:smooth_local_section_restricted}
	\mathbf{s}_{\phi}(\mathbf{p}):=(\mathscr{I}(\phi(\mathbf{p})),\mathbf{0}), \quad \text{with } \mathscr{I}(\mathbf{A},\mathbf{b},c,R):=-\mathbf{A}^\dag\mathbf{b}.
\end{equation}
In addition,
\begin{equation}\label{eq:derivative_along_specific_direction}
	d\mathbf{s}_{\phi}(\mathbf{p})[\mathbf{t}]=(d_{(\mathbf{A},\mathbf{b},c,R)}\mathscr{I}(\phi(\mathbf{p}))[d\phi(\mathbf{p})[\mathbf{t}]],\mathbf{0}),\quad \forall \mathbf{t}\in T_{\mathcal{M}}(\mathbf{p}),
\end{equation}
where, for any $\xi=(\mathbf{A},\mathbf{b},c,R)\in \mathcal{R}_r$ and $\eta=(\mathbf{V},\mathbf{v},v,\nu)\in T^d_{\mathcal{R}_r}(\xi)\subseteq \Sym(n,\mathbb{R})\times \mathbb{R}^n\times\mathbb{R}\times\mathbb{R}$,
\begin{equation}\label{eq:der_for_canonical_solution}
	d_{\xi}\mathscr{I}(\xi)[\eta]=-\mathbf{A}^\dag\mathbf{v}+\Big(\mathbf{A}^{\dag}\mathbf{V}\mathbf{A}^{\dag}-(\mathbf{A}^{\dag})^2\mathbf{V}\mathbf{P}_r^{\perp}(\mathbf{A})-\mathbf{P}_{l}^{\perp}(\mathbf{A})\mathbf{V}(\mathbf{A}^\dag)^2\Big)\mathbf{b},
\end{equation}
with
\begin{equation}\label{eq:projection}
	\mathbf{P}_r^{\perp}(\mathbf{A}):=\mathbf{I}_n-\mathbf{A}\mathbf{A}^\dag,\quad \mathbf{P}_l^{\perp}(\mathbf{A}):=\mathbf{I}_n-\mathbf{A}^\dag\mathbf{A}.
\end{equation}
\end{proposition}
\begin{proof}
Let $\xi=(\mathbf{A},\mathbf{b},c,R)\in\mathcal{R}_r$. Since $\mathbf{c}_3=\mathbf{0}$ is equivalent to $\mathbf{b}\in\im(\mathbf{A})$, the equation $\mathbf{A}\mathbf{x}+\mathbf{b}=\mathbf{0}$ is consistent, and $\mathbf{x}:=-\mathbf{A}^\dag\mathbf{b}$ solves it. Moreover, by \eqref{eq:special_subset}, $\norm{\mathbf{x}}^2=\mathcal{I}(0;\xi)+R^2<R^2$, so $\mathbf{x}\in\mathcal{B}(R)$. Together with $\lambda=0$, this shows that $(\mathbf{x},0)\in\mathcal{S}_{KKT}(\xi)$, so by \eqref{eq:smooth_local_section_restricted} and Proposition~\ref{prop:KKT systems}, $\mathbf{s}_{\phi}$ is indeed a selection of $\mathcal{S}_{KKT}\circ\phi$. Since every $\xi=(\mathbf{A},\mathbf{b},c,R)\in\mathcal{R}_r$ satisfies $\rank(\mathbf{A})=r$ with $r$ constant, the smoothness of $\mathbf{s}_{\phi}$ and the validity of \eqref{eq:derivative_along_specific_direction} and \eqref{eq:der_for_canonical_solution} follow from \cite[Theorem~7.3]{golub1973differentiation} and the chain rule on manifolds (cf.~\cite{Lie2012smooth}).
\end{proof}
As an application, we prove that $\mathcal{S}_{ls}$ defined by \eqref{eq:ball-nls} generically admits a local smooth selection. To this end, we define
\begin{equation}\label{eq:set_for_nls}
\begin{aligned}
	&\mathcal{G}_0:=\mathscr{T}^{-1}(\tilde{\mathcal{G}})=\{\alpha=(\mathbf{B},\mathbf{r},R)\in \mathbb{R}^{m\times n}\times \mathbb{R}^m\times \mathbb{R}_{++}: \Delta(\mathscr{T}(\alpha))>0\},\\
	&\mathcal{K}_0:=\mathscr{T}^{-1}(\mathcal{R}_{\min\{m,n\}})=\{\alpha=(\mathbf{B},\mathbf{r},R)\in \mathbb{R}^{m\times n}\times \mathbb{R}^m\times \mathbb{R}_{++}:\\
	&\quad\quad \Delta(\mathscr{T}(\alpha))<0,\ \rank(\mathbf{B})=\min\{m,n\}\}.
\end{aligned}
\end{equation}
As before, define $\mathbb{V}=\mathbb{R}^{m\times n}\times\mathbb{R}^m\times \mathbb{R}_{++}$; then $\mathbb{V}$ is an open submanifold of the Euclidean space $\mathbb{R}^{m\times n}\times\mathbb{R}^m\times \mathbb{R}$. The following two lemmas describe topological properties of $\mathcal{G}_0$ and $\mathcal{K}_0$; their proofs are postponed to Appendix~\ref{app:proof_of_G0} and Appendix~\ref{app:proof_of_K0}, respectively.
\begin{lemma}\label{lemma:topology_of_G0}
$\mathcal{G}_0$ is nonempty and open in $\mathbb{V}$, and hence is a smooth manifold.
\end{lemma}
\begin{lemma}\label{lemma:topology_of_K0}
$\mathcal{K}_0$ is nonempty and open in $\mathbb{V}$, and hence is a smooth manifold.
\end{lemma}
Note that $\mathscr{T}$ is smooth and, by direct calculation, for any $\alpha=(\mathbf{B},\mathbf{r},R)\in\mathbb{V}$ and any $\beta=(\mathbf{W},\mathbf{w},\omega)\in \mathbb{R}^{m\times n}\times \mathbb{R}^m\times \mathbb{R}$,
\begin{equation}\label{eq:der_of_transition}
d_{\alpha}\mathscr{T}(\alpha)[\beta]=(\mathbf{B}^\tp\mathbf{W}+\mathbf{W}^\tp\mathbf{B},-\mathbf{W}^\tp\mathbf{r}-\mathbf{B}^\tp\mathbf{w},\mathbf{r}^\tp\mathbf{w},\omega).
\end{equation}
\begin{corollary}\label{cor:generic_smooth_select_nls}
$\mathcal{S}_{ls}$ defined by \eqref{eq:ball-nls} admits a smooth local selection around a generic point of $\mathbb{V}$. More precisely, for any $\alpha\in \mathcal{G}_0\cup \mathcal{K}_0$, $\mathcal{S}_{ls}$ admits a smooth local selection around $\alpha$.

The construction can be given explicitly as follows:
\begin{enumerate}
	\item For $\alpha\in \mathcal{G}_0$, the local selection can be chosen as $\mathbf{k}_{\mathscr{T}}|_{\mathcal{U}}$, where $\mathcal{U}$ is some open neighborhood of $\alpha$ and $\mathbf{k}_{\mathscr{T}}$ is given in Corollary~\ref{cor:generalized_G} (applied to $\mathcal{M}:=\mathcal{G}_0$ and $\phi:=\mathscr{T}|_{\mathcal{G}_0}$). The directional derivative is obtained from \eqref{eq:derivative_on_tilde_G} and \eqref{eq:der_of_transition}, followed by projection onto the first component.
	\item For $\alpha\in \mathcal{K}_0$, the local selection can be chosen as $\mathbf{s}_{\mathscr{T}}|_{\mathcal{U}}$, where $\mathcal{U}$ is some open neighborhood of $\alpha$ and $\mathbf{s}_{\mathscr{T}}$ is given in Proposition~\ref{prop:smooth_selection_on_specific_direction} (applied to $\mathcal{M}:=\mathcal{K}_0$ and $\phi:=\mathscr{T}|_{\mathcal{K}_0}$). The directional derivative is obtained from \eqref{eq:derivative_along_specific_direction} and \eqref{eq:der_of_transition}, followed by projection onto the first component.
\end{enumerate}
\end{corollary}
\begin{proof}
By Lemma~\ref{lemma:topology_of_G0} and Lemma~\ref{lemma:topology_of_K0}, both $\mathcal{G}_0$ and $\mathcal{K}_0$ are smooth manifolds, and $\mathscr{T}$ is smooth. Thus the proof reduces to applying Corollary~\ref{cor:generalized_G} and Proposition~\ref{prop:smooth_selection_on_specific_direction}. Only one point needs to be verified: $\mathcal{G}_0\cup \mathcal{K}_0$ is indeed dense in $\mathbb{V}$. This is seen as follows.

Define
\begin{equation*}
	\begin{aligned}
		&\mathbb{V}_{de}:=\{\mathbf{B}\in\mathbb{R}^{m\times n}:\rank(\mathbf{B})<\min\{m,n\}\}\times \mathbb{R}^m\times \mathbb{R}_{++},\\
		&\mathcal{Z}:=\{\alpha=(\mathbf{B},\mathbf{r},R)\in\mathbb{R}^{m\times n}\times \mathbb{R}^m\times \mathbb{R}_{++}:\Delta(\mathscr{T}(\alpha))=0\}.
	\end{aligned}
\end{equation*}
Then, by \eqref{eq:set_for_nls}, $\mathbb{V}\setminus(\mathcal{G}_0\cup\mathcal{K}_0)\subseteq \mathbb{V}_{de}\cup \mathcal{Z}$. Thus it suffices to show that, for any $\alpha\in \mathbb{V}_{de}\cup \mathcal{Z}$, there exists a sequence $\{\alpha_k\}\subseteq \mathcal{G}_0\cup\mathcal{K}_0$ such that $\alpha_k\to \alpha$.

For any $\alpha=(\mathbf{B},\mathbf{r},R)\in\mathcal{Z}$, by \eqref{eq:indicator} we have $\Delta(\mathscr{T}(\alpha))=\norm{-(\mathbf{B}^\tp\mathbf{B})^\dag\mathbf{B}^\tp\mathbf{r}}^2-R^2$, which is continuous in $R$. Since $R>0$, choosing $\varepsilon_k:=\min\{\frac{R}{2},\frac{1}{2k}\}$ and setting $\alpha_k:=(\mathbf{B},\mathbf{r},R-\varepsilon_k)$, we have $\alpha_k\to \alpha$ and $\Delta(\mathscr{T}(\alpha_k))=\norm{-(\mathbf{B}^\tp\mathbf{B})^\dag\mathbf{B}^\tp\mathbf{r}}^2-(R-\varepsilon_k)^2>0$. Hence $\{\alpha_k\}\subseteq \mathcal{G}_0$ by \eqref{eq:set_for_nls}, and $\norm{\alpha_k-\alpha}=\varepsilon_k<\frac{1}{k}$.

For any $\alpha=(\mathbf{B},\mathbf{r},R)\in\mathbb{V}_{de}$ with $\alpha\not\in \mathcal{Z}$, if $\Delta(\mathscr{T}(\alpha))>0$, then $\alpha\in\mathcal{G}_0$ by \eqref{eq:set_for_nls}, so we choose $\alpha_k\equiv \alpha$ and the argument is complete. If $\Delta(\mathscr{T}(\alpha))<0$, then, since the set of matrices of rank $\min\{m,n\}$ is dense in $\mathbb{R}^{m\times n}$ (it is the complement of the common zero set of all maximal minors, a proper algebraic set), we can choose a sequence $\tilde{\alpha}_k:=(\mathbf{B}_k,\mathbf{r},R)$ with $\rank(\mathbf{B}_k)=\min\{m,n\}$ and $\norm{\tilde{\alpha}_k-\alpha}< \frac{1}{k}$.

For each $k$, if $\Delta(\mathscr{T}(\tilde{\alpha}_k))\neq 0$, set $\alpha_k=\tilde{\alpha}_k$; then $\alpha_k\in \mathcal{G}_0\cup\mathcal{K}_0$ by \eqref{eq:set_for_nls}. Otherwise, $\tilde{\alpha}_k\in\mathcal{Z}$, and the argument already established for $\mathcal{Z}$ yields a point $\alpha_k\in\mathcal{G}_0$ with $\norm{\alpha_k-\tilde{\alpha}_k}<\frac{1}{k}$. In either case we obtain a sequence $\{\alpha_k\}\subseteq \mathcal{G}_0\cup \mathcal{K}_0$ with $\norm{\alpha_k-\alpha}<\frac{2}{k}$ for every $k$. Hence $\alpha_k\to \alpha$, which completes the proof.\qed
\end{proof}
\section{Graphical Derivative and Coderivative of $\mathcal{S}_{KKT}$}\label{sec:derivative}
In this section, we compute the graphical derivative and coderivative of the KKT mapping $\mathcal{S}_{KKT}$. The computation is divided into three parts according to the complementarity condition $\lambda(\norm{\mathbf{x}}^2-R^2)=0$ in \eqref{eq:kkt_1}. As a preliminary step, we analyze the KKT system in greater depth and prove several lemmas concerning the geometry and topology of tangent and normal cones.

By \eqref{eq:kkt-mapping} and the definition of the graph, we obtain
\begin{equation}\label{eq:gph_kkt_mapping}
\begin{aligned}
	\mathsf{G}&:=\gph(\mathcal{S}_{KKT})\\
	&=\{(\xi;\mathbf{x},\lambda)\in\mathbb{U}\times \mathbb{R}^n\times \mathbb{R}: (\mathbf{A}+2\lambda\mathbf{I}_n)\mathbf{x}+\mathbf{b}=\mathbf{0};
	\lambda(\norm{\mathbf{x}}^2-R^2)=0;
	\lambda\geq 0;
	\norm{\mathbf{x}}^2\leq R^2\}.
\end{aligned}
\end{equation}
According to the complementarity condition $\lambda(\norm{\mathbf{x}}^2-R^2)=0$, the set $\mathsf{G}$ decomposes into three disjoint parts $\mathsf{G}=\mathsf{G}_p\sqcup\mathsf{G}_d\sqcup\mathsf{G}_{pd}$, where
\begin{equation}\label{eq:division_of_kkt}
\begin{aligned}
	&\mathsf{G}_{p}=\{(\mathbf{A},\mathbf{b},c,R;\mathbf{x},\lambda)\in\mathbb{U}\times \mathbb{R}^n\times \mathbb{R}: \norm{\mathbf{x}}=R,\ \lambda>0,\ (\mathbf{A}+2\lambda\mathbf{I}_n)\mathbf{x}+\mathbf{b}=\mathbf{0}\},\\
	&\mathsf{G}_d=\{(\mathbf{A},\mathbf{b},c,R;\mathbf{x},\lambda)\in\mathbb{U}\times \mathbb{R}^n\times \mathbb{R}: \norm{\mathbf{x}}<R,\ \lambda=0,\ \mathbf{Ax}+\mathbf{b}=\mathbf{0}\},\\
	&\mathsf{G}_{pd}=\{(\mathbf{A},\mathbf{b},c,R;\mathbf{x},\lambda)\in\mathbb{U}\times \mathbb{R}^n\times \mathbb{R}: \norm{\mathbf{x}}=R,\ \lambda=0,\ \mathbf{A}\mathbf{x}+\mathbf{b}=\mathbf{0}\}.
\end{aligned}
\end{equation}

\begin{lemma}\label{lem:top_of_the_division}
$\mathsf{G}_p$ and $\mathsf{G}_d$ are open relative to $\mathsf{G}$.
\end{lemma}
\begin{proof}
Note that $\mathsf{G}_p=\mathsf{G}\cap (\mathbb{U}\times \mathbb{R}^n\times \mathbb{R}_{++})$ and $\mathsf{G}_d=\mathsf{G}\cap \mathcal{W}$, where $\mathcal{W}:=\{(\mathbf{A},\mathbf{b},c,R;\mathbf{x},\lambda)\in \mathbb{U}\times \mathbb{R}^n\times \mathbb{R}: \norm{\mathbf{x}}<R\}$. Since $\mathbb{U}\times \mathbb{R}^n\times \mathbb{R}_{++}$ and $\mathcal{W}$ are open in $\mathbb{U}\times \mathbb{R}^n\times \mathbb{R}$, it follows from the definition of the subspace topology that $\mathsf{G}_p$ and $\mathsf{G}_d$ are open relative to $\mathsf{G}$.
\end{proof}
By Lemma~\ref{lem:top_of_the_division}, $\mathsf{G}_p$ and $\mathsf{G}_d$ are open in $\mathsf{G}$; since the tangent cone, the regular tangent cone, the normal cone, and the regular normal cone are \emph{local} quantities, we obtain
\begin{equation}\label{eq:local_reduction}
\begin{aligned}
	&\mathfrak{O}_{\zeta_1}(\mathsf{G})=\mathfrak{O}_{\zeta_1}(\mathsf{G}_p), \quad \forall \mathfrak{O}\in \{T,\hat{T},N,\hat{N}\},\ \zeta_1\in \mathsf{G}_p;\\
	&\mathfrak{O}_{\zeta_2}(\mathsf{G})=\mathfrak{O}_{\zeta_2}(\mathsf{G}_d), \quad \forall \mathfrak{O}\in \{T,\hat{T},N,\hat{N}\},\ \zeta_2\in \mathsf{G}_d.
\end{aligned}
\end{equation}
Here $T,\hat{T},N,\hat{N}$ are viewed as operators computing the tangent cone, the regular tangent cone, the normal cone, and the regular normal cone, respectively.
In what follows, we frequently invoke Proposition~\ref{prop:normal-cone-expression}, for which the important constraint qualification \eqref{eq:constraint-qualification} is a prerequisite. We present an equivalent condition, expressed in terms of the differential, that may be simpler to verify in practice.
\begin{lemma}\label{lem:equiv_CQ}
Let $\Omega\subseteq\mathbb{R}^N$, $\Xi\subseteq \mathbb{R}^M$, and let $F:\mathbb{R}^N\to\mathbb{R}^M$ with $F=(f_1,\dots,f_M)$ be $\mathcal{C}^1$. If $\Omega$ is regular at $\bar{\mathbf{x}}\in\Omega$, then the following two constraint qualifications are equivalent at $\bar{\mathbf{x}}$:
\begin{itemize}
	\item[$(a)$] $\{\mathbf{y}=(y_1,\dots,y_M)^\tp\in N_{\Xi}(F(\bar{\mathbf{x}})): -\sum_{i=1}^My_i\nabla f_i(\bar{\mathbf{x}})\in N_{\Omega}(\bar{\mathbf{x}})\}=\{\mathbf{0}\}$.
	\item[$(b)$] $\{\mathbf{y}\in N_{\Xi}(F(\bar{\mathbf{x}})):\inner{\mathbf{y},d_{\mathbf{x}}F(\bar{\mathbf{x}})[\mathbf{d}]}\geq 0,\ \forall \mathbf{d}\in T_{\Omega}(\bar{\mathbf{x}})\}=\{\mathbf{0}\}$.
\end{itemize}
In particular, both constraint qualifications hold at $\bar{\mathbf{x}}$ whenever one of the following conditions is satisfied:
\begin{enumerate}
	\item $N_{\Xi}(F(\bar{\mathbf{x}}))=\{\mathbf{0}\}$.
	\item $d_{\mathbf{x}}F(\bar{\mathbf{x}})[T_{\Omega}(\bar{\mathbf{x}})]=\mathbb{R}^M$, that is, $d_{\mathbf{x}}F(\bar{\mathbf{x}})|_{T_{\Omega}(\bar{\mathbf{x}})}$ is surjective.
\end{enumerate}
\end{lemma}
\begin{proof}
Since $\Omega$ is regular at $\bar{\mathbf{x}}$, we have $N_{\Omega}(\bar{\mathbf{x}})=\hat{N}_{\Omega}(\bar{\mathbf{x}})$.
Recall that $\mathbf{J}:=J_{\mathbf{x}}F(\bar{\mathbf{x}})$ is the Jacobian matrix of $F$ at $\bar{\mathbf{x}}$; by definition it is the matrix of the differential $d_{\mathbf{x}}F(\bar{\mathbf{x}})$ (a linear operator from $\mathbb{R}^N$ to $\mathbb{R}^M$) with respect to the bases $\{\frac{\partial }{\partial x_i}|_{\bar{\mathbf{x}}}\}_{1\leq i\leq N}$ and $\{\frac{\partial }{\partial y_j}|_{F(\bar{\mathbf{x}})}\}_{1\leq j\leq M}$, so that
\[
\mathbf{J}=\begin{pmatrix}
	\frac{\partial f_1}{\partial x_1}(\bar{\mathbf{x}})&\cdots&\frac{\partial f_1}{\partial x_N}(\bar{\mathbf{x}})\\
	\vdots&\ddots&\vdots\\
	\frac{\partial f_M}{\partial x_1}(\bar{\mathbf{x}})&\cdots&\frac{\partial f_M}{\partial x_N}(\bar{\mathbf{x}})
\end{pmatrix}
=\begin{pmatrix}
	(\nabla f_1(\bar{\mathbf{x}}))^\tp\\
	\vdots\\
	(\nabla f_M(\bar{\mathbf{x}}))^\tp
\end{pmatrix},
\]
where each $\nabla f_i(\bar{\mathbf{x}})$ is taken as a column vector for $i=1,\dots,M$. Therefore, by Lemma~\ref{lem:conjugation_relation_for_tan_and_norm} and the properties of adjoint operators, we obtain
\begin{multline*}
	-\sum_{i=1}^My_i\nabla f_i(\bar{\mathbf{x}})\in N_{\Omega}(\bar{\mathbf{x}})\Longleftrightarrow -\mathbf{J}^\tp \mathbf{y}\in N_{\Omega}(\bar{\mathbf{x}})\Longleftrightarrow \inner{\mathbf{J}^\tp \mathbf{y},\mathbf{d}}\geq 0,\ \forall \mathbf{d}\in T_{\Omega}(\bar{\mathbf{x}})\\ \Longleftrightarrow \inner{\mathbf{y},d_{\mathbf{x}}F(\bar{\mathbf{x}})[\mathbf{d}]}\geq 0,\ \forall \mathbf{d}\in T_{\Omega}(\bar{\mathbf{x}}).
\end{multline*}
Thus the first assertion holds. The second follows from elementary linear algebra.\qed
\end{proof}
With the preparation above, we can now compute the graphical derivative and coderivative of $\mathcal{S}_{KKT}$ case by case. Denote $\mathbb{X}:=\Sym(n,\mathbb{R})\times \mathbb{R}^n\times \mathbb{R}\times\mathbb{R}\times \mathbb{R}^n\times \mathbb{R}\cong \mathbb{R}^{3+\frac{n(n+5)}{2}}$, which is also isomorphic to the tangent space of $\mathbb{U}\times \mathbb{R}^n\times \mathbb{R}_+$ at each point with $\lambda>0$. 
Furthermore, let
\begin{equation}\label{eq:constraint_fcn}
\begin{aligned}
	&H_0(\zeta):=(\lambda,\mathbf{Ax}+\mathbf{b}),\quad \forall \zeta=(\mathbf{A},\mathbf{b},c,R;\mathbf{x},\lambda)\in \mathbb{U}\times\mathbb{R}^n\times \mathbb{R}_+;\\
	&H_1(\zeta):=(\mathbf{A}+2\lambda\mathbf{I}_n)\mathbf{x}+\mathbf{b},\quad \forall \zeta=(\mathbf{A},\mathbf{b},c,R;\mathbf{x},\lambda)\in \mathbb{U}\times\mathbb{R}^n\times \mathbb{R}_+.
\end{aligned}
\end{equation}
Then
\begin{equation}\label{eq:diff_of_constraint_fcn}
\begin{aligned}
	&d_{\zeta}H_0(\zeta)[\eta]=(\mu,(\mathbf{V}\mathbf{x}+\mathbf{A}\mathbf{d}+\mathbf{v})^\tp)^\tp,\quad \forall \eta:=(\mathbf{V},\mathbf{v},v,\nu; \mathbf{d},\mu)\in \mathbb{X};\\
	&d_{\zeta}H_1(\zeta)[\eta]=(\mathbf{V}+2\mu\mathbf{I}_n)\mathbf{x}+(\mathbf{A}+2\lambda\mathbf{I}_n)\mathbf{d}+\mathbf{v},\quad \forall \eta:=(\mathbf{V},\mathbf{v},v,\nu; \mathbf{d},\mu)\in \mathbb{X}.
\end{aligned}
\end{equation}
In addition, for $\zeta=(\mathbf{A},\mathbf{b},c,R;\mathbf{x},\lambda)\in \mathbb{U}\times\mathbb{R}^n\times \mathbb{R}_+$, define
\begin{equation}\label{eq:linear_oper_1}
\begin{array}{rl}
	\mathcal{L}_{\zeta}:\mathbb{X}&\longrightarrow \mathbb{R}^{n+1},\\
	\eta&\mapsto (\mathbf{x}^\tp\mathbf{d}-R\nu,(d_{\zeta}H_1(\zeta)[\eta])^\tp)^\tp,\quad \forall \eta:=(\mathbf{V},\mathbf{v},v,\nu; \mathbf{d},\mu)\in \mathbb{X}.
\end{array}
\end{equation}
\subsection{The simple cases}\label{sec:simple}
\begin{lemma}\label{lem:tang_norm_cone_of_Gd}
For any $\bar{\zeta}:=(\bar{\mathbf{A}},\bar{\mathbf{b}},\bar{c},\bar{R};\bar{\mathbf{x}},\bar{\lambda})\in \mathsf{G}_d$, denote $\bar{\xi}:=(\bar{\mathbf{A}},\bar{\mathbf{b}},\bar{c},\bar{R})$ and $\bar{\mathbf{q}}:=(\bar{\mathbf{x}},\bar{\lambda})$. For any $\theta=(\mathbf{B},\mathbf{c},d,T)\in\Sym(n,\mathbb{R})\times\mathbb{R}^n\times \mathbb{R}\times\mathbb{R}$ and $\mathbf{a}=(\mathbf{y},\tau)\in \mathbb{R}^n\times \mathbb{R}$, we have
\begin{equation}\label{eq:tang_norm_cone_of_Gd}
	\begin{aligned}
		&D\mathcal{S}_{KKT}(\bar{\xi}|\bar{\mathbf{q}})(\theta)=\{(\mathbf{d},0)\in \mathbb{R}^n\times\mathbb{R}:\mathbf{B}\bar{\mathbf{x}}+\bar{\mathbf{A}}\mathbf{d}+\mathbf{c}=\mathbf{0}\},\\
		&D^*\mathcal{S}_{KKT}(\bar{\xi}|\bar{\mathbf{q}})(\mathbf{a})=\{\beta\in \Sym(n,\mathbb{R})\times \mathbb{R}^n\times \mathbb{R}\times\mathbb{R}: (\beta,-\mathbf{a})\in\im((d_{\zeta}H_0(\bar{\zeta}))^*)\},
	\end{aligned}
\end{equation}
where $(d_{\zeta}H_0(\bar{\zeta}))^*$ is the adjoint of the linear mapping $d_{\zeta}H_0(\bar{\zeta})$.
\end{lemma}
\begin{proof}
Let $\mathcal{W}$ be as in the proof of Lemma~\ref{lem:top_of_the_division}. By that proof,
\[
\mathsf{G}_d=\{(\mathbf{A},\mathbf{b},c,R;\mathbf{x},\lambda)\in\mathcal{W}: \lambda=0,\ \mathbf{Ax}+\mathbf{b}=\mathbf{0}\}.
\]
The set $\mathcal{W}$ is open in $\mathbb{U}\times \mathbb{R}^n\times \mathbb{R}$ and also open in $\mathbb{X}$, since $\mathbb{U}\times \mathbb{R}^n\times \mathbb{R}$ is open in $\mathbb{X}$. Hence $\mathcal{W}$ is an open submanifold of $\mathbb{X}$, and by \cite[Example~6.8 \& Theorem~6.13, Chapter~6]{rockafellar2009variational} we get
\[
T_{\mathcal{W}}(\zeta)=\hat{T}_{\mathcal{W}}(\zeta)=\mathbb{X},\quad
N_{\mathcal{W}}(\zeta)=\hat{N}_{\mathcal{W}}(\zeta)=\{\mathbf{0}\}.
\]
Clearly, $\mathsf{G}_d=\{\zeta=(\mathbf{A},\mathbf{b},c,R;\mathbf{x},\lambda)\in\mathcal{W}:H_0(\zeta)=\mathbf{0}\}$ with $H_0$ defined in \eqref{eq:constraint_fcn}. By direct calculation, for the set $\{\mathbf{0}\}\subseteq \mathbb{R}^{n+1}$ we have
\begin{equation}\label{eq:norm_tang_to_singleton}
	T_{\{\mathbf{0}\}}(\mathbf{0})=\hat{T}_{\{\mathbf{0}\}}(\mathbf{0})=\{\mathbf{0}\},\quad N_{\{\mathbf{0}\}}(\mathbf{0})=\hat{N}_{\{\mathbf{0}\}}(\mathbf{0})=\mathbb{R}^{n+1}.
\end{equation}
By \eqref{eq:diff_of_constraint_fcn}, for any $(\varepsilon,\mathbf{m}^\tp)^\tp\in \mathbb{R}^{n+1}$ with $\varepsilon\in\mathbb{R}$, let $\eta_0:=(\mathbf{0},\mathbf{m},0,0;\mathbf{0},\varepsilon)\in\mathbb{X}=T_{\mathcal{W}}(\bar{\zeta})$; then $d_{\zeta}H_0(\bar{\zeta})[\eta_0]=(\varepsilon,\mathbf{m}^\tp)^\tp$. Thus $d_{\zeta}H_0(\bar{\zeta})[T_{\mathcal{W}}(\bar{\zeta})]=\mathbb{R}^{n+1}$. By Lemma~\ref{lem:equiv_CQ}, the constraint qualification \eqref{eq:constraint-qualification} is satisfied. Hence, by Proposition~\ref{prop:normal-cone-expression}, Lemma~\ref{lem:conjugation_relation_for_tan_and_norm} and \eqref{eq:local_reduction}, we obtain
\begin{equation}\label{eq:tang_norm_cone_of_Gd0}
	\begin{aligned}
		&T_{\mathsf{G}}(\bar{\zeta})=T_{\mathsf{G}_d}(\bar{\zeta})=\hat{T}_{\mathsf{G}_d}(\bar{\zeta})=\{(\mathbf{V},\mathbf{v},v,\nu;\mathbf{d},\mu)\in\mathbb{X}:\mu=0,\ \mathbf{V}\bar{\mathbf{x}}+\bar{\mathbf{A}}\mathbf{d}+\mathbf{v}=\mathbf{0}\},\\
		&N_{\mathsf{G}}(\bar{\zeta})=N_{\mathsf{G}_d}(\bar{\zeta})=\hat{N}_{\mathsf{G}_d}(\bar{\zeta})=(T_{\mathsf{G}}(\bar{\zeta}))^{\perp}=\im((d_{\zeta}H_0(\bar{\zeta}))^*).
	\end{aligned}
\end{equation}
Then \eqref{eq:tang_norm_cone_of_Gd} follows from \eqref{eq:def_of_gph_der} and \eqref{eq:def_of_coder}.
\end{proof}
\begin{lemma}\label{lem:tang_norm_cone_of_Gp}
For any $\bar{\zeta}:=(\bar{\mathbf{A}},\bar{\mathbf{b}},\bar{c},\bar{R};\bar{\mathbf{x}},\bar{\lambda})\in \mathsf{G}_p$, denote $\bar{\xi}:=(\bar{\mathbf{A}},\bar{\mathbf{b}},\bar{c},\bar{R})$ and $\bar{\mathbf{q}}:=(\bar{\mathbf{x}},\bar{\lambda})$. For any $\theta=(\mathbf{B},\mathbf{c},d,T)\in\Sym(n,\mathbb{R})\times\mathbb{R}^n\times \mathbb{R}\times\mathbb{R}$ and $\mathbf{a}=(\mathbf{y},\tau)\in \mathbb{R}^n\times \mathbb{R}$,
\begin{equation}\label{eq:tangent_norm_of_Gp}
	\begin{aligned}
		&D\mathcal{S}_{KKT}(\bar{\xi}|\bar{\mathbf{q}})(\theta)=\{(\mathbf{d},\mu)\in \mathbb{R}^n\times\mathbb{R}:\bar{\mathbf{x}}^\tp\mathbf{d}=T\bar{R},\ (\mathbf{B}+2\mu\mathbf{I}_n)\bar{\mathbf{x}}+(\bar{\mathbf{A}}+2\bar{\lambda}\mathbf{I}_n)\mathbf{d}+\mathbf{c}=\mathbf{0}\},\\
		&D^*\mathcal{S}_{KKT}(\bar{\xi}|\bar{\mathbf{q}})(\mathbf{a})=\{\beta\in \Sym(n,\mathbb{R})\times \mathbb{R}^n\times \mathbb{R}\times\mathbb{R}:(\beta,-\mathbf{a})\in\im(\mathcal{L}_{\bar{\zeta}}^*)\},
	\end{aligned}
\end{equation}
where $\mathcal{L}_{\bar{\zeta}}^*$ is the adjoint operator of $\mathcal{L}_{\bar{\zeta}}$  \eqref{eq:linear_oper_1} with respect to the Euclidean metric.
\end{lemma}
\begin{proof}
Let $\mathcal{V}:=\{(R;\mathbf{x})\in\mathbb{R}_{++}\times\mathbb{R}^n:\norm{\mathbf{x}}=R\}$ and
\[
\mathsf{K}:=\{(\mathbf{A},\mathbf{b},c,R;\mathbf{x},\lambda)\in\mathbb{U}\times \mathbb{R}^n\times \mathbb{R}: \norm{\mathbf{x}}=R,\ \lambda>0\}=\Sym(n,\mathbb{R})\times \mathbb{R}^n\times \mathbb{R}\times \mathcal{V}\times\mathbb{R}_{++}.
\]
Then $\mathsf{K}$ is a smooth manifold. Indeed, it is enough to prove that $\mathcal{V}$ is a smooth manifold. Define $Q:\mathbb{R}_{++}\times \mathbb{R}^n\to \mathbb{R}$ by $Q(R;\mathbf{x}):=\mathbf{x}^\tp\mathbf{x}-R^2$; then $\mathcal{V}=Q^{-1}(0)$. By direct calculation, $\nabla Q(R;\mathbf{x})=(-2R,2\mathbf{x}^\tp)^\tp$. So $\nabla Q\neq \mathbf{0}$ on $\mathbb{R}_{++}\times\mathbb{R}^n$. Thus $0$ is a regular value of $Q$, and by \cite[Corollary~5.14]{Lie2012smooth}, $\mathcal{V}$ is a smooth manifold.

Clearly $\mathsf{G}_p=\{\zeta=(\mathbf{A},\mathbf{b},c,R;\mathbf{x},\lambda)\in\mathsf{K}:H_1(\zeta)=\mathbf{0}\}$ with $H_1$ defined in \eqref{eq:constraint_fcn}. By \cite[Example~6.8 \& Theorem~6.13, Chapter~6]{rockafellar2009variational}, for any $\zeta=(\mathbf{A},\mathbf{b},c,R;\mathbf{x},\lambda)\in \mathsf{K}$,
\begin{equation}\label{eq:tangent_norm_1}
	\begin{aligned}
		&T_{\mathsf{K}}(\zeta)=\hat{T}_{\mathsf{K}}(\zeta)=\Sym(n,\mathbb{R})\times \mathbb{R}^n\times \mathbb{R}\times T_{(R;\mathbf{x})}\mathcal{V}\times \mathbb{R},\\
		&N_{\mathsf{K}}(\zeta)=\hat{N}_{\mathsf{K}}(\zeta)=\{\mathbf{0}\}\times \{\mathbf{0}\}\times \{0\}\times N_{(R;\mathbf{x})}\mathcal{V}\times \{0\},\\
		&T_{(R;\mathbf{x})}\mathcal{V}=\{(t;\mathbf{t})\in\mathbb{R}\times \mathbb{R}^n: \mathbf{x}^\tp\mathbf{t}=tR\},\quad N_{(R;\mathbf{x})}\mathcal{V}=\{a(-R,\mathbf{x}^\tp)^\tp:a\in\mathbb{R}\}.
	\end{aligned}
\end{equation}
By \eqref{eq:diff_of_constraint_fcn}, for any $\mathbf{m}\in \mathbb{R}^{n}$, let $\eta_0:=(\mathbf{0},\mathbf{m},0,0;\mathbf{0},0)\in T_{\mathsf{K}}(\bar{\zeta})$; then $d_{\zeta}H_1(\bar{\zeta})[\eta_0]=\mathbf{m}$. Thus $d_{\zeta}H_1(\bar{\zeta})[T_{\mathsf{K}}(\bar{\zeta})]=\mathbb{R}^{n}$. By Lemma~\ref{lem:equiv_CQ}, the constraint qualification \eqref{eq:constraint-qualification} is satisfied. Hence, by Proposition~\ref{prop:normal-cone-expression}, Lemma~\ref{lem:conjugation_relation_for_tan_and_norm}, \eqref{eq:tangent_norm_1}, \eqref{eq:norm_tang_to_singleton} and \eqref{eq:local_reduction}, we obtain
\begin{equation}\label{eq:tang_norm_for_Gp}
	\begin{aligned}
		&T_{\mathsf{G}}(\bar{\zeta})=T_{\mathsf{G}_p}(\bar{\zeta})=\hat{T}_{\mathsf{G}_p}(\bar{\zeta})=\{(\mathbf{V},\mathbf{v},v,\nu;\mathbf{d},\mu)\in\mathbb{X}:\bar{\mathbf{x}}^\tp\mathbf{d}=\nu \bar{R},\\
		&\quad (\mathbf{V}+2\mu\mathbf{I}_n)\bar{\mathbf{x}}+(\bar{\mathbf{A}}+2\bar{\lambda}\mathbf{I}_n)\mathbf{d}+\mathbf{v}=\mathbf{0}\},\\
		&N_{\mathsf{G}}(\bar{\zeta})=N_{\mathsf{G}_p}(\bar{\zeta})=\hat{N}_{\mathsf{G}_p}(\bar{\zeta})=(T_{\mathsf{G}_p}(\bar{\zeta}))^\perp=\im(\mathcal{L}_{\bar{\zeta}}^*),
	\end{aligned}
\end{equation}
where $\mathcal{L}_{\bar{\zeta}}^*$ is the adjoint operator of $\mathcal{L}_{\bar{\zeta}}$ in \eqref{eq:linear_oper_1}. Thus \eqref{eq:tangent_norm_of_Gp} follows from \eqref{eq:def_of_gph_der} and \eqref{eq:def_of_coder}.
\end{proof}

\subsection{The hard case}\label{sec:hard}
The case of $\mathsf{G}_{pd}$ is more involved, and we need to construct the following two sets:
\begin{equation*}
\begin{aligned}
	&\mathsf{G}_1:=\mathsf{G}_{pd}\cup \mathsf{G}_p=\{(\mathbf{A},\mathbf{b},c,R;\mathbf{x},\lambda)\in\mathbb{U}\times \mathbb{R}^n\times \mathbb{R}: \norm{\mathbf{x}}=R,\ \lambda\geq 0,\ (\mathbf{A}+2\lambda\mathbf{I}_n)\mathbf{x}+\mathbf{b}=\mathbf{0}\},\\
	&\mathsf{G}_{2}:=\mathsf{G}_{pd}\cup \mathsf{G}_d=\{(\mathbf{A},\mathbf{b},c,R;\mathbf{x},\lambda)\in\mathbb{U}\times \mathbb{R}^n\times \mathbb{R}: \norm{\mathbf{x}}\leq R,\ \lambda=0,\ \mathbf{A}\mathbf{x}+\mathbf{b}=\mathbf{0}\}.
\end{aligned}
\end{equation*}
Clearly,
\begin{equation}\label{eq:re_partition}
\mathsf{G}_{pd}=\mathsf{G}_{1}\cap\mathsf{G}_{2},\quad \mathsf{G}=\mathsf{G}_{1}\cup\mathsf{G}_2.
\end{equation}
The following lemmas compute the tangent and normal cones of $\mathsf{G}_1$ and $\mathsf{G}_2$ at points of $\mathsf{G}_{pd}$.
\begin{lemma}\label{lem:tang_norm_G1}
For any $\bar{\zeta}:=(\bar{\mathbf{A}},\bar{\mathbf{b}},\bar{c},\bar{R};\bar{\mathbf{x}},\bar{\lambda})\in \mathsf{G}_{pd}$,
\begin{equation}\label{eq:tang_norm_G1}
	\begin{aligned}
		T_{\mathsf{G}_1}(\bar{\zeta})=\hat{T}_{\mathsf{G}_1}(\bar{\zeta})=&\{(\mathbf{V},\mathbf{v},v,\nu;\mathbf{d},\mu)\in\mathbb{X}:\mu\geq 0,\ \bar{\mathbf{x}}^\tp\mathbf{d}=\nu\bar{R},\\ 
		&\quad (\mathbf{V}+2\mu\mathbf{I}_n)\bar{\mathbf{x}}+(\bar{\mathbf{A}}+2\bar{\lambda}\mathbf{I}_n)\mathbf{d}+\mathbf{v}=\mathbf{0}\},\\
		N_{\mathsf{G}_1}(\bar{\zeta})=\hat{N}_{\mathsf{G}_1}(\bar{\zeta})=&\{(d_{\zeta}H_1(\bar{\zeta}))^*(\mathbf{y})+\eta:\mathbf{y}\in\mathbb{R}^{n},\ \eta=(\mathbf{V},\mathbf{v},v,\nu;\mathbf{d},\mu)\in\mathbb{X},\\ 
		&\quad (\nu;\mathbf{d})\in \{a(\bar{R},\bar{\mathbf{x}}^\tp)^\tp:a\in \mathbb{R}\},\mu\leq 0\},
	\end{aligned}
\end{equation}
where $(d_{\zeta}H_1(\bar{\zeta}))^*$ is the adjoint operator of $d_{\zeta}H_1(\bar{\zeta})$ defined in \eqref{eq:diff_of_constraint_fcn} with respect to the canonical Euclidean metric.
\end{lemma}
\begin{proof}
Let $\mathcal{V}:=\{(R;\mathbf{x})\in\mathbb{R}_{++}\times\mathbb{R}^n:\norm{\mathbf{x}}=R\}$ as in the proof of Lemma~\ref{lem:tang_norm_cone_of_Gp}, and
\[
\mathsf{W}:=\{(\mathbf{A},\mathbf{b},c,R;\mathbf{x},\lambda)\in\mathbb{U}\times \mathbb{R}^n\times \mathbb{R}: \norm{\mathbf{x}}=R,\ \lambda\geq 0\}=\Sym(n,\mathbb{R})\times \mathbb{R}^n\times \mathbb{R}\times \mathcal{V}\times \mathbb{R}_+.
\]
Then $\mathsf{G}_1=\{\zeta\in \mathsf{W}: H_1(\zeta)=\mathbf{0}\}$. By \cite[Section~C, Chapter~6]{rockafellar2009variational}, every $s\in\mathbb{R}_+$ is regular (in the Clarke sense) for the closed set $\mathbb{R}_+$, and
\begin{equation}\label{eq:tang_norm_of_nonegative}
	N_{\mathbb{R}_+}(s)=\hat{N}_{\mathbb{R}_+}(s)=\begin{cases}
		\{0\},&s\neq 0;\\
		\mathbb{R}_-,&s=0;
	\end{cases}\quad
	T_{\mathbb{R}_+}(s)=\hat{T}_{\mathbb{R}_+}(s)=\begin{cases}
		\mathbb{R},&s\neq 0;\\
		\mathbb{R}_+,&s=0.
	\end{cases}
\end{equation}
Note that $\bar{\zeta}\in \mathsf{W}$ and $\bar{\lambda}=0$ because $\bar{\zeta}\in\mathsf{G}_{pd}$. By \cite[Proposition~6.41, Chapter~6]{rockafellar2009variational} and the proof of Lemma~\ref{lem:tang_norm_cone_of_Gp},
\begin{equation}\label{eq:tang_norm_of_W}
	\begin{aligned}
		&T_{\mathsf{W}}(\bar{\zeta})=\hat{T}_{\mathsf{W}}(\bar{\zeta})=\Sym(n,\mathbb{R})\times \mathbb{R}^n\times \mathbb{R}\times \{(t;\mathbf{t})\in\mathbb{R}\times \mathbb{R}^n: \mathbf{x}^\tp\mathbf{t}=tR\}\times \mathbb{R}_+,\\
		&N_{\mathsf{W}}(\bar{\zeta})=\hat{N}_{\mathsf{W}}(\bar{\zeta})=\{\mathbf{0}\}\times\{\mathbf{0}\}\times \{0\}\times \{a(\bar{R},\bar{\mathbf{x}}^\tp)^\tp:a\in \mathbb{R}\}\times \mathbb{R}_{-}.
	\end{aligned}
\end{equation}
For any $\mathbf{m}\in \mathbb{R}^n$, let $\eta_0:=(\mathbf{0},\mathbf{m},0,0;\mathbf{0},0)\in T_{\mathsf{W}}(\bar{\zeta})$; then by \eqref{eq:diff_of_constraint_fcn}, $d_{\zeta}H_1(\bar{\zeta})[\eta_0]=\mathbf{m}$. Therefore $d_{\zeta}H_1(\bar{\zeta})[T_{\mathsf{W}}(\bar{\zeta})]=\mathbb{R}^n$, so by Lemma~\ref{lem:equiv_CQ}, the constraint qualification \eqref{eq:constraint-qualification} is satisfied. Thus \eqref{eq:tang_norm_G1} follows from Proposition~\ref{prop:normal-cone-expression}, Lemma~\ref{lem:conjugation_relation_for_tan_and_norm}, \eqref{eq:tang_norm_of_nonegative} and \eqref{eq:tang_norm_of_W}.
\end{proof}
Before analyzing the tangent and normal cones of $\mathsf{G}_2$ at points of $\mathsf{G}_{pd}$, we first analyze those of
\begin{equation}\label{eq:hyperbolic}
\mathsf{Z}:=\{(R;\mathbf{x})\in \mathbb{R}_{++}\times \mathbb{R}^n:\mathbf{x}^\tp\mathbf{x}\leq R^2\}.
\end{equation}
\begin{lemma}\label{lem:tan_norm_cone_of_hyperbolic}
Let $(R;\mathbf{x})\in \mathsf{Z}$. Then
\begin{equation}\label{eq:tang_norm_of_hyperbolic}
	\begin{aligned}
		&T_{\mathsf{Z}}(R;\mathbf{x})=\hat{T}_{\mathsf{Z}}(R;\mathbf{x})=\begin{cases}
			\{(\nu;\mathbf{d})\in\mathbb{R}\times \mathbb{R}^n: \mathbf{x}^\tp\mathbf{d}-R\nu\leq 0\},& \norm{\mathbf{x}}=R;\\
			\mathbb{R}^{n+1},&\norm{\mathbf{x}}<R,
		\end{cases}\\
		&N_{\mathsf{Z}}(R;\mathbf{x})=\hat{N}_{\mathsf{Z}}(R;\mathbf{x})=\begin{cases}
			\{a(-R, \mathbf{x}^\tp)^\tp\in\mathbb{R}\times \mathbb{R}^n: a\geq 0\},& \norm{\mathbf{x}}=R;\\
			\{\mathbf{0}\},&\norm{\mathbf{x}}<R.
		\end{cases}
	\end{aligned}
\end{equation}
\end{lemma}
\begin{proof}
Define $Q:\mathbb{R}_{++}\times \mathbb{R}^n\to \mathbb{R}$ by $Q(R;\mathbf{x}):=\mathbf{x}^\tp\mathbf{x}-R^2$.
Then $\mathsf{Z}=\{(R;\mathbf{x})\in \mathbb{R}_{++}\times \mathbb{R}^n:Q(R;\mathbf{x})\in\mathbb{R}_{-}\}$.
A direct calculation gives $\nabla Q(R;\mathbf{x})=(-2R,2\mathbf{x}^\tp)^\tp$. So $\nabla Q(R;\mathbf{x})\neq \mathbf{0}$ for any $(R;\mathbf{x})\in \mathbb{R}_{++}\times \mathbb{R}^n$. By definition, $d_{(R;\mathbf{x})}Q(R;\mathbf{x})=\inner{\nabla Q(R;\mathbf{x}),\cdot}$, so $d_{(R;\mathbf{x})}Q(R;\mathbf{x})$ is surjective. Hence, by Lemma~\ref{lem:equiv_CQ}, the constraint qualification \eqref{eq:constraint-qualification} is satisfied.
Furthermore, it is easy to verify that
\begin{equation}\label{eq:tang_norm_of_nonpositive}
	T_{\mathbb{R}_{-}}(s)=\hat{T}_{\mathbb{R}_{-}}(s)=\begin{cases}
		\mathbb{R},&s\neq 0;\\
		\mathbb{R}_{-},&s=0,
	\end{cases}\quad
	N_{\mathbb{R}_{-}}(s)=\hat{N}_{\mathbb{R}_{-}}(s)=\begin{cases}
		\{0\},&s\neq 0;\\
		\mathbb{R}_{+},&s=0.
	\end{cases}
\end{equation}
Therefore \eqref{eq:tang_norm_of_hyperbolic} follows from Proposition~\ref{prop:normal-cone-expression}, Lemma~\ref{lem:conjugation_relation_for_tan_and_norm} and \eqref{eq:tang_norm_of_nonpositive}.
\end{proof}
\begin{lemma}\label{lem:tang_norm_of_G2}
For any $\bar{\zeta}:=(\bar{\mathbf{A}},\bar{\mathbf{b}},\bar{c},\bar{R};\bar{\mathbf{x}},\bar{\lambda})\in \mathsf{G}_{pd}$,
\begin{multline}\label{eq:tang_norm_G2}
	T_{\mathsf{G}_2}(\bar{\zeta})=\hat{T}_{\mathsf{G}_2}(\bar{\zeta})=\{(\mathbf{V},\mathbf{v},v,\nu;\mathbf{d},\mu)\in\mathbb{X}: \bar{\mathbf{x}}^\tp\mathbf{d}-\bar{R}\nu\leq 0,\ \mu=0,\ \mathbf{V}\bar{\mathbf{x}}+\bar{\mathbf{A}}\mathbf{d}+\mathbf{v}=\mathbf{0}\},\\
	N_{\mathsf{G}_2}(\bar{\zeta})=\hat{N}_{\mathsf{G}_2}(\bar{\zeta})=\{\eta+(\mathbf{0},\mathbf{0},0,-a\bar{R},a\bar{\mathbf{x}},0)\in\mathbb{X}: a\geq 0,\ \eta\in \im ((d_{\zeta}H_0(\bar{\zeta}))^*)\},
\end{multline}
where $(d_{\zeta}H_0(\bar{\zeta}))^*$ is the adjoint operator of $d_{\zeta}H_0(\bar{\zeta})$ with respect to the Euclidean metric.
\end{lemma}
\begin{proof}
Let $\mathsf{Y}:=\{(\mathbf{A},\mathbf{b},c,R;\mathbf{x},\lambda)\in\mathbb{U}\times \mathbb{R}^n\times \mathbb{R}: \norm{\mathbf{x}}\leq R\}=\Sym(n,\mathbb{R})\times \mathbb{R}^n\times\mathbb{R}\times \mathsf{Z}\times \mathbb{R}$.
Then $\mathsf{G}_{2}=\{\zeta\in\mathsf{Y}:H_{0}(\zeta)=\mathbf{0}\}$ with $H_0$ defined in \eqref{eq:constraint_fcn}. By \cite[Example~6.8 \& Theorem~6.13, Chapter~6]{rockafellar2009variational}, the fact that $\bar{\zeta}\in \mathsf{G}_{pd}$, and \eqref{eq:tang_norm_of_hyperbolic}, we obtain
\begin{equation}\label{eq:tan_norm_of_Y}
	\begin{aligned}
		&T_{\mathsf{Y}}(\bar{\zeta})=\hat{T}_{\mathsf{Y}}(\bar{\zeta})=\Sym(n,\mathbb{R})\times \mathbb{R}^n\times\mathbb{R}\times \{(\nu;\mathbf{d})\in\mathbb{R}\times \mathbb{R}^n: \bar{\mathbf{x}}^\tp\mathbf{d}-\bar{R}\nu\leq 0\}\times \mathbb{R},\\
		&N_{\mathsf{Y}}(\bar{\zeta})=\hat{N}_{\mathsf{Y}}(\bar{\zeta})=\{\mathbf{0}\}\times \{\mathbf{0}\}\times \{0\}\times \{a(-\bar{R}, \bar{\mathbf{x}}^\tp)^\tp\in\mathbb{R}\times \mathbb{R}^n: a\geq 0\}\times \{0\}.
	\end{aligned}
\end{equation}
For any $(\mu,\mathbf{v}^\tp)^\tp\in\mathbb{R}\times\mathbb{R}^n$, let $\eta_0:=(\mathbf{0},\mathbf{v},0,0;\mathbf{0},\mu)\in T_{\mathsf{Y}}(\bar{\zeta})$. Then $d_{\zeta}H_0(\bar{\zeta})[\eta_0]=(\mu,\mathbf{v}^\tp)^\tp$. Thus $d_{\zeta}H_0(\bar{\zeta})[T_{\mathsf{Y}}(\bar{\zeta})]=\mathbb{R}^{n+1}$. Hence, by Lemma~\ref{lem:equiv_CQ}, the constraint qualification \eqref{eq:constraint-qualification} is satisfied. Therefore \eqref{eq:tang_norm_G2} follows from Proposition~\ref{prop:normal-cone-expression}, \eqref{eq:tan_norm_of_Y} and \eqref{eq:tang_norm_of_hyperbolic}.
\end{proof}
\begin{lemma}\label{lem:tang_norm_cone_of_Gpd}
For any $\bar{\zeta}:=(\bar{\mathbf{A}},\bar{\mathbf{b}},\bar{c},\bar{R};\bar{\mathbf{x}},\bar{\lambda})\in \mathsf{G}_{pd}$, we have
\begin{equation}\label{eq:tang_norm_cone_of_Gpd}
	T_{\mathsf{G}}(\bar{\zeta})=T_{\mathsf{G}_1}(\bar{\zeta})\cup T_{\mathsf{G}_2}(\bar{\zeta}), \quad N_{\mathsf{G}}(\bar{\zeta})\supseteq \hat{N}_{\mathsf{G}}(\bar{\zeta})=\hat{N}_{\mathsf{G}_1}(\bar{\zeta})\cap \hat{N}_{\mathsf{G}_2}(\bar{\zeta}),
\end{equation}
with $T_{\mathsf{G}_1}(\bar{\zeta})$, $T_{\mathsf{G}_2}(\bar{\zeta})$, $\hat{N}_{\mathsf{G}_1}(\bar{\zeta})$, $\hat{N}_{\mathsf{G}_2}(\bar{\zeta})$ computed in \eqref{eq:tang_norm_G1} and \eqref{eq:tang_norm_G2}.
\end{lemma}
\begin{proof}
Suppose $\eta:=(\mathbf{V},\mathbf{v},v,\nu;\mathbf{d},\mu)\in T_{\mathsf{G}}(\bar{\zeta})$. Then, by definition \eqref{eq:def_tang_cone}, there exist $\eta^k:=(\mathbf{V}^k,\mathbf{v}^k,v^k,\nu^k;\mathbf{d}^k,\mu^k)\to (\mathbf{V},\mathbf{v},v,\nu;\mathbf{d},\mu)$ and $\tau^k\downarrow 0$ such that $\bar{\zeta}+\tau^k\eta^k\in \mathsf{G}=\mathsf{G}_1\cup\mathsf{G}_{2}$. By passing to a subsequence if necessary, we may assume that $\{\bar{\zeta}+\tau^k\eta^k\}$ is contained in either $\mathsf{G}_1$ or $\mathsf{G}_{2}$. Therefore $\eta\in T_{\mathsf{G}_1}(\bar{\zeta})\cup T_{\mathsf{G}_2}(\bar{\zeta})$. The converse inclusion follows directly from definition \eqref{eq:def_tang_cone}, since every sequence in $\mathsf{G}_i$ for $i=1,2$ is contained in $\mathsf{G}$. Hence the first equality of \eqref{eq:tang_norm_cone_of_Gpd} holds.

As for the second assertion, the relation $N_{\mathsf{G}}(\bar{\zeta})\supseteq \hat{N}_{\mathsf{G}}(\bar{\zeta})$ is proved in \cite[Proposition~6.5]{rockafellar2009variational}. Furthermore, by definition \eqref{eq:def_reg_norm_cone} and $\mathsf{G}=\mathsf{G}_1\cup\mathsf{G}_2$,
\[
\begin{aligned}
	\hat{N}_{\mathsf{G}}(\bar{\zeta})&=\{\eta\in\mathbb{X}:\inner{\eta,\mathbf{y}-\bar{\zeta}}\leq \o(\norm{\mathbf{y}-\bar{\zeta}}),\ \forall \mathbf{y}\in \mathsf{G}\}\\
	&=\{\eta\in\mathbb{X}:\inner{\eta,\mathbf{y}-\bar{\zeta}}\leq \o(\norm{\mathbf{y}-\bar{\zeta}}),\ \forall \mathbf{y}\in \mathsf{G}_1\}\\
	&\quad \cap \{\eta\in\mathbb{X}:\inner{\eta,\mathbf{y}-\bar{\zeta}}\leq \o(\norm{\mathbf{y}-\bar{\zeta}}),\ \forall \mathbf{y}\in \mathsf{G}_2\}=\hat{N}_{\mathsf{G}_1}(\bar{\zeta})\cap \hat{N}_{\mathsf{G}_2}(\bar{\zeta}).
\end{aligned}
\]
\end{proof}
Collecting all the computations made in this section, we state the following theorem.
\begin{theorem}\label{thm:gph_der_and_coder_of_kkt_map}
The graphical derivative $D\mathcal{S}_{KKT}$ and the coderivative $D^*\mathcal{S}_{KKT}$ of $\mathcal{S}_{KKT}$ admit the following expressions: for any $\bar{\zeta}:=(\bar{\mathbf{A}},\bar{\mathbf{b}},\bar{c},\bar{R};\bar{\mathbf{x}},\bar{\lambda})\in \mathsf{G}=\gph(\mathcal{S}_{KKT})$, denote $\bar{\xi}:=(\bar{\mathbf{A}},\bar{\mathbf{b}},\bar{c},\bar{R})$ and $\bar{\mathbf{q}}:=(\bar{\mathbf{x}},\bar{\lambda})$.
\begin{enumerate}
	\item[$(a)$] If $\bar{\zeta}\in\mathsf{G}_p$, then $D\mathcal{S}_{KKT}(\bar{\xi}|\bar{\mathbf{q}})$ and $D^*\mathcal{S}_{KKT}(\bar{\xi}|\bar{\mathbf{q}})$ are given by \eqref{eq:tangent_norm_of_Gp}.
	\item[$(b)$] If $\bar{\zeta}\in\mathsf{G}_d$, then $D\mathcal{S}_{KKT}(\bar{\xi}|\bar{\mathbf{q}})$ and $D^*\mathcal{S}_{KKT}(\bar{\xi}|\bar{\mathbf{q}})$ are given by \eqref{eq:tang_norm_cone_of_Gd}.
	\item[$(c)$] If $\bar{\zeta}\in\mathsf{G}_{pd}$, then the following hold. For any $\theta=(\mathbf{B},\mathbf{c},d,T)\in\Sym(n,\mathbb{R})\times\mathbb{R}^n\times \mathbb{R}\times\mathbb{R}$ and $\mathbf{a}=(\mathbf{y},\tau)\in \mathbb{R}^n\times \mathbb{R}$,
	\begin{equation}\label{eq:gph_der_coder_of_Gpd}
		\begin{aligned}
			&D\mathcal{S}_{KKT}(\bar{\xi}|\bar{\mathbf{q}})(\theta)=\{\tau\in \mathbb{R}^{n+1}: (\theta,\tau)\in T_{\mathsf{G}}(\bar{\zeta})=T_{\mathsf{G}_1}(\bar{\zeta})\cup T_{\mathsf{G}_2}(\bar{\zeta})\};\\
			&D^*\mathcal{S}_{KKT}(\bar{\xi}|\bar{\mathbf{q}})(\mathbf{a})\supseteq \{\beta\in \Sym(n,\mathbb{R})\times\mathbb{R}^n\times\mathbb{R}\times \mathbb{R}: (\beta,-\mathbf{a})\in \hat{N}_{\mathsf{G}_1}(\bar{\zeta})\cap \hat{N}_{\mathsf{G}_2}(\bar{\zeta})\},
		\end{aligned}
	\end{equation}
	with $T_{\mathsf{G}_1}(\bar{\zeta})$, $T_{\mathsf{G}_2}(\bar{\zeta})$, $\hat{N}_{\mathsf{G}_1}(\bar{\zeta})$, $\hat{N}_{\mathsf{G}_2}(\bar{\zeta})$ computed in \eqref{eq:tang_norm_G1} and \eqref{eq:tang_norm_G2}.
\end{enumerate}
\end{theorem}
\begin{proof}
Statements $(a)$ and $(b)$ are proved in Lemma~\ref{lem:tang_norm_cone_of_Gp} and Lemma~\ref{lem:tang_norm_cone_of_Gd}, respectively. Statement $(c)$ follows from Lemma~\ref{lem:tang_norm_cone_of_Gpd}, Definition~\eqref{eq:def_of_gph_der} and Definition~\eqref{eq:def_of_coder}.
\end{proof}
\begin{remark}\label{rmk:strict_norm_cone_gap}
The inclusion $N_{\mathsf{G}}(\bar{\zeta})\supseteq \hat{N}_{\mathsf{G}}(\bar{\zeta})=\hat{N}_{\mathsf{G}_1}(\bar{\zeta})\cap \hat{N}_{\mathsf{G}_2}(\bar{\zeta})$ can be strict. In other words, there exists some $\bar{\zeta}\in \mathsf{G}_{pd}$ such that $\bar{\zeta}$ is not regular (in the Clarke sense) (cf.\ Definition~\ref{def:tangent_cone_normal_cone}). This is equivalent to $\hat{T}_{\mathsf{G}}(\bar{\zeta})=T_{\mathsf{G}}(\bar{\zeta})$, with $\hat{T}$ denoting the \emph{regular tangent cone} (cf.\ \cite[Definition~6.25 \& Corollary~6.29]{rockafellar2009variational}).\footnote{For \cite[Corollary~6.29]{rockafellar2009variational} to be applicable, $\mathsf{G}=\gph(\mathcal{S}_{KKT})$ must be shown to be locally closed. This is guaranteed by \eqref{eq:kkt_1} and Lemma~\ref{lem:locally_closed}.} A necessary condition for $\hat{T}_{\mathsf{G}}(\bar{\zeta})=T_{\mathsf{G}}(\bar{\zeta})$ is that $T_{\mathsf{G}}(\bar{\zeta})$ is convex (cf.\ \cite[Theorem~6.26]{rockafellar2009variational}). The following example shows that there exists $\bar{\zeta}$ such that $T_{\mathsf{G}}(\bar{\zeta})$ is \emph{not} convex, and hence $\bar{\zeta}$ is not regular with respect to $\mathsf{G}$.
\end{remark}
\begin{example}\label{eg:of_non_regular}
Let $\bar{\mathbf{A}}=\mathbf{I}_2$, $\bar{\mathbf{b}}=-(1,0)^\tp=-\bar{\mathbf{x}}$, $\bar{c}=\bar{\lambda}=0$, $\bar{R}=1$. Then one checks that $\bar{\zeta}:=(\bar{\mathbf{A}},\bar{\mathbf{b}},\bar{c},\bar{R};\bar{\mathbf{x}},\bar{\lambda})\in\mathsf{G}_{pd}$. By \eqref{eq:tang_norm_G1} and \eqref{eq:tang_norm_G2}, in this case $\mathbb{X}=\mathbb{R}^{2\times 2}\times \mathbb{R}^2\times \mathbb{R}\times\mathbb{R}\times \mathbb{R}^2\times \mathbb{R}$ and, for $\eta=(\mathbf{V},\mathbf{v},v,\nu;\mathbf{d},\mu)\in \mathbb{X}$ with $\mathbf{V}=\begin{pmatrix}
	v_{11}&v_{12}\\v_{21}&v_{22}
\end{pmatrix}$, $\mathbf{v}=(v_1,v_2)^\tp$, $\mathbf{d}=(d_1,d_2)^\tp$,
\begin{equation}\label{eq:tan_norm_specific}
	\begin{aligned}
		\eta\in T_{\mathsf{G}_1}(\bar{\zeta}) &\Longleftrightarrow d_1=\nu,\ \mu\geq 0,\ \begin{pmatrix}
			v_{11}+2\mu+d_1+v_1\\v_{21}+d_2+v_2
		\end{pmatrix}=\begin{pmatrix}
			0\\0
		\end{pmatrix};\\
		\eta\in T_{\mathsf{G}_2}(\bar{\zeta}) &\Longleftrightarrow \mu=0,\ d_1\leq \nu,\ \begin{pmatrix}
			v_{11}+d_1+v_1\\v_{21}+d_2+v_2
		\end{pmatrix}=\begin{pmatrix}
			0\\0
		\end{pmatrix}.
	\end{aligned}
\end{equation}
One then checks that
\begin{equation*}
	\begin{aligned}
		&\eta^1:=\Big(\mathbf{0}, 
		(-2,0)^{\tp}
		,0,0;\mathbf{0},1\Big)\in T_{\mathsf{G}_1}(\bar{\zeta})\subseteq T_{\mathsf{G}}(\bar{\zeta});\\
		&\eta^2:=\Big(\mathbf{0}, \mathbf{0},0,1;\mathbf{0},0\Big)\in T_{\mathsf{G}_2}(\bar{\zeta})\subseteq T_{\mathsf{G}}(\bar{\zeta}).
	\end{aligned}
\end{equation*}
However,
\[
\eta^0=(\mathbf{V}^0,\mathbf{v}^0,v^0,\nu^0;\mathbf{d}^0,\mu^0):=\frac{1}{2}(\eta^1+\eta^2)=\Big(\mathbf{0}, (
-1,0),0,\frac{1}{2};\mathbf{0},\frac{1}{2}\Big).
\]
By \eqref{eq:tan_norm_specific}, on the one hand $\eta^0\notin T_{\mathsf{G}_1}(\bar{\zeta})$, because $\nu^0=\frac{1}{2}\neq 0=d^0_1$; on the other hand, $\eta^0\notin T_{\mathsf{G}_2}(\bar{\zeta})$, because $\mu^0\neq 0$. Therefore $\eta^0\notin T_{\mathsf{G}}(\bar{\zeta})$. Hence $T_{\mathsf{G}}(\bar{\zeta})$ is not convex.
\end{example}

\section{Conclusion}
\numberwithin{equation}{section}
\setcounter{equation}{0}

In this paper, we analyzed the variational properties and geometry of the KKT mapping $\mathcal{S}_{KKT}$~\eqref{eq:kkt-mapping} and of the solution mapping $\mathcal{S}$~\eqref{eq:solution-mapping} for the QM-ball problem~\eqref{eq:ball-qp}.

On the one hand, we identified conditions under which no selection of $\mathcal{S}_{KKT}$ or $\mathcal{S}$ defined on a neighborhood of a given parameter can be continuous at that parameter (see Theorem~\ref{thm:non-existence_psd} and Proposition~\ref{prop:non_exist_for_nonpsd}); in particular, continuous local selections may fail to exist at such parameters. Moreover, by the pointwise equivalence between inner semicontinuity and continuous selections (Proposition~\ref{prop:point_sense_equivalence_1}), these conditions also yield the failure of inner semicontinuity of $\mathcal{S}_{KKT}$ and $\mathcal{S}$ at the same parameters (see Proposition~\ref{prop: the solution mapping is not inner continuous}). On the other hand, smooth local selections of $\mathcal{S}_{KKT}$ exist generically and on specific subsets (see Theorem~\ref{thm:Generic_local_section}, Corollary~\ref{cor:generalized_G}, and Proposition~\ref{prop:smooth_selection_on_specific_direction}); analogous results, covering both nonexistence and generic existence, are obtained for $\mathcal{S}_{ls}$ in Corollaries~\ref{cor:non_exist_for_nls} and~\ref{cor:generic_smooth_select_nls}. Moreover, Theorem~\ref{thm:gph_der_and_coder_of_kkt_map} provides explicit formulas for the graphical derivative and coderivative of $\mathcal{S}_{KKT}$. These results complement the existing local variational geometry and provide further tools for sensitivity and algorithmic analysis.

An interesting direction for future work would be extending the present analysis to the variational landscape of  the solution mapping---with a particular focus on the selections of optimal solutions---for other classes of optimization problems. These include quadratically constrained quadratic programs (QCQPs) with different constraint structures and optimization problems over commonly encountered manifolds, especially the sphere and the Stiefel manifold. One main purpose is to design new algorithms for parametric optimization and variable-separable problems, such as the tensor approximation problem (TAP) in \eqref{eq:tensor_app}, with different constraint sets. Another primary goal is to develop practical tools for concrete problems, particularly those that fail to satisfy strong regularity conditions and thus lie beyond the scope of existing tools \cite{rockafellar2009variational,Rockafellar2014implicitfunctionsandsolutionmapping,Shapiro2000perturbationanalysis}. We believe that such a careful analysis of the problem structure will offer new insights into optimization theory and algorithm design.

\subsection*{Acknowledgement}

This work is partially supported by the Natural Science Foundation of Hunan Province of China (Grant No. 2025JJ20006), the National Science Foundation of China (Grant No. 12571334), and the Innovation Research Foundation of National University of Defense Technology.

\bibliographystyle{abbrv}
\bibliography{ref}
\appendix 
\section{Tools from Variational Analysis and Variational Geometry}\label{app:variational_analy}
In this appendix, we recall some basic concepts and results in variational analysis and variational geometry. All results presented here can be found in \cite{rockafellar2009variational,clarke1990optimization,Shapiro2000perturbationanalysis,Rockafellar2014implicitfunctionsandsolutionmapping}. Interested readers are referred to \cite{Rockafellar2014implicitfunctionsandsolutionmapping,rockafellar2009variational} and the references therein for further reading.

For $\Omega\subseteq \mathbb{R}^N$, we use $\cl(\Omega)$ to denote the closure of $\Omega$.
For a set-valued mapping $\mathcal{F}:\Omega\rightrightarrows \mathbb{R}^M$ with $\Omega\subseteq \mathbb{R}^N$, the \emph{domain} $\dom(\mathcal{F})$ of $\mathcal{F}$ is defined by $\dom(\mathcal{F}):=\{\mathbf{x}\in \Omega: \mathcal{F}(\mathbf{x})\neq \emptyset\}$, and the \emph{range} $\rge(\mathcal{F})$ of $\mathcal{F}$ by $\rge(\mathcal{F}):=\{\mathbf{y}\in\mathbb{R}^M:\exists\, \mathbf{x}\in\Omega \text{ such that } \mathbf{y}\in\mathcal{F}(\mathbf{x})\}$. The \emph{graph} $\gph(\mathcal{F})$ of $\mathcal{F}$ is defined by $\gph(\mathcal{F}):=\{(\mathbf{x},\mathbf{y})\in\Omega\times \mathbb{R}^M:\mathbf{y}\in\mathcal{F}(\mathbf{x})\}$. The \emph{inverse} $\mathcal{F}^{-1}$ of $\mathcal{F}$ is defined by $\mathcal{F}^{-1}(\mathbf{y}):=\{\mathbf{x}\in\Omega: \mathbf{y}\in \mathcal{F}(\mathbf{x})\}$.
\begin{definition}\label{def: selection of a set-valued mapping}
Let $\mathcal{F}: \Omega\subseteq \mathbb{R}^{N}\rightrightarrows \mathbb{R}^M$ and $\Xi\subseteq \Omega$. A \emph{(local) selection} of $\mathcal{F}$ over $\Xi$ is a single-valued map $s: \Xi\to \mathbb{R}^M$ such that $s(\mathbf{x})\in \mathcal{F}(\mathbf{x})$ for every $\mathbf{x}\in \Xi$.
\end{definition}

\begin{definition}\label{defn: continuity of solution sets}
Let $\mathcal{F}: \Omega\subseteq \mathbb{R}^N\rightrightarrows \mathbb{R}^M$ be a set-valued mapping, $\Omega_0\subseteq\Omega$, and $\bar{\mathbf{x}}\in \Omega\cap\cl(\Omega_0)$. The mapping $\mathcal{F}$ is \emph{inner semicontinuous (isc)} at $\bar{\mathbf{x}}$ relative to $\Omega_0$ if for any $\bar{\mathbf{y}}\in \mathcal{F}(\bar{\mathbf{x}})$ and any $\mathbf{x}^{k}\in \Omega_0$ with $\lim_{k\to\infty}\mathbf{x}^k=\bar{\mathbf{x}}$, there exist $K>0$ and points $\mathbf{y}^k\in \mathcal{F}(\mathbf{x}^k)$ for $k>K$ such that $\lim_{k\to \infty} \mathbf{y}^k=\bar{\mathbf{y}}$.

Equivalently, $\mathcal{F}$ is isc at $\bar{\mathbf{x}}$ relative to $\Omega_0$ if for every $\mathbf{y}\in \mathcal{F}(\bar{\mathbf{x}})$ and every neighborhood $\mathcal{V}$ of $\mathbf{y}$, there exists a neighborhood $\mathcal{U}$ of $\bar{\mathbf{x}}$ relative to $\Omega_0$ such that $\Omega_0\cap \mathcal{U}\subseteq \mathcal{F}^{-1}(\mathcal{V})$.


If $\mathcal{F}$ is isc at every point of $\Omega_1\subseteq \cl(\Omega_0)\cap \Omega$ relative to $\Omega_0$, then $\mathcal{F}$ is said to be isc on $\Omega_1$ relative to $\Omega_0$.
\end{definition}
The attributive phrase ``relative to $\Omega_0$'' is often omitted whenever $\Omega_0=\Omega$ or it is clear from the context.
\begin{definition}\label{def:tangent_cone_normal_cone}
Let $\Omega\subseteq \mathbb{R}^N$ and $\mathbf{x}\in\cl(\Omega)$.
\begin{itemize}
\item[$(a)$] The \emph{tangent cone} $T_{\Omega}(\mathbf{x})$ at $\mathbf{x}$ is defined as
\begin{equation}\label{eq:def_tang_cone}
	\begin{aligned}
		T_{\Omega}(\mathbf{x}):&=\{\mathbf{d}\in\mathbb{R}^N: \exists\, \mathbf{d}_k\to \mathbf{d},\ t_k\downarrow 0 \text{ such that } \mathbf{x}+t_k\mathbf{d}_k\in\Omega\}\\
		&=\{\mathbf{d}\in\mathbb{R}^N:\exists\, t_k\downarrow 0,\ \mathbf{x}_k\in \Omega,\ \mathbf{x}_k\to \mathbf{x},\ \frac{\mathbf{x}_k-\mathbf{x}}{t_k}\to\mathbf{d}\}.
	\end{aligned}
\end{equation}
\item[$(b)$] The \emph{regular tangent cone} $\hat{T}_{\Omega}(\mathbf{x})$ is defined as
\begin{equation}\label{eq:def_reg_tan_cone}
	\hat{T}_{\Omega}(\mathbf{x}):=\{\mathbf{d}\in\mathbb{R}^N: \forall\, t_k\downarrow 0,\ \forall\, \{\bar{\mathbf{y}}_k\}\subseteq \Omega \text{ with } \bar{\mathbf{y}}_k\to \mathbf{x},\ \exists\, \{\mathbf{y}_k\}\subseteq \Omega \text{ with } \frac{\mathbf{y}_k-\bar{\mathbf{y}}_k}{t_k}\to\mathbf{d}\}.
\end{equation}
\item[$(c)$] The \emph{regular normal cone} $\hat{N}_{\Omega}(\mathbf{x})$ at $\mathbf{x}$ is defined as
\begin{equation}\label{eq:def_reg_norm_cone}
	\hat{N}_{\Omega}(\mathbf{x}):=\{\mathbf{v}\in\mathbb{R}^N:\inner{\mathbf{v},\mathbf{y}-\mathbf{x}}\leq \o(\norm{\mathbf{y}-\mathbf{x}}),\ \forall\, \mathbf{y}\in\Omega\},
\end{equation}
where $\o(\norm{\mathbf{y}-\mathbf{x}})$ denotes a quantity satisfying $\lim_{\mathbf{y}\to\mathbf{x}}\frac{\o(\norm{\mathbf{y}-\mathbf{x}})}{\norm{\mathbf{y}-\mathbf{x}}}=0$.
\item[$(d)$] The \emph{(limiting) normal cone} $N_{\Omega}(\mathbf{x})$ at $\mathbf{x}$ is defined as
\begin{equation}\label{eq:def_norm_cone}
	N_{\Omega}(\mathbf{x}):=\{\mathbf{v}\in\mathbb{R}^N: \exists\, \mathbf{v}^k\to \mathbf{v},\ \mathbf{x}^k\in\Omega,\ \mathbf{x}^k\to\mathbf{x},\ \mathbf{v}^k\in \hat{N}_{\Omega}(\mathbf{x}^k)\}.
\end{equation}
\end{itemize}
The point $\mathbf{x}$ is called \emph{regular} (in the Clarke sense) if $N_{\Omega}(\mathbf{x})=\hat{N}_{\Omega}(\mathbf{x})$.
\end{definition}
There is a simple relation between $T_{\Omega}(\mathbf{x})$ and $\hat{N}_{\Omega}(\mathbf{x})$, proved in \cite[Proposition~6.5, Section~6]{rockafellar2009variational}.
\begin{lemma}\label{lem:conjugation_relation_for_tan_and_norm}
For every $\Omega\subseteq\mathbb{R}^N$ and $\mathbf{x}\in\cl(\Omega)$,
\begin{equation}\label{eq:conj_of_tan_and_norm}
\mathbf{v}\in\hat{N}_{\Omega}(\mathbf{x}) \Longleftrightarrow \inner{\mathbf{v},\mathbf{d}}\leq 0,\ \forall\, \mathbf{d}\in T_{\Omega}(\mathbf{x}).
\end{equation}
\end{lemma}

The next proposition is taken from \cite[Theorem~6.14 \& Theorem~6.31, Chapter~6]{rockafellar2009variational}.
\begin{proposition}\label{prop:normal-cone-expression}
Let $\Omega\subseteq\mathbb{R}^N$ and $\Xi\subseteq\mathbb{R}^M$ be closed, and let $F:\mathbb{R}^N\to\mathbb{R}^M$, $F(\mathbf{x})=(f_1(\mathbf{x}),\dots,f_M(\mathbf{x}))^\tp$, be a $\mathcal{C}^1$ mapping. Set
\[
C = \{\mathbf{x}\in\Omega \mid F(\mathbf{x}) \in \Xi\}.
\]
Let $\bar{\mathbf{x}} \in C$. If the constraint qualification
\begin{equation}\label{eq:constraint-qualification}
\mathbf{y} \in N_\Xi(F(\bar{\mathbf{x}}))\ \text{ and}\quad
-\sum_{i=1}^M y_i \nabla f_i(\bar{\mathbf{x}}) \in N_\Omega(\bar{\mathbf{x}}) \implies \mathbf{y} = (0, \ldots, 0)^\tp
\end{equation}
holds, and $\Omega$ is regular at $\bar{\mathbf{x}}$ and $\Xi$ is regular at $F(\bar{\mathbf{x}})$, then $C$ is regular at $\bar{\mathbf{x}}$,
\[
N_C(\bar{\mathbf{x}}) = \left\{ \sum_{i=1}^M y_i \nabla f_i(\bar{\mathbf{x}}) + \mathbf{z} \;\middle|\; \mathbf{y} \in N_\Xi(F(\bar{\mathbf{x}})), \; \mathbf{z} \in N_\Omega(\bar{\mathbf{x}}) \right\},
\]
and
\[
T_C(\bar{\mathbf{x}}) = \left\{ \mathbf{w}\in T_\Omega(\bar{\mathbf{x}}) \;\middle|\; dF(\bar{\mathbf{x}})[\mathbf{w}]\in T_\Xi(F(\bar{\mathbf{x}})) \right\}.
\]
\end{proposition}
\begin{remark}\label{rmk:closed_v.s_local_closed}
Here the closedness of $\Omega$ and $\Xi$ need not be \emph{global}; it can be replaced by \emph{local closedness}: for the target point $\bar{\mathbf{x}}$ and $F(\bar{\mathbf{x}})$, there exist a closed neighborhood $\mathcal{K}_1$ of $\bar{\mathbf{x}}$ in $\mathbb{R}^N$ and a closed neighborhood $\mathcal{K}_2$ of $F(\bar{\mathbf{x}})$ in $\mathbb{R}^M$ such that $\mathcal{K}_1\cap\Omega$ and $\mathcal{K}_2\cap\Xi$ are closed. This is because all kinds of tangent and normal cones are \emph{local} quantities.
\end{remark}
Common examples of locally closed sets that are not closed are the subsets defined by finitely many inequalities and equalities of continuous mappings in $\mathbb{R}^n$, as the following lemma shows; its proof follows easily from \cite[Proposition~5, Section~3, Chapter~1]{bourbaki1974generaltop}.
\begin{lemma}\label{lem:locally_closed}
A constraint set of the form
\[
C=\{\mathbf{x}\in\mathbb{R}^n: f_{i}(\mathbf{x})< 0,\ i=1,\dots,s;\ g_{j}(\mathbf{x})\leq 0,\ j=1,\dots, r;\ h_{k}(\mathbf{x})=0,\ k=1,\dots,q\},
\]
where $f_i,g_j,h_k$ are continuous functions on $\mathbb{R}^n$, is locally closed.
\end{lemma}

\begin{definition}\label{def:gph_der_and_coder}
Let $\mathcal{F}:\Omega\subseteq \mathbb{R}^N\rightrightarrows \mathbb{R}^M$ be a set-valued mapping and $\mathbf{x}\in\dom(\mathcal{F})$.
\begin{itemize}
\item[$(a)$] The \emph{graphical derivative} of $\mathcal{F}$ at $\mathbf{x}$ for any $\mathbf{u}\in \mathcal{F}(\mathbf{x})$ is the set-valued mapping $D\mathcal{F}(\mathbf{x}|\mathbf{u}):\mathbb{R}^N\rightrightarrows\mathbb{R}^M$ defined by
\begin{equation}\label{eq:def_of_gph_der}
	\mathbf{w}\in D\mathcal{F}(\mathbf{x}|\mathbf{u})(\mathbf{z}) \Longleftrightarrow (\mathbf{z},\mathbf{w})\in T_{\gph(\mathcal{F})}(\mathbf{x},\mathbf{u}).
\end{equation}
\item[$(b)$] The \emph{coderivative} of $\mathcal{F}$ at $\mathbf{x}$ for any $\mathbf{u}\in \mathcal{F}(\mathbf{x})$ is the set-valued mapping $D^*\mathcal{F}(\mathbf{x}|\mathbf{u}):\mathbb{R}^M\rightrightarrows\mathbb{R}^N$ defined by
\begin{equation}\label{eq:def_of_coder}
	\mathbf{y}\in D^*\mathcal{F}(\mathbf{x}|\mathbf{u})(\mathbf{v}) \Longleftrightarrow (\mathbf{y},-\mathbf{v})\in N_{\gph(\mathcal{F})}(\mathbf{x},\mathbf{u}).
\end{equation}
\end{itemize}
\end{definition}

\section{Proofs of Results in Section~\ref{sec:basiclsp}}\label{app:proof_1}
\subsection{Proof of Lemma~\ref{lem:compact_multplier}}\label{app:proof_of_compact_multiplier}
\begin{proof}
When $s=0$, by the convention $\mu_0=0$ the interval $[0,-\frac{\mu_s}{2}]$ reduces to $\{0\}$, so the first assertion holds trivially. The second assertion is proved at the end of the proof for every $s\geq 0$ (the case $s=0$ included). In what follows, unless stated otherwise, we suppose that $s\geq 1$.

Using the notation in \textbf{ballQP}, by the definition of the Moore--Penrose pseudoinverse (cf.~\cite[Chapter~1]{wei18generalizeinverse}) and direct calculation, we obtain, for $\lambda\geq 0$,\footnote{Here we adopt the convention that $\sum_{i\in\emptyset}a_i=0$.}
\begin{equation}\label{eq:explicit_formu_for_index}
\mathcal{I}(\lambda;\xi)
=\begin{cases}
	\sum_{i=1}^{r}\frac{c^2_i}{\lambda_i^2}+\sum_{i=1}^s\frac{q_i}{\mu_i^2}-R^2,& \lambda=0;\\
	\sum_{i=1}^{r}\frac{c^2_i}{(\lambda_i-\mu_j)^2}+\sum_{i=n_{s}+1}^n\frac{c^2_i}{\mu_j^2}+\sum_{i\neq j,1\leq i\leq s}\frac{q_i}{(\mu_i-\mu_j)^2}-R^2,&\lambda=-\frac{\mu_j}{2};\\
	\sum_{i=1}^{r}\frac{c^2_i}{(\lambda_i+2\lambda)^2}+\sum_{i=n_s+1}^n\frac{c^2_i}{4\lambda^2}+\sum_{1\leq i\leq s}\frac{q_i}{(\mu_i+2\lambda)^2}-R^2, &\text{otherwise},
\end{cases}
\end{equation}
where $j$ ranges from $1$ to $s$ in the second case. Thus, by the assumed ordering of the $\mu_i$, $\mathcal{I}(\cdot;\xi)$ is smooth on $(0,-\frac{\mu_1}{2})$, $(-\frac{\mu_s}{2},+\infty)$ and $(-\frac{\mu_{j-1}}{2},-\frac{\mu_{j}}{2})$ for $j=2,\dots,s$, respectively. A direct calculation yields, for $\lambda> 0$ with $\lambda\notin \{-\frac{\mu_1}{2},\dots,-\frac{\mu_s}{2}\}$,
\begin{equation}\label{eq:part_of_indic}
\begin{aligned}
	\frac{\partial \mathcal{I}(\lambda;\xi)}{\partial \lambda}&=-\sum_{i=1}^r \frac{4c_i^2}{(\lambda_i+2\lambda)^3}-\sum_{i=n_{s}+1}^{n}\frac{c_i^2}{2\lambda^3}-\sum_{i=1}^s \frac{4q_i}{(\mu_i+2\lambda)^3},\\
	\frac{\partial^2 \mathcal{I}(\lambda;\xi)}{\partial \lambda^2}&=\sum_{i=1}^r \frac{24c_i^2}{(\lambda_i+2\lambda)^4}+\sum_{i=n_{s}+1}^{n}\frac{3c_i^2}{2\lambda^4}+\sum_{i=1}^s \frac{24q_i}{(\mu_i+2\lambda)^4}\geq 0.
\end{aligned}
\end{equation}
Hence, on each of the open intervals $\left(0,-\frac{\mu_1}{2}\right)$, $\left(-\frac{\mu_s}{2},+\infty\right)$ and $\left(-\frac{\mu_{j-1}}{2},-\frac{\mu_j}{2}\right)$ for $j=2,\dots,s$, the function $\mathcal{I}(\cdot;\xi)$ is convex.

For convenience, we adopt the convention $q_0:=q_{s+1}$. For each $j=1,\dots,s$, let
\[
\mathbb{M}_j(\xi):=\argmin_{-\frac{\mu_{j-1}}{2}\leq \lambda\leq -\frac{\mu_{j}}{2}}\mathcal{I}(\lambda;\xi),\quad \Delta_{j}(\xi):=\inf_{\lambda\in[-\frac{\mu_{j-1}}{2}, -\frac{\mu_{j}}{2}]}\mathcal{I}(\lambda;\xi).
\]
\begin{itemize}
\item If $q_j\neq 0$ and $q_{j-1}\neq 0$, then $\lim_{\lambda\to (-\frac{\mu_j}{2})^-}\mathcal{I}(\lambda;\xi)=\lim_{\lambda\to (-\frac{\mu_{j-1}}{2})^+}\mathcal{I}(\lambda;\xi)=+\infty$, so by elementary convex analysis (cf.~\cite{rockafellar-1970a}) $\widetilde{\mathbb{M}}_j(\xi):=\argmin_{-\frac{\mu_{j-1}}{2}< \lambda< -\frac{\mu_{j}}{2}}\mathcal{I}(\lambda;\xi)$ is a nonempty compact convex set.
Thus $\widetilde{\Delta}_{j}(\xi):=\inf_{\lambda\in(-\frac{\mu_{j-1}}{2}, -\frac{\mu_{j}}{2})}\mathcal{I}(\lambda;\xi)\in\mathbb{R}$ is attained. Since $\Delta_j(\xi)=\min\{\widetilde{\Delta}_{j}(\xi),\mathcal{I}(-\frac{\mu_j}{2};\xi),\mathcal{I}(-\frac{\mu_{j-1}}{2};\xi)\}$, we conclude that $\mathbb{M}_j(\xi)\neq \emptyset$.
\item If $q_j=0$ and $q_{j-1}\neq 0$, then $\lim_{\lambda\to (-\frac{\mu_j}{2})^{-}}\mathcal{I}(\lambda;\xi)=\mathcal{I}(-\frac{\mu_j}{2};\xi)$ and $\lim_{\lambda\to (-\frac{\mu_{j-1}}{2})^{+}}\mathcal{I}(\lambda;\xi)=+\infty$,
so $\mathcal{I}(\cdot;\xi)$ is continuous and convex on $(-\frac{\mu_{j-1}}{2}, -\frac{\mu_{j}}{2}]$. Since $\mathcal{I}(\cdot;\xi)$ is convex on $(-\frac{\mu_{j-1}}{2}, -\frac{\mu_{j}}{2})$, elementary convex analysis (cf.~\cite{rockafellar-1970a}) shows that $\widetilde{\mathbb{M}}_j(\xi):=\argmin_{-\frac{\mu_{j-1}}{2}< \lambda\leq  -\frac{\mu_{j}}{2}}\mathcal{I}(\lambda;\xi)$ is a nonempty compact convex set. Hence $\widetilde{\Delta}_{j}(\xi):=\inf_{\lambda\in(-\frac{\mu_{j-1}}{2}, -\frac{\mu_{j}}{2}]}\mathcal{I}(\lambda;\xi)\in\mathbb{R}$ is attained. Note that $\Delta_{j}(\xi)=\min\{\widetilde{\Delta}_j(\xi),\mathcal{I}(-\frac{\mu_{j-1}}{2};\xi)\}$, so $\mathbb{M}_j(\xi)$ is nonempty.

\item If $q_j\neq 0$ and $q_{j-1}=0$, then, similarly to the preceding case, $\mathbb{M}_j(\xi)$ is nonempty.
\item If $q_j=q_{j-1}=0$, then $\lim_{\lambda\to (-\frac{\mu_j}{2})^{-}}\mathcal{I}(\lambda;\xi)=\mathcal{I}(-\frac{\mu_j}{2};\xi)$ and $\lim_{\lambda\to (-\frac{\mu_{j-1}}{2})^+}\mathcal{I}(\lambda;\xi)=\mathcal{I}(-\frac{\mu_{j-1}}{2};\xi)$. Therefore $\mathcal{I}(\cdot;\xi)$ is continuous on $[-\frac{\mu_{j-1}}{2},-\frac{\mu_{j}}{2}]$, and thus $\mathbb{M}_j(\xi)$ is nonempty by elementary calculus.
\end{itemize}

Hence, for each $j\in\{1,2,\dots,s\}$, $\mathbb{M}_j(\xi)$ is a nonempty compact set. Therefore, by definition, $\Delta(\xi)=\min_{1\leq j\leq s}\{\Delta_{j}(\xi)\}\in \mathbb{R}$ is attained and $\mathbb{M}(\xi)=\bigcup_{j=1}^s\mathbb{M}_j(\xi)$ is nonempty.

Finally, we prove the second assertion. The same direct calculation as above, with the sums over the negative blocks empty when $s=0$, shows that \eqref{eq:part_of_indic} holds for every $s\geq 0$ and every $\lambda>0$ with $\lambda\notin\{-\frac{\mu_1}{2},\dots,-\frac{\mu_s}{2}\}$. Hence, for every $\lambda>-\frac{\mu_s}{2}$ (where $-\frac{\mu_s}{2}=0$ when $s=0$), we have $\frac{\partial \mathcal{I}(\lambda;\xi)}{\partial \lambda}\leq 0$, so $\mathcal{I}(\cdot;\xi)$ is decreasing on $(-\frac{\mu_s}{2},+\infty)$; note that the derivatives are strictly negative when $\mathbf{b}\neq\mathbf{0}$, and that $\mathcal{I}(\cdot;\xi)\equiv -R^2$ when $\mathbf{b}=\mathbf{0}$. Moreover, $\mathcal{I}(\cdot;\xi)$ is continuous on $(-\frac{\mu_s}{2},+\infty)$ and $\lim_{\lambda\to+\infty}\mathcal{I}(\lambda;\xi)=-R^2<0$.

Set $L:=\lim_{\lambda\to(-\frac{\mu_s}{2})^+}\mathcal{I}(\lambda;\xi)$. If $L>0$ or $L=+\infty$, then necessarily $\mathbf{b}\neq\mathbf{0}$ (since $L=-R^2$ when $\mathbf{b}=\mathbf{0}$), so $\mathcal{I}(\cdot;\xi)$ is continuous and strictly decreasing on $(-\frac{\mu_s}{2},+\infty)$ and tends to $-R^2<0$ as $\lambda\to+\infty$; hence it has a zero, which is unique by strict monotonicity. Conversely, if $\mathcal{I}(\cdot;\xi)$ has a zero $z$, then again $\mathbf{b}\neq\mathbf{0}$ and strict monotonicity gives $\mathcal{I}(\lambda;\xi)>\mathcal{I}(z;\xi)=0$ for $\lambda\in(-\frac{\mu_s}{2},z)$, which implies $L>0$ or $L=+\infty$. This proves the second assertion and completes the proof.\qed
\end{proof}
\subsection{Proof of Proposition~\ref{prop:KKT systems}}\label{app:proof_of_kkt}
\begin{proof}
Let $L_{\xi}(\mathbf{x},\lambda)$ be the Lagrangian function for \eqref{eq:ball-qp}, with $\lambda$ the Lagrange multiplier. Then $L_{\xi}$ admits the following expression:
\begin{equation}\label{eq:languagian}
L_{\xi}(\mathbf{x},\lambda)=\frac{1}{2}\mathbf{x}^\tp\mathbf{Ax}+\mathbf{b}^\tp\mathbf{x}+c+\lambda(\norm{\mathbf{x}}^2-R^2),
\end{equation}
and hence $\frac{\partial L_{\xi}}{\partial \mathbf{x}}(\mathbf{x},\lambda)=(\mathbf{A}+2\lambda\mathbf{I}_n)\mathbf{x}+\mathbf{b}$.
By the definition of the KKT system, the KKT mapping~\eqref{eq:kkt-mapping} takes the form~\eqref{eq:kkt_1}. Moreover, for any $R>0$, $\mathcal{B}(R)$ is compact and convex, and the constraint $\mathbf{x}^\tp\mathbf{x}\leq R^2$ satisfies LICQ at every $\mathbf{x}\in\mathcal{B}(R)$; hence the projection of $\mathcal{S}_{KKT}(\xi)$ onto the $\mathbf{x}$-variable contains $\mathcal{S}(\xi)$, which is nonempty, for every $\xi\in\mathbb{U}$ (cf.\ \cite[Theorem~12.1]{wright2006}).

The case $\mathbf{A}=\mathbf{0}$, given by \eqref{eq:sol_for_zero}, is easy to verify, so we focus on the case $\mathbf{A}\neq \mathbf{0}$.

By the properties of the Moore--Penrose pseudoinverse (cf.~\cite[Chapter~1]{wei18generalizeinverse}), whenever the first equation $(\mathbf{A}+2\lambda\mathbf{I}_n)\mathbf{x}+\mathbf{b}=\mathbf{0}$ in \eqref{eq:kkt_1} is consistent, its solution set is
\begin{equation}\label{eq:stat_con}
\mathbf{x}\in \mathbb{A}(\lambda;\xi):= \mathbf{x}_0(\lambda)+\ker(\mathbf{A}+2\lambda \mathbf{I}_n),
\end{equation}
where $\mathbf{x}_0(\lambda)$, defined in \eqref{eq:sol_w.r.t._multiplier}, has the smallest norm in $\mathbb{A}(\lambda;\xi)$. When the equation is inconsistent, $\mathbf{x}_0(\lambda)$ is the minimum-norm least-squares solution, and \eqref{eq:stat_con} gives the set of all least-squares solutions. Therefore, in the consistent case, it follows from \eqref{eq:kkt_1} that
\begin{equation}\label{eq:insect_of_ball_and_hyper}
\mathcal{S}_{KKT}(\xi)\cap (\mathbb{R}^n\times \{0\})=\mathbb{A}(0;\xi)\cap \mathcal{B}(R)=\mathbb{D}(\xi).
\end{equation}
Furthermore, it is easily seen that
\begin{equation}\label{eq:consistent}
\mathbf{Ax}=\mathbf{b} \text{ is consistent } \Longleftrightarrow  \mathbf{c}_3=\mathbf{0} \text{ or } \mathbf{c}_3=\emptyset.
\end{equation}
In addition, it follows from the eigenvalue decomposition of $\mathbf{A}$ in \textbf{ballQP} that
\begin{equation}\label{eq:sing_sol_for_linear_sys}
\mathsf{L}(\lambda):=\{\mathbf{x}\in\mathbb{R}^n:  (\mathbf{A}+2\lambda \mathbf{I}_n)\mathbf{x}=\mathbf{b}\}=\{\mathbf{x}_0(\lambda)\}\neq \emptyset,\quad \forall \lambda\geq 0,\ \lambda\neq -\tfrac{\mu_i}{2},\ i=0,\dots,s.
\end{equation}

We divide the discussion into two cases.
\begin{enumerate}
\item \emph{The case $s=0$.} Then $\mathbf{A}$ is positive semidefinite and $\mathbf{c}_2=\emptyset$. By the calculation in the proof of Lemma~\ref{lem:compact_multplier}, for $\lambda\geq 0$,
\begin{equation}\label{eq:explicit_form_for_index_1}
	\mathcal{I}(\lambda;\xi)=\begin{cases}
		\sum_{i=1}^r\frac{c_i^2}{\lambda_i^2}-R^2,&\lambda=0;\\
		\sum_{i=1}^r\frac{c_i^2}{(\lambda_i+2\lambda)^2}+\sum_{i=r+1}^n\frac{c_i^2}{4\lambda^2}-R^2,&\lambda>0,
	\end{cases}
\end{equation}
and, by definition, $\Delta(\xi)=\mathcal{I}(0;\xi)$. Note that $\mathcal{I}(\cdot;\xi)$ is continuous on $(0,+\infty)$. In addition, since $\mathbf{A}$ is positive semidefinite, the first equation in \eqref{eq:kkt_1} is always consistent for $\lambda>0$, and hence $\mathbb{A}(\lambda;\xi)=\{\mathbf{x}_0(\lambda)\}$.

\begin{itemize}
	\item If $\Delta(\xi)>0$, then, since $\mathbf{x}_0(\lambda)$ has the smallest norm in $\mathbb{A}(\lambda;\xi)$, it follows from the definition of $\Delta(\xi)$ that $\mathbb{D}(\xi)=\emptyset$. Thus, by \eqref{eq:insect_of_ball_and_hyper}, every solution of \eqref{eq:kkt_1} has the form $(\mathbf{x},\lambda)$ with $\lambda>0$ and $\norm{\mathbf{x}}=R$. A direct calculation further gives
	\[
	\lim_{\lambda\to 0^+}\mathcal{I}(\lambda;\xi)=\begin{cases}
		\Delta(\xi)>0,&\mathbf{c}_3=\mathbf{0}\text{ or }\mathbf{c}_3=\emptyset;\\
		+\infty,&\mathbf{c}_3\neq \mathbf{0}.
	\end{cases}
	\]
	Thus, by Lemma~\ref{lem:compact_multplier}, $\mathcal{I}(\cdot;\xi)$ has a unique zero $\lambda_0$ on $(0,+\infty)$, so \eqref{eq:sol_for_psd} holds when $\Delta(\xi)>0$.
	
	\item If $\Delta(\xi)\leq 0$, we distinguish two subcases.
	\begin{itemize}
		\item If $\mathbf{c}_3=\mathbf{0}$ or $\mathbf{c}_3=\emptyset$, then $\lim_{\lambda\to 0^+}\mathcal{I}(\lambda;\xi)=\mathcal{I}(0;\xi)=\Delta(\xi)\leq 0$. If $\mathbf{b}=\mathbf{0}$, then $\mathcal{I}(\cdot;\xi)\equiv -R^2$ on $(0,+\infty)$ and hence has no zero. If $\mathbf{b}\neq \mathbf{0}$, then $\mathbf{c}_1\neq \mathbf{0}$, so $\mathcal{I}(\cdot;\xi)$ is strictly decreasing on $(0,+\infty)$ and therefore has no zero there. Since $\mathbf{c}_3=\mathbf{0}$ or $\mathbf{c}_3=\emptyset$, the decomposition in \textbf{ballQP} shows that the equation $\mathbf{Ax}+\mathbf{b}=\mathbf{0}$ is consistent. Therefore $\mathcal{S}_{KKT}(\xi)=\mathbb{D}(\xi)\times \{0\}$.
		\item If $\mathbf{c}_3\neq \mathbf{0}$ (in particular, $\mathbf{c}_3\neq \emptyset$), then $\lim_{\lambda\to 0^+}\mathcal{I}(\lambda;\xi)=+\infty$. By Lemma~\ref{lem:compact_multplier}, $\mathcal{I}(\cdot;\xi)$ has a unique zero $\lambda_0$ on $(0,+\infty)$. Since $\mathbf{A}$ is positive semidefinite, $\mathbb{A}(\lambda_0;\xi)=\{\mathbf{x}_0(\lambda_0)\}$. Besides, by the decomposition in \textbf{ballQP}, the linear equation $\mathbf{Ax}+\mathbf{b}=\mathbf{0}$ is inconsistent. Thus \eqref{eq:sol_for_psd} holds when $\Delta(\xi)\leq 0$ and $\mathbf{c}_3\neq \mathbf{0}$.
	\end{itemize}
\end{itemize}

\item \emph{The case $s>0$.} Then the situation is considerably more involved, because the problem is no longer convex and $\mathcal{I}(\lambda;\xi)$ defined in~\eqref{eq:fnc_ind} takes the more complicated form~\eqref{eq:explicit_formu_for_index}. We do not investigate $\mathcal{S}_{KKT}$ in full and only prove the last statement of the proposition.

By a direct calculation via \eqref{eq:explicit_formu_for_index}, we obtain
\[
\lim_{\lambda\to (-\frac{\mu_s}{2})^+}\mathcal{I}(\lambda;\xi)=\begin{cases}
	\mathcal{I}(-\frac{\mu_s}{2};\xi),&q_s=0,\\
	+\infty,&q_s\neq 0.
\end{cases}
\]
Hence \eqref{eq:special_sol} follows from Lemma~\ref{lem:compact_multplier}, \eqref{eq:kkt_1}, and \eqref{eq:sing_sol_for_linear_sys}.\qed
\end{enumerate}
\end{proof}
\section{Proofs of Some Results in Section~\ref{sec:generic}}\label{app:proof_2}

\numberwithin{equation}{section}
\setcounter{equation}{0}

\subsection{Proof of Lemma~\ref{lem:top_of_G_H}}\label{app:proof_of_GH}
\begin{proof}
To see that $\mathcal{H}\neq\emptyset$, for any $n\geq1$ set
\[
\mathbf{A}:=e^{-1}\mathbf{I}_n,\qquad \mathbf{b}:=5\sqrt2\,e^{-1}\sin(1)\,\mathbf{e}_1,\qquad c:=1,\qquad R:=\sqrt{100+25\cos(1)}.
\]
Then $\mathbf{A}\in\Sym_{++}(n,\mathbb{R})$, $R>0$, and
$
\Delta(\xi)=\norm{\mathbf{A}^{-1}\mathbf{b}}^2-R^2=50\sin^2(1)-100-25\cos(1)\leq 50-100+25=-25<0,$
so $\xi=(\mathbf{A},\mathbf{b},c,R)\in\mathcal{H}$. The nonemptiness of $\mathcal{G}$ follows from~\eqref{eq:indicator}, which gives $(\mathbf{I}_n,(2,0,\dots,0)^\tp,1,1)\in \mathcal{G}$.  It remains to show that $\mathcal{G}$ and $\mathcal{H}$ are open.

For any $\bar{\xi}=(\bar{\mathbf{A}},\bar{\mathbf{b}},\bar{c},\bar{R})\in \mathcal{G}$, since $\Sym_{++}(n,\mathbb{R})$ is open in $\Sym(n,\mathbb{R})$ (cf.~\cite{bhatia2009positive}), there exists an open neighborhood $\mathcal{N}$ of $\bar{\mathbf{A}}$ such that $\mathcal{N}\subseteq \Sym_{++}(n,\mathbb{R})$. Since $\mathbf{A}\in\Sym_{++}(n,\mathbb{R})$ implies $s=0$, the convention $\mu_0=0$ and \eqref{eq:indicator} give, on $\mathcal{N}\times \mathbb{R}^n\times\mathbb{R}\times \mathbb{R}_{++}$,
\[
\Delta(\xi)=\mathcal{I}(0;\xi)=\norm{\mathbf{A}^\dag\mathbf{b}}^2-R^2=\norm{\mathbf{A}^{-1}\mathbf{b}}^2-R^2.
\]
Since the map $\mathbf{A}\mapsto \mathbf{A}^{-1}$ is smooth on $\Sym_{++}(n,\mathbb{R})$ (cf.~\cite{horn2012matrix}), $\Delta$ is smooth, and hence continuous, on $\mathcal{N}\times \mathbb{R}^n\times\mathbb{R}\times \mathbb{R}_{++}$. As $\Delta(\bar{\xi})>0$, there exists a neighborhood $\mathcal{W}$ of $\bar{\xi}$ relative to $\mathcal{N}\times \mathbb{R}^n\times\mathbb{R}\times \mathbb{R}_{++}$ such that $\Delta|_{\mathcal{W}}>0$. Because $\mathcal{N}\times \mathbb{R}^n\times\mathbb{R}\times \mathbb{R}_{++}$ is open in $\mathbb{U}$, this $\mathcal{W}$ is also a neighborhood of $\bar{\xi}$ relative to $\mathbb{U}$; moreover, $\mathcal{W}\subseteq \mathcal{N}\times \mathbb{R}^n\times\mathbb{R}\times \mathbb{R}_{++}$ implies $\mathcal{W}\subseteq \mathcal{G}$. Hence $\mathcal{G}$ is open.

The case of $\mathcal{H}$ is analogous, merely replacing the condition $\Delta>0$ by $\Delta<0$.\qed
\end{proof}
\subsection{Proof of Lemma~\ref{lem:top_of_J}}\label{app:proof_of_J}
\begin{proof}
By the definition of $q_s$ in \textbf{ballQP}, one checks that
\[
(\diag(-1,0,1,2,\dots,n-2),(1,0,\dots,0)^\tp, 1,1)\in \mathcal{J},
\]
so $\mathcal{J}\neq \emptyset$. It remains to show that $\mathcal{J}$ is open. Since $\mathbb{U}$ is open in $\tilde{\mathbb{U}}$, it suffices to find, for an arbitrary $\bar{\xi}=(\bar{\mathbf{A}},\bar{\mathbf{b}},\bar{c},\bar{R})\in\mathcal{J}$, an open neighborhood $\mathcal{W}$ of $\bar{\xi}$ relative to $\mathbb{U}$ such that $\mathcal{W}\subseteq \mathcal{J}$.

Since $\Sym_{+}(n,\mathbb{R})$ is closed in $\Sym(n,\mathbb{R})$ (cf.~\cite[Chapter~7]{horn2012matrix}), the set $\mathsf{N}:=\{\mathbf{A}\in\Sym(n,\mathbb{R}):\mathbf{A}\not\in \Sym_{+}(n,\mathbb{R})\}$ is open in $\Sym(n,\mathbb{R})$. Hence there exists an open neighborhood $\mathcal{U}_1$ of $\bar{\mathbf{A}}$ relative to $\Sym(n,\mathbb{R})$ such that $\mathcal{U}_1\subseteq \mathsf{N}$.

On the other hand, $\bar{\mathbf{A}}$ has distinct eigenvalues if and only if its discriminant $\Dis(\bar{\mathbf{A}})$ is nonzero, where $\Dis(\bar{\mathbf{A}})$ is a nonzero polynomial in the entries of $\bar{\mathbf{A}}$ (cf.~\cite[Chapter~1]{gelfand94dis}). Therefore, by the continuity of polynomials, there exists an open neighborhood $\mathcal{U}_2$ of $\bar{\mathbf{A}}$ relative to $\Sym(n,\mathbb{R})$ such that every $\mathbf{A}\in\mathcal{U}_2$ has distinct eigenvalues.

Since $\bar{\xi}\in\mathcal{J}$, the matrix $\bar{\mathbf{A}}$ is not positive semidefinite, so its smallest eigenvalue is negative and, because the eigenvalues are distinct, simple. By the perturbation theory of simple eigenvalues (cf.~\cite[Chapter~2]{Kato80}), there exist an open neighborhood $\mathcal{U}_3\subseteq \mathcal{U}_2$ of $\bar{\mathbf{A}}$ relative to $\Sym(n,\mathbb{R})$ and smooth maps $\mathbf{v}:\mathcal{U}_3\to\mathbb{S}^{n-1}$ and $\mu:\mathcal{U}_3\to\mathbb{R}$ such that, for every $\mathbf{A}\in\mathcal{U}_3$, $\mu(\mathbf{A})$ is the smallest eigenvalue of $\mathbf{A}$ and $\mathbf{v}(\mathbf{A})$ is a corresponding unit eigenvector. By continuity, we may assume that $\mu(\mathbf{A})<0$ for all $\mathbf{A}\in\mathcal{U}_3$, so that $\mu(\mathbf{A})$ is the eigenvalue denoted by $\mu_s$ in \textbf{ballQP}. By Remark~\ref{rmk:expression_of_J}, for every $(\mathbf{A},\mathbf{b},c,R)\in\mathcal{U}_3\times \mathbb{R}^n\times\mathbb{R}\times \mathbb{R}_{++}$,
\[
q_s(\mathbf{A},\mathbf{b},c,R)=(\mathbf{v}(\mathbf{A})^\tp\mathbf{b})^2,
\]
which is smooth on $\mathcal{W}_1:=(\mathcal{U}_1\cap\mathcal{U}_3)\times \mathbb{R}^n\times\mathbb{R}\times \mathbb{R}_{++}$. Define $\mathcal{W}:=\{\xi\in\mathcal{W}_1:q_s(\xi)\neq 0\}$; then $\mathcal{W}$ is open relative to $\mathcal{W}_1$, hence relative to $\mathbb{U}$. Moreover, $\bar{\xi}\in\mathcal{W}$ because $q_s(\bar{\xi})>0$, and $\mathcal{W}\subseteq\mathcal{J}$ because every $\xi=(\mathbf{A},\mathbf{b},c,R)\in\mathcal{W}$ satisfies $\mathbf{A}\notin\Sym_{+}(n,\mathbb{R})$, $\mathbf{A}$ has distinct eigenvalues, $q_s(\xi)>0$, and $R>0$. This completes the proof.\qed
\end{proof}
\subsection{Proof of Lemma~\ref{lemma:topology_of_G0}}\label{app:proof_of_G0}
\begin{proof}
For $m\geq n$, take $\mathbf{B}=(\mathbf{I}_n,\mathbf{0})\in\mathbb{R}^{m\times n}$ and $\mathbf{r}=(2,0,\dots,0)^\tp\in\mathbb{R}^m$; then, by~\eqref{eq:indicator} and \eqref{eq:transition_map}, $(\mathbf{B},\mathbf{r},1)\in \mathcal{G}_0$ (the case $m<n$ is analogous, using $\mathbf{B}=(\mathbf{I}_m,\mathbf{0})$ and $\mathbf{r}\in\mathbb{R}^m$). It remains to show that $\mathcal{G}_0$ is open in $\mathbb{V}$.

For any $(\tilde{\mathbf{B}},\tilde{\mathbf{r}},\tilde{R})\in\mathcal{G}_0$ with $r:=\rank(\tilde{\mathbf{B}})$ (note $r\geq 1$, since $\tilde{\mathbf{B}}=\mathbf{0}$ gives $\Delta(\mathscr{T}(\tilde{\mathbf{B}},\tilde{\mathbf{r}},\tilde{R}))=-R^2<0$), by the perturbation theory of linear operators on a finite-dimensional vector space (cf.~\cite[Section~5, Chapter~2]{Kato80}), there exists a neighborhood $\mathcal{W}_{\tilde{\mathbf{B}}}$ of $\tilde{\mathbf{B}}$ in $\mathbb{R}^{m\times n}$ such that, for every $\mathbf{B}\in \mathcal{W}_{\tilde{\mathbf{B}}}$, a block singular value decomposition
\[
\mathbf{B}=\mathbf{P}(\mathbf{B})\,\mathrm{diag}\bigl(\boldsymbol{\Sigma}_1(\mathbf{B}),\boldsymbol{\Sigma}_2(\mathbf{B})\bigr)\,\mathbf{Q}(\mathbf{B})^\tp
\]
holds, where $\mathbf{P}:\mathcal{W}_{\tilde{\mathbf{B}}}\to \O(m)$, $\mathbf{Q}:\mathcal{W}_{\tilde{\mathbf{B}}}\to \O(n)$, $\boldsymbol{\Sigma}_1:\mathcal{W}_{\tilde{\mathbf{B}}}\to \GL(r)$, and $\boldsymbol{\Sigma}_2:\mathcal{W}_{\tilde{\mathbf{B}}}\to \mathbb{R}^{(m-r)\times (n-r)}$ are continuous, and $\boldsymbol{\Sigma}_2(\tilde{\mathbf{B}})=\mathbf{0}$.

Then, on $\mathcal{W}_{\tilde{\mathbf{B}}}\times \mathbb{R}^m\times \mathbb{R}_{++}$ (cf.~\cite{stewart1990matrix}),
\begin{equation*}
(\mathbf{B}^\tp\mathbf{B})^{\dag}\mathbf{B}^\tp\mathbf{r}=\mathbf{Q}(\mathbf{B})\begin{pmatrix}
	(\boldsymbol{\Sigma}_1(\mathbf{B})^\tp\boldsymbol{\Sigma}_1(\mathbf{B}))^{-1}\boldsymbol{\Sigma}_1(\mathbf{B})^\tp&\mathbf{0}\\
	\mathbf{0}&(\boldsymbol{\Sigma}_2(\mathbf{B})^\tp\boldsymbol{\Sigma}_2(\mathbf{B}))^{\dag}\boldsymbol{\Sigma}_2(\mathbf{B})^\tp
\end{pmatrix}\mathbf{P}(\mathbf{B})^\tp\mathbf{r}.
\end{equation*}
Therefore, by~\eqref{eq:indicator} and \eqref{eq:transition_map},
\begin{equation}\label{eq: estimation of Delta}
\begin{aligned}
	\Delta(\mathscr{T}(\mathbf{B},\mathbf{r},R))&=\norm{(\mathbf{B}^\tp\mathbf{B})^{\dag}\mathbf{B}^\tp\mathbf{r}}^2-R^2\\
	&=\norm{(\boldsymbol{\Sigma}_1(\mathbf{B})^\tp\boldsymbol{\Sigma}_1(\mathbf{B}))^{-1}\boldsymbol{\Sigma}_1(\mathbf{B})^\tp\mathbf{c}_1(\mathbf{B},\mathbf{r})}^2\\
	&\quad +\norm{(\boldsymbol{\Sigma}_2(\mathbf{B})^\tp\boldsymbol{\Sigma}_2(\mathbf{B}))^{\dag}\boldsymbol{\Sigma}_2(\mathbf{B})^\tp\mathbf{c}_2(\mathbf{B},\mathbf{r})}^2-R^2\\
	&\geq \norm{(\boldsymbol{\Sigma}_1(\mathbf{B})^\tp\boldsymbol{\Sigma}_1(\mathbf{B}))^{-1}\boldsymbol{\Sigma}_1(\mathbf{B})^\tp\mathbf{c}_1(\mathbf{B},\mathbf{r})}^2-R^2,
\end{aligned}
\end{equation}
where $(\mathbf{c}_1(\mathbf{B},\mathbf{r})^\tp,\mathbf{c}_2(\mathbf{B},\mathbf{r})^\tp)^\tp=\mathbf{P}(\mathbf{B})^\tp \mathbf{r}$ with $\mathbf{c}_1(\mathbf{B},\mathbf{r})\in\mathbb{R}^r$. Since $\mathbf{P}$ and $\boldsymbol{\Sigma}_1$ are continuous, the function
\[
g(\mathbf{B},\mathbf{r},R):=\norm{(\boldsymbol{\Sigma}_1(\mathbf{B})^\tp\boldsymbol{\Sigma}_1(\mathbf{B}))^{-1}\boldsymbol{\Sigma}_1(\mathbf{B})^\tp\mathbf{c}_1(\mathbf{B},\mathbf{r})}^2-R^2
\]
is continuous on $\mathcal{W}_{\tilde{\mathbf{B}}}\times \mathbb{R}^m\times \mathbb{R}_{++}$. Since $\boldsymbol{\Sigma}_2(\tilde{\mathbf{B}})=\mathbf{0}$, we have $g(\tilde{\mathbf{B}},\tilde{\mathbf{r}},\tilde{R})=\Delta(\mathscr{T}(\tilde{\mathbf{B}},\tilde{\mathbf{r}},\tilde{R}))>0$. Hence, by continuity and~\eqref{eq: estimation of Delta}, there exists a neighborhood $\mathcal{U}\subseteq \mathcal{W}_{\tilde{\mathbf{B}}}\times \mathbb{R}^m\times \mathbb{R}_{++}$ of $(\tilde{\mathbf{B}},\tilde{\mathbf{r}},\tilde{R})$, relative to $\mathbb{V}$, such that $\Delta(\mathscr{T}(\mathbf{B},\mathbf{r},R))\geq g(\mathbf{B},\mathbf{r},R)>0$ for every $(\mathbf{B},\mathbf{r},R)\in\mathcal{U}$. Thus $\mathcal{U}\subseteq\mathcal{G}_0$, and $\mathcal{G}_0$ is open in $\mathbb{V}$.\qed
\end{proof}

\subsection{Proof of Lemma~\ref{lemma:topology_of_K0}}\label{app:proof_of_K0}
\begin{proof}
To see that $\mathcal{K}_0\neq\emptyset$, let $\mathbf{E}\in\mathbb{R}^{m\times n}$ be the matrix with $\mathbf{E}_{ii}=1$ for $1\leq i\leq \min\{m,n\}$ and all other entries equal to $0$, and set
\[
\mathbf{B}:=e^{-1/2}\mathbf{E},\qquad \mathbf{r}:=-5\sqrt2\,e^{-1/2}\sin(1)\,\mathbf{e}_1,\qquad R:=\sqrt{100+25\cos(1)}.
\]
Then $\rank(\mathbf{B})=\min\{m,n\}$ and
$
\Delta(\mathscr{T}(\mathbf{B},\mathbf{r},R))=50\sin^2(1)-100-25\cos(1)<0,$
so $(\mathbf{B},\mathbf{r},R)\in\mathcal{K}_0$. We now show that $\mathcal{K}_0$ is open. We now show that $\mathcal{K}_0$ is open.

Let $\mathbb{R}^{m\times n}_{*}:=\{ \mathbf{B}\in\mathbb{R}^{m\times n}:\rank( \mathbf{B})=\min\{m,n\}\}$. The set $\mathbb{R}_*^{m\times n}$ is open in $\mathbb{R}^{m\times n}$ \cite{Lie2012smooth}. Hence, for any $(\tilde{ \mathbf{B}},\tilde{ \mathbf{r}},\tilde{R})\in \mathcal{K}_0$, there is a neighborhood $\mathcal{W}\subseteq \mathbb{R}_*^{m\times n}$ of $\tilde{ \mathbf{B}}$ in $\mathbb{R}^{m\times n}$. By~\cite[Theorem~4.3]{golub1973differentiation}, the map $\mathbf{B}\mapsto \mathbf{B}^{\dag}$ is differentiable on $\mathbb{R}_*^{m\times n}$ and hence continuous. Therefore $\Delta(\mathscr{T}(\mathbf{B}, \mathbf{r},R))=\norm{( \mathbf{B}^\tp \mathbf{B})^{\dag} \mathbf{B}^\tp \mathbf{r}}^2-R^2$ is continuous on $\mathcal{W}\times\mathbb{R}^m\times\mathbb{R}_{++}$. Since $\Delta(\mathscr{T}(\tilde{ \mathbf{B}},\tilde{ \mathbf{r}},\tilde{R}))<0$ by assumption, there exists a neighborhood $\mathcal{U}$ of $(\tilde{ \mathbf{B}},\tilde{ \mathbf{r}},\tilde{R})$ in $\mathcal{W}\times\mathbb{R}^m\times\mathbb{R}_{++}$ such that $\Delta(\mathscr{T}(\mathbf{B}, \mathbf{r},R))<0$ for every $( \mathbf{B}, \mathbf{r},R)\in \mathcal{U}$. Since $\mathcal{U}\subseteq\mathcal{W}\times\mathbb{R}^m\times\mathbb{R}_{++}$ forces $\rank(\mathbf{B})=\min\{m,n\}$, we obtain $\mathcal{U}\subseteq \mathcal{K}_0$. Hence $\mathcal{K}_0$ is open.\qed
\end{proof}

\end{document}